\documentclass[letterpaper,11pt]{article} 

\usepackage{opticameet3} 
\newcommand\authormark[1]{\textsuperscript{#1}}

\usepackage{amsmath,amssymb}
\usepackage[colorlinks=true,bookmarks=false,citecolor=blue,urlcolor=blue]{hyperref}

\usepackage[pagewise]{lineno}

\usepackage[nameinlink,capitalise]{cleveref}

\crefname{figure}{Figure}{Figures}
\Crefname{figure}{Figure}{Figures}

\crefname{table}{Table}{Tables}
\Crefname{table}{Table}{Tables}

\crefname{equation}{Eq.}{Eqs.}
\Crefname{equation}{Eq.}{Eqs.}

\crefname{theorem}{Theorem}{Theorems}
\Crefname{theorem}{Theorem}{Theorems}

\crefname{proposition}{Proposition}{Propositions}
\Crefname{proposition}{Proposition}{Propositions}

\crefname{remark}{Remark}{Remarks}
\Crefname{remark}{Remark}{Remarks}
\usepackage[utf8]{inputenc}
\usepackage{booktabs}
\usepackage{amsthm} 
\usepackage{amssymb} 
\numberwithin{equation}{section}
\usepackage{titlesec}
\titleformat{\section}
{\bfseries\Large}
{\thesection}
{1em}
{}
\titleformat{\subsection}
{\bfseries\large}
{\thesubsection}
{1em}
{}

\newtheorem{theorem}{Theorem}[section]   
\newtheorem{lemma}{Lemma}[section]       
\newtheorem{definition}{Definition}[section] 
\newtheorem{proposition}{Proposition}[section]

\newtheorem{remark}{Remark}[section]
\newtheorem{example}{Example}[section]
\newtheorem*{proof*}{Proof}
\newtheorem{assumption}{Assumption}[section]
\makeatletter
\g@addto@macro\normalsize{%
	\setlength{\abovedisplayskip}{4pt}%
	\setlength{\belowdisplayskip}{4pt}%
	\setlength{\abovedisplayshortskip}{4pt}%
	\setlength{\belowdisplayshortskip}{4pt}%
}
\makeatother

\usepackage{graphicx}
\usepackage{amsmath}
\usepackage[version=4]{mhchem}
\usepackage{siunitx}
\usepackage{longtable,tabularx}
\usepackage{enumitem}
\usepackage{xcolor} 

\definecolor{myyellow}{RGB}{160,110,0}

\usepackage{float}

\renewcommand{\u}{\mathbf{u}} 
 
\renewcommand{\v}{\mathbf{v}}

\renewcommand{\v}{\mathbf{v}}

\numberwithin{equation}{section}
\numberwithin{lemma}{section}
\numberwithin{definition}{section}

\begin{document}
	
	\title{Monotone Inclusions with Weakly Monotone Operators: Long-Time Behavior of Stochastic Inertial Dynamics}

	
	\author{Niran Meher\authormark{1}, \quad Akash Ashirbad Panda\authormark{2}, \quad Sabyasachi Pani\authormark{3} 
	}
	
	\address{\authormark{1, 2, 3}Department of Mathematics, School of Basic Sciences, Indian Institute of Technology Bhubaneswar, Odisha-752050, India
	}
	
	\email{\authormark{1}a23ma09011@iitbbs.ac.in, \ \authormark{2}akashpanda@iitbbs.ac.in, \ 
		\authormark{3}spani@iitbbs.ac.in} 
	
	
	\begin{abstract}
		This work introduces and analyzes stochastic inertial forward-backward and stochastic inertial projected dynamical systems for solving monotone inclusion and variational inequality problems, respectively. For monotone inclusions, we assume strong monotonicity of the composite operator while allowing its individual components to be weakly monotone. Unlike the standard framework, which requires the sum of the individual monotonicity constants to be positive, our approach imposes strong monotonicity directly on the composite operator. This yields a more general setting that covers a broader class of composite optimization problems, including those in which the constituent functions are weakly convex while their sum is strongly convex. For variational inequalities, the underlying operator is assumed to be strongly pseudomonotone and Lipschitz continuous.
		
		\hspace{0.5cm} Under suitable assumptions on the damping and relaxation coefficients, as well as on the diffusion term, we establish the existence and uniqueness of strong solutions for both systems. We further prove almost sure strong convergence and pointwise convergence in expectation of the trajectories, together with energy and ergodic residual estimates. The analysis is based on a Lyapunov function specifically designed for stochastic inertial dynamics, incorporating both position and velocity variables together with a time-dependent damping coefficient, which enables convergence under relatively mild assumptions on the damping and relaxation parameters.
		
		\hspace{0.5cm} As applications, we derive stochastic inertial proximal-gradient and projected-gradient dynamics for composite and constrained optimization problems. Finally, numerical experiments illustrate the theoretical results and demonstrate the influence of stochastic perturbations on the dynamics.
	\end{abstract}

	\vspace{0.5cm}
	
	

	\section{Introduction}
	
	Many problems arising in machine learning, image processing, signal processing, and inverse problems can be formulated as composite minimization problems of the form
	\begin{equation}\label{eq:comop}\tag{COM-OP}
		\min_{x\in\mathbb{H}}\bigl\{f(x)+g(x)\bigr\},
	\end{equation}
	where \(\mathbb{H}\) is a real Hilbert space, \(f:\mathbb{H}\to\mathbb R\) is differentiable, and \(g:\mathbb{H}\to(-\infty,+\infty]\) may be nonsmooth; see \cite{combettes2011,  chambolle2016, booksra, beck2009} and the references therein. For a proper, lower semicontinuous, and convex function \(g\), the minimizers of \eqref{eq:comop} satisfy the optimality condition
	\[
	0\in \nabla f(x^*)+\partial g(x^*),
	\]
	where \(\partial g\) denotes the convex subdifferential of \(g\). This optimality condition is  a special case of the monotone inclusion problem
	\begin{equation}\tag{MI}\label{eq:MI}
		\text{find } x^*\in\mathbb{H}
		\quad\text{such that}\quad
		0\in F(x^*)+A(x^*),
	\end{equation}
	where \(F:\mathbb{H}\to\mathbb{H}\) is single-valued and \(A:\mathbb{H}\rightrightarrows\mathbb{H}\) is set-valued. Monotone inclusion problems provide a unified framework for many models in nonlinear analysis, optimization, equilibrium theory, game theory, and partial differential equations; see \cite{Kinderlehrer2000, bookfrancisco, bookcombettes}.

	An important special case of the monotone inclusion problem \eqref{eq:MI} is obtained by taking \(A=N_K\), where \(K\subset\mathbb{H}\) is a nonempty closed convex set and \(N_K\) denotes its normal cone operator. In this case, \eqref{eq:MI} is equivalent to the following variational inequality problem
	\begin{equation}\tag{VI(F,K)}\label{eq:vi}
		\text{find } x^*\in K
		\quad\text{such that}\quad
		\langle F(x^*),x-x^*\rangle\ge0,
		\quad\forall x\in K.
	\end{equation}

	Numerous iterative methods have been developed for monotone inclusion and variational inequality problems, such as the proximal point algorithm, the forward-backward splitting algorithm, the Douglas-Rachford splitting algorithm, the projection method, and the extragradient method; see \cite{bookfrancisco,bookcombettes}. In addition, inertial and accelerated variants have been extensively investigated because of their potential to enhance convergence speed and computational efficiency; see \cite{beck2009, vuong2021, attouch2019, lorenz2015}.
	
	In parallel, continuous-time dynamical systems have become an important tool for the analysis of optimization\cite{bruck1975, alverez2000,attouch2000b,attouch2017, su2016}, variational inequalities\cite{antipin1994, ha2018,  xia2002, vuong2021, bot2020}, and monotone inclusion problems\cite{ bot2018, bot2020, adly2024, adly2025}.  Besides providing insight into stability and long-term behavior, they often arise as continuous-time counterparts of iterative algorithms and offer a useful framework for designing and understanding accelerated methods; see, for example, \cite{vuong2021, su2016, attouch2025, attouchandpeypouqet2016}. In particular, forward-backward dynamical systems have been widely investigated for monotone inclusions \cite{bot2018, bot2016, bot2017, abbas2015}, while projected dynamical systems have received considerable attention in the context of variational inequalities; see, for instance, \cite{vuong2021, ha2018, xia2002}.

	\subsection{Related Literature}
	
	Continuous-time dynamical systems have long provided a useful framework for studying optimization and variational problems. One of the earliest examples is the gradient flow studied by Bruck~\cite{bruck1975},
	\begin{equation}\tag{GF}\label{eq:GF}
		\left\{
		\begin{array}{l}
			\dot{x}(t)+\nabla f(x(t))=0,\quad t>0,\\
			x(0)=x_0,
		\end{array}
		\right.
	\end{equation}
	for which \(x(t)\to x^*\in\arg\min f\) and \(f(x(t))-\min f=\mathrm{o}(1/t)\) as \(t\to+\infty\) under suitable assumptions on \(f\). Moreover, the forward and backward Euler discretizations of \eqref{eq:GF} yield the gradient descent and proximal point algorithms, respectively.
	
	The dynamical systems perspective was subsequently extended from unconstrained to constrained optimization through projected dynamical systems. Early contributions in this direction include the projected gradient flows studied by Antipin~\cite{antipin1994} and Bolte~\cite{bolte2003}. Later, Xia, Leung, and Wang~\cite{xia2002} extended this framework to the variational inequality problem \eqref{eq:vi} and investigated the projected dynamical system
	\begin{equation}\tag{PDS}\label{eq:pds}
		\left\{
		\begin{aligned}
			\dot{x}(t)+x(t)
			&=
			P_K\bigl(x(t)-\lambda F(x(t))\bigr),
			\quad t>0,\\
			x(0)=x_0,
		\end{aligned}
		\right.
	\end{equation}
	establishing asymptotic convergence to a solution of \eqref{eq:vi} when \(F\) is monotone and \(L\)-Lipschitz continuous. Ha et al.~\cite{ha2018} further extended these results to the broader class of strongly pseudomonotone operators.

	For monotone inclusion problems, Bo\c{t} and Csetnek~\cite{bot2018} investigated the continuous-time forward-backward system
	\begin{equation}\tag{FBDS}\label{eq:FBDS}
		\left\{
		\begin{aligned}
			\dot{x}(t)
			&=
			\alpha(t)\Bigl[
			J_{\lambda A}\bigl(x(t)-\lambda F(x(t))\bigr)-x(t)
			\Bigr],
			\quad t>0,\\
			x(0)&=x_0,
		\end{aligned}
		\right.
	\end{equation}
	where \(\alpha:[0,+\infty)\to(0,+\infty)\) is a Lebesgue measurable function and \(J_{\lambda A}=(I+\lambda A)^{-1}\) is the resolvent of the maximally monotone operator \(A\). Assuming that \(A\) is maximally monotone, \(F\) is monotone and Lipschitz continuous, and \(A+F\) is strongly monotone, they proved exponential convergence of the trajectories to the unique solution of~\eqref{eq:MI}.
	Moreover, Abbas and Attouch~\cite{abbas2015} study a similar system as \eqref{eq:FBDS} for the monotone inclusion problem \(F+\partial g\), a particular instance of \eqref{eq:MI}.

	Alongside first-order dynamics, second-order systems have attracted significant attention due to their ability to incorporate momentum effects and accelerate convergence. A widely studied inertial gradient system is
	\begin{equation}\tag{IGS}\label{eq:IGS}
		\left\{
		\begin{array}{l}
			\ddot{x}(t)+\alpha(t)\dot{x}(t)+\nabla f(x(t))=0,
			\quad t>t_0,\\
			x(t_0)=x_0,\quad \dot{x}(t_0)=v_0,
		\end{array}
		\right.
	\end{equation}
	whose asymptotic behavior has been extensively investigated; see \cite{alverez2000,attouch2000b,attouch2017,su2016,attouchandpeypouqet2016,polyak1964, attouch_chbani2019}. Among these contributions, Su, Boyd, and Candès~\cite{su2016} showed that, for the vanishing damping coefficient \(\alpha(t)=3/t\), \eqref{eq:IGS} provides a continuous-time counterpart of Nesterov's accelerated gradient method~\cite{nesterov1983} and achieves the convergence rate \(\mathcal{O}(1/t^2)\). Moreover, for \(\alpha>3\), this rate improves to \(o(1/t^2)\) with weak convergence of trajectories~\cite{attouchandpeypouqet2016}. 
	Building on these developments, Bo\c{t} and Csetnek~\cite{bot2016} considered inertial dynamical systems involving a cocoercive operator \(F\) and established convergence under suitable damping and relaxation conditions.

	In the monotone inclusion setting, Bo\c{t} and Csetnek~\cite{bot2018} further investigated the second order  forward-backward dynamical system 
	\begin{equation}\tag{IFBDS}\label{eq:IFBDS}
		\left\{
		\begin{array}{l}
			\ddot{x}(t)
			+\alpha(t)\dot{x}(t)
			+\beta(t)
			\Bigl[
			x(t)-J_{\lambda A}\bigl(x(t)-\lambda F(x(t))\bigr)
			\Bigr]
			=0,
			\quad t>0,\\
			x(0)=x_0,\quad \dot{x}(0)=v_0,
		\end{array}
		\right.
	\end{equation}
	also known as the inertial forward-backward dynamical system.
	Under the same operator assumptions as those used for \eqref{eq:FBDS}, they established exponential convergence of the trajectories to the unique solution of~\eqref{eq:MI}. 

	For constrained optimization problems, Antipin~\cite{antipin1994} investigated second-order projected dynamical systems and showed that the generated trajectories converge to a solution. Later, Vuong~\cite{vuong2021} extended this framework to the variational inequality problem \eqref{eq:vi} and investigated the second-order projected dynamical system
	\begin{equation}\tag{IPDS}\label{eq:IPDS}
		\left\{
		\begin{array}{l}
			\ddot{x}(t)
			+\alpha(t)\dot{x}(t)
			+\beta(t)
			\Bigl[
			x(t)-P_K\bigl(x(t)-\lambda F(x(t))\bigr)
			\Bigr]
			=0,
			\quad t>0,\\
			x(0)=x_0,\quad \dot{x}(0)=v_0.
		\end{array}
		\right.
	\end{equation}
	Assuming that \(F\) is strongly pseudomonotone and Lipschitz continuous, Vuong established exponential convergence of the trajectories to the unique solution of~\eqref{eq:vi}.

	Despite the progress achieved in the deterministic setting, many practical problems involve uncertainty, and the operator \(F\) may only be accessible through stochastic observations. A common model is
	\[
	F(x)=\mathbb{E}\bigl[f(x,\xi)\bigr],
	\]
	where \(\xi\) is a random variable defined on a probability space \((\Omega,\mathcal F,\mathbb P)\). Since evaluating \(F\) exactly may be computationally expensive or only possible through random approximations, stochastic errors naturally arise. Continuous-time stochastic differential equations (SDEs) provide a natural setting for modeling such uncertainties and have been widely used to study stochastic gradient-type algorithms; see, for example, \cite{mertikopoulos2018,maulen-soto2024,maulen-soto2025, li2021, li2017, bot2025}.
	In this direction, Maul\'en-Soto, Fadili, and Attouch~\cite{maulen-soto2024} studied the stochastic gradient flow
	\begin{equation}\tag{SGF}\label{eq:SGF}
		\left\{
		\begin{array}{l}
			dX(t)
			=
			-\nabla f(X(t))\,dt
			+
			\Phi(t,X(t))\,dW(t),
			\quad t>0,\\
			X(0)=X_0,
		\end{array}
		\right.
	\end{equation}
	defined on a filtered probability space
	\((\Omega,\mathcal{F},\{\mathcal{F}_t\}_{t\ge0},\mathbb{P})\), where
	\(W(t)\) is a \(\mathbb{U}\)-valued Brownian motion and
	\(\Phi:[0,\infty)\times\mathbb{H}\to\mathcal L_2(\mathbb{U}_Q,\mathbb{H})\)
	is a measurable diffusion coefficient, with \(\mathbb{H}\) and \(\mathbb{U}\) being separable Hilbert spaces. Under suitable assumptions on \(f\) and the diffusion coefficient \(\Phi\), they established ergodic convergence rates of order \(\mathcal{O}(1/t)\) and almost sure convergence for the stochastic gradient flow. In the same work, they also studied stochastic forward-backward dynamical systems associated with \eqref{eq:MI} under monotonicity and cocoercivity assumptions.

	In contrast to first-order stochastic dynamical systems, only a few works have
	investigated second-order stochastic inertial systems with viscous damping,
	including stochastic counterparts of~\eqref{eq:IGS} with vanishing damping
	\(\alpha(t)=\alpha/t\) and constant damping
	\(\alpha(t)\equiv\alpha>0\); see
	\cite{Orvieto2020,dambrine2024,bot2026}. In particular, Dambrine et
	al.~\cite{dambrine2024} established an \(\mathcal{O}(1/t^2)\) convergence rate
	in expectation for the objective values under suitable conditions on the
	stochastic perturbation. More recently, Bo{\c t} and
	Schindler~\cite{bot2026} studied stochastic heavy-ball systems for convex optimization and corrected stochastic inertial systems for monotone equations.

	\subsection{Research Gap and Our Contributions}
	
	Although second-order dynamical systems for monotone inclusions and variational inequalities are well studied in the deterministic setting, their stochastic counterparts remain less explored. Existing stochastic inertial systems for optimization~\cite{Orvieto2020,dambrine2024,bot2026} rely mainly on a gradient structure, while the corrected stochastic inertial framework for monotone equations in~\cite{bot2026} requires a monotone Lipschitz continuous operator and its derivative along the trajectory. In our setting, the residual mappings
	\[
	R_\lambda:=I-J_{\lambda A}(I-\lambda F)
	\quad\text{and}\quad
	T_\lambda:=I-P_K(I-\lambda F)
	\]
	are Lipschitz continuous but need not be monotone, continuously differentiable, or gradients of convex functions. Thus, the existing stochastic heavy-ball and corrected inertial convergence results cannot, in general, be applied directly to these residuals.  This motivates the development and analysis of stochastic counterparts of \eqref{eq:IFBDS} and \eqref{eq:IPDS} for solving \eqref{eq:MI} and \eqref{eq:vi}, respectively.

	For  \eqref{eq:MI}, we work under a generalized monotonicity framework. In contrast to the standard assumption \(\gamma_A+\gamma_F>0\); see, e.g., \cite{dao2019,guo2018, guo2017,tran2024 }, we assume directly that \(A+F\) is strongly monotone, while \(A\) remains maximally \(\gamma_A\)-monotone and \(F\) remains \(\gamma_F\)-monotone and Lipschitz continuous.   Since \(\gamma_A+\gamma_F>0\) is only a sufficient condition for the strong monotonicity of \(A+F\), and not a necessary one (see Remark~\ref{rem:converse_strong_mono}), the proposed framework applies to a broader class of problems. In particular, it accommodates sums of two weakly monotone operators, as well as combinations of weakly and strongly monotone operators arising naturally in composite optimization with weakly convex and strongly convex functions; see \cite{guo2018,dao2019,guo2017,zhu2020}.	
	For \eqref{eq:vi}, we assume that \(F\) is strongly pseudomonotone and Lipschitz continuous, providing a stochastic counterpart of the deterministic framework in~\cite{vuong2021} and covering pseudoconvex optimization over convex constraint sets.
	
	An essential tool in our convergence analysis is a Lyapunov function involving the position, velocity, and time-dependent damping coefficient, in contrast to the distance-based Lyapunov functions used in~\cite{bot2018,vuong2021}. Combined with the cocoercivity-type estimates for \(R_\lambda\) and \(T_\lambda\) in Propositions~\ref{prop:residual-estimate-ssfbds} and~\ref{eq:prop401}, respectively, and It\^o's formula, it enables us to control the residual, quadratic-variation, and local-martingale terms and derive convergence under suitable conditions on the damping, relaxation, and diffusion coefficients.
	
	The main contributions of this work are summarized as follows.
	\begin{itemize}
		\item We propose a stochastic inertial forward-backward dynamical system (see \cref{sec:ssfbds}) for monotone inclusion problems and a stochastic inertial projected dynamical system (see \cref{sec:sspds}) for variational inequality problems.

		\item We establish existence and uniqueness of strong solutions for both inertial systems (see Theorems \ref{thm:EU-SSFBDS} and \ref{thm:EU-SSPDS}).
		
		\item For the stochastic forward-backward system, we establish almost sure
		strong convergence and pointwise convergence rates in expectation
		(see Theorems~\ref{thm:strong-conv-ssfbds}
		and~\ref{thm:exp-mean-ssfbds}).
		
		\item For the stochastic projected system applied to strongly pseudomonotone
		variational inequalities, we establish almost sure strong convergence and
		pointwise convergence rates in expectation
		(see Theorems~\ref{thm:strong-conv-sspds}
		and~\ref{thm:exp-mean-sspds}).

		\item Numerical simulations are presented graphically to illustrate the theoretical findings and the effect of stochastic perturbations on the proposed dynamics (see \cref{sec:simulation}).

		\item As an application, we obtain stochastic inertial proximal-gradient dynamics for composite optimization involving weakly and strongly convex functions, and stochastic inertial projected-gradient dynamics for constrained strongly pseudoconvex optimization problems (see \cref{sec:applications}).
		
	\end{itemize}
	
	\subsection{Organization of the Paper}
	
	The remainder of the paper is organized as follows. \cref{sec:preliminaries} introduces the notation and preliminary results used throughout the paper. \cref{sec:ssfbds} is devoted to the stochastic inertial forward-backward dynamical system associated with the inclusion problem~\eqref{eq:MI}, while \cref{sec:sspds} studies the stochastic inertial projected dynamical system for the variational inequality problem~\eqref{eq:vi}. Numerical experiments illustrating the theoretical results are reported in \cref{sec:simulation}. Applications of the proposed framework to optimization problems are presented in \cref{sec:applications}. Finally, \cref{sec:conclusion} concludes the paper.

	\section{Notation and Preliminaries}\label{sec:preliminaries}	
	Let \(\mathbb{H}\) and \(\mathbb{U}\) be real separable Hilbert spaces endowed with inner products
	\(\langle \cdot,\cdot\rangle_{\mathbb{H}}\) and \(\langle \cdot,\cdot\rangle_{\mathbb{U}}\), respectively, and associated norms \(\|\cdot\|_{\mathbb{H}}\) and \(\|\cdot\|_{\mathbb{U}}\). When no ambiguity arises, we omit the subscripts and simply write \(\langle \cdot,\cdot\rangle\) and \(\|\cdot\|\). Let \(A:\mathbb{H}\rightrightarrows \mathbb{H}\) be a set-valued operator. Its graph is defined by
	\[
	\operatorname{Gr}A := \{(x,u)\in \mathbb{H}\times \mathbb{H} : u\in A(x)\}.
	\]
	We denote by \(I_{\mathbb{H}}\) the identity operator on \(\mathbb{H}\). Moreover,
	\(\mathcal{L}(\mathbb{U},\mathbb{H})\) is the space of bounded linear operators from \(\mathbb{U}\) to \(\mathbb{H}\), \(\mathcal{L}_1(\mathbb{U})\) denotes the space of trace-class operators on \(\mathbb{U}\), and \(\mathcal{L}_2(\mathbb{U},\mathbb{H})\) denotes the space of Hilbert-Schmidt operators from \(\mathbb{U}\) to \(\mathbb{H}\).
	For \(M\in \mathcal{L}_1(\mathbb{U})\), its trace is defined by
	\[
	\operatorname{tr}(M)
	:=
	\sum_{i\in I} \langle M e_i,e_i\rangle_{\mathbb{U}} < +\infty,
	\]
	where \((e_i)_{i\in I}\) is an orthonormal basis of \(\mathbb{U}\). For
	\(M\in \mathcal{L}(\mathbb{U},\mathbb{H})\), we denote by \(M^*\in \mathcal{L}(\mathbb{H},\mathbb{U})\) its adjoint operator. If \(M\in \mathcal{L}_2(\mathbb{U},\mathbb{H})\), then its Hilbert-Schmidt norm is given by
	\[
	\|M\|_{\mathcal{L}_2(\mathbb{U},\mathbb{H})}
	:=
	\sqrt{\operatorname{tr}(MM^*)} < +\infty,
	\]
	which coincides with the Frobenius norm in the finite-dimensional case. We denote by \(\mathcal S\) and \(\mathcal M\) the solution sets of the variational inequality \eqref{eq:vi} and the monotone inclusion problem \eqref{eq:MI}, respectively.
	
	The probabilistic framework is given by a filtered probability space 
	\((\Omega,\mathcal F,\{\mathcal F_t\}_{t\ge t_0},\mathbb P)\), where the filtration \((\mathcal F_t)_{t\ge t_0}\) satisfies the usual conditions, that is, \(\mathcal F_{t_0}\) contains all \(\mathbb P\)-null sets of \(\mathcal F\) (completeness) and \(\mathcal F_t = \bigcap_{s>t} \mathcal F_s\) for all \(t\ge t_0\) (right-continuity). 
	Let \(W(t):=\{W(t)\}_{t\ge t_0}\) be a \(\mathbb{U}\)-valued Brownian motion, that is, a \(Q\)-Brownian motion on \(\mathbb{U}\) in the sense of Definition~\ref{def:Q-BM}, whose covariance operator \(Q\in\mathcal{L}_1(\mathbb{U})\) is self-adjoint, nonnegative and trace-class. We denote by
	\[
	\mathbb{U}_Q:=Q^{1/2}(\mathbb{U}),
	\qquad
	\langle u,v\rangle_{\mathbb{U}_Q}:=\langle Q^{-1/2}u,\,Q^{-1/2}v\rangle_{\mathbb{U}},
	\]
	the reproducing kernel Hilbert space associated with \(Q\), where \(Q^{-1/2}\) denotes the pseudo-inverse of \(Q^{1/2}\). Accordingly, \(\mathcal L_2(\mathbb{U}_Q,\mathbb{H})\) is the space of Hilbert-Schmidt operators from \(\mathbb{U}_Q\) to \(\mathbb{H}\); this is the class of integrands for which the stochastic integral with respect to \(W\) is well defined, and its norm is given by                                    
	\[
	\|M\|_{\mathcal L_2(\mathbb{U}_Q,\mathbb{H})}
	=
	\|MQ^{1/2}\|_{\mathcal{L}_2(\mathbb{U},\mathbb{H})}
	=
	\sqrt{\operatorname{tr}\bigl(MQM^{*}\bigr)}.
	\]
	Since \(Q\) is bounded, \(\mathcal{L}_2(\mathbb{U},\mathbb{H})\subset \mathcal L_2(\mathbb{U}_Q,\mathbb{H})\) with
	\(\|M\|_{\mathcal L_2(\mathbb{U}_Q,\mathbb{H})}\le \|Q\|^{1/2}\,\|M\|_{\mathcal{L}_2(\mathbb{U},\mathbb{H})}\),
	and the two norms coincide whenever \(Q=I_{\mathbb{U}}\), in particular in the finite-dimensional setting used in Section~\ref{sec:simulation}. For an \(\mathbb{H}\)-valued random variable \(\xi:\Omega\to \mathbb{H}\), its expectation (whenever it exists in the Bochner sense) is defined by
	\[
	\mathbb E[\xi] := \int_\Omega \xi(\omega)\, d\mathbb P(\omega).
	\] 
	An event \(E\in\mathcal F\) is said to occur almost surely if \(\mathbb P(E)=1\).
	For \(q\ge 1\), we denote by \(L^q(\Omega;\mathbb{H})\) the (Bochner) space of \(\mathbb{H}\)-valued random variables whose \(q\)-th moment (with respect to \(\mathbb{P}\)) is finite.
	An \(\mathbb{H}\)-valued stochastic process is a measurable mapping \(X:\Omega\times [t_0,+\infty)\to \mathbb{H},\)
	and we write \(X(t):=X(\cdot,t)\) for notational simplicity.
	
	\paragraph{}
	We now introduce several basic definitions and properties that will be used throughout the paper.
	\begin{definition}\rm{(Generalized monotonicity \cite{dao2019})}
		Let \(A:\mathbb{H}\rightrightarrows \mathbb{H}\) be a set-valued operator.
		\begin{enumerate}[label=(\roman*)]
			
			\item \(A\) is \(\gamma_A\)-monotone if there exists a constant \(\gamma_A\in\mathbb{R}\) such that
			\[
			\langle x-y,\,u-v\rangle \ge \gamma_A \|x-y\|^2,
			\quad \forall (x,u),(y,v)\in \operatorname{Gr}A.
			\]
			
			\item A \(\gamma_A\)-monotone operator \(A\) is said to be maximally \(\gamma_A\)-monotone if its graph is not strictly contained in the graph of any other \(\gamma_A\)-monotone operator on \(\mathbb{H}\). 
		\end{enumerate}
	\end{definition}
	
	\begin{remark} \rm{}
		In the special case \(\gamma_A=0\), the notion of \(\gamma_A\)-monotonicity coincides with classical monotonicity. If \(\gamma_A>0\), then the operator \(A\) is strongly monotone, whereas the case \(\gamma_A<0\) corresponds to weak monotonicity.
	\end{remark}

	\begin{lemma}\rm{} \cite{dao2019}\label{lem:resolvent-gamma-monotone} 
		Let \(A:\mathbb{H}\rightrightarrows \mathbb{H}\) be a \(\gamma_A\)-monotone operator, and let \(\lambda>0\) be such that \(1+\lambda\gamma_A>0.\)
		Then the following statements hold:
		\begin{enumerate}[label=\textup{(\roman*)}]
			\item the resolvent \(J_{\lambda A}:=(\operatorname{Id}+\lambda A)^{-1}\) is single-valued on its domain;
			
			\item for all \(x,y\in \operatorname{dom}(J_{\lambda A})\),
			\[
			\langle J_{\lambda A}(x)-J_{\lambda A}(y),\, x-y\rangle
			\ge
			(1+\lambda\gamma_A)\,
			\|J_{\lambda A}(x)-J_{\lambda A}(y)\|^2;
			\]
			
			\item \(\operatorname{dom}(J_{\lambda A})=\mathbb{H}\) if and only if \(A\) is maximally \(\gamma_A\)-monotone.
		\end{enumerate}
	\end{lemma}

	\begin{definition}\rm{(Cocoercive operator \cite{bookcombettes})}
		A single-valued operator \(F:\mathbb{H}\to \mathbb{H}\) is said to be \(\rho\)-cocoercive, with \(\rho>0\), if
		\[
		\langle F(x)-F(y),\,x-y\rangle \ge \rho \|F(x)-F(y)\|^2,
		\quad \forall x,y\in \mathbb{H}.
		\]
	\end{definition}

	\begin{definition}\rm{(Projection operator \cite{bookfrancisco})}
		Let \(K\subset \mathbb{H}\) be a nonempty closed convex set. The projection onto \(K\), denoted by \(P_K:\mathbb{H}\to K\), is defined by \(P_K(x):=\arg\min_{y\in K}\|x-y\|.\)
	\end{definition}

	\begin{definition}\rm{\cite{karamaradian1990}}
	Let \(F: \mathbb{H}\to \mathbb{H}\) be a mapping. Then:
	\begin{enumerate}[label=(\roman*)]
		\item \(F\) is strongly monotone on \(K\) if there exists \(\mu>0\) such that
		\[
		\langle F(u)-F(v),\,u-v\rangle\ge \mu\|u-v\|^2,
		\quad \forall u,v\in K.
		\]
		
		\item \(F\) is monotone on \(K\) if
		\[
		\langle F(u)-F(v),\,u-v\rangle\ge 0,
		\quad \forall u,v\in K.
		\]
		
		\item \(F\) is strongly pseudo-monotone on \(K\) if there exists \(\mu>0\) such that
		\[
		\langle F(u),\,v-u\rangle\ge 0
		\ \Rightarrow\
		\langle F(v),\,v-u\rangle\ge \mu\|v-u\|^2,
		\quad \forall u,v\in K.
		\]
		
		\item \(F\) is pseudo-monotone on \(K\) if
		\[
		\langle F(u),\,v-u\rangle\ge 0
		\ \Rightarrow\
		\langle F(v),\,v-u\rangle\ge 0,
		\quad \forall u,v\in K.
		\]
	\end{enumerate}
\end{definition}

	\begin{definition} \rm{(Convex Subdifferential \cite{bookcombettes})}
		Let \(g:\mathbb{H}\to(-\infty,+\infty]\) be a proper, convex, and lower semicontinuous function. The convex subdifferential of \(g\) at \(x\in\mathbb{H}\) is defined by
		\[
		\partial g(x)
		=
		\left\{
		u\in\mathbb{H}:
		g(y)\ge g(x)+\langle u,y-x\rangle,
		\ \forall\, y\in\mathbb{H}
		\right\}.
		\]
		The set-valued mapping \(\partial g:\mathbb{H}\rightrightarrows\mathbb{H}\) is called the subdifferential operator of \(g\).
	\end{definition}

	The following definitions and moment-bounded space characterizations will be used to specify the trajectory solutions of the stochastic systems \eqref{eq:ssfbds} and \eqref{eq:sspds}.
	
	\begin{definition}\rm{(Stochastic process \cite{maulen-soto2024})} 
		A stochastic process is a measurable map \(X:[t_0,+\infty)\times\Omega\to \mathbb{H}.\)
		Writing \(X(t):=X(t,\cdot)\), we say:
		\begin{enumerate}[label=(\roman*)]
			\item \(X\) is adapted if \(X(t)\) is \(\mathcal F_t\)-measurable for all \(t\ge t_0\).
			
			\item \(X\) is progressively measurable if, for each \(t\ge t_0\), the mapping \((s,\omega)\mapsto X(s,\omega)\)
			from \([t_0,t]\times\Omega\) into \(\mathbb{H}\) is measurable with respect to
			\(\mathcal B([t_0,t])\otimes\mathcal F_t\).
			
			\item \(X\) is continuous if \(t\mapsto X(t,\omega)\) is continuous for almost every \(\omega\).
		\end{enumerate}
	\end{definition}

	\begin{definition}\rm{(Equivalence of processes \cite{maulen-soto2024})}
		Two processes \(X,Y:[t_0,T]\times\Omega\to \mathbb{H}\) are said to be equivalent if \(X(t)=Y(t) \,\, \text{almost surely for every } t\in[t_0,T].\)
		We write \(X\sim Y\), and define
		\[
		S_{\mathbb{H}}^0[t_0,T]
		:=
		\Big\{
		X:\Omega\times[t_0,T]\to \mathbb{H},\;
		X \text{ is progressively measurable and continuous}
		\Big\}\big/\!\sim.
		\]
		Set, \(S_{\mathbb{H}}^0[t_0]
		:=
		\bigcap_{T\ge t_0} S_{\mathbb{H}}^0[t_0,T].\)
	\end{definition}
	
	\begin{definition}\rm{(Moment-bounded process space \cite{maulen-soto2024})}
		For \(q>0\), we define \(S_{\mathbb{H}}^q[t_0,T]\) as the subset of processes \(X(t)\in S_{\mathbb{H}}^0[t_0,T]\) such that
		\[
		S_{\mathbb{H}}^q[t_0,T]
		:=
		\Big\{
		X\in S_{\mathbb{H}}^0[t_0,T]:
		\mathbb E\!\left(
		\sup_{t\in[t_0,T]}\|X(t)\|^q
		\right)<+\infty
		\Big\}.
		\]
		We define \(S_{\mathbb{H}}^q[t_0]
		:=
		\bigcap_{T\ge t_0} S_{\mathbb{H}}^q[t_0,T].\)
	\end{definition}

	\begin{remark} \rm{}
		In later sections, we show that this moment-bounded process space is the natural state space for the solutions of both stochastic dynamical systems studied in this paper.
	\end{remark}

	\section{ Stochastic Inertial Forward-Backward Dynamical System} \label{sec:ssfbds}

	In this section, we study the asymptotic behavior of the stochastic inertial forward-backward dynamical system
	\begin{equation}\label{eq:ssfbds}\tag{SIFBDS}
		\left\{
		\begin{array}{l}
			dX(t)=V(t)\,dt,\\[0.5ex]
			dV(t)
			=
			-\alpha(t)V(t)\,dt
			-\beta(t)R_\lambda(X(t))\,dt
			+\Phi(t,X(t))\,dW(t),
			\quad t\ge t_0,\\[0.5ex]
			X(t_0)=X_0\in\mathbb{H},\quad
			V(t_0)=V_0\in\mathbb{H}.
		\end{array}
		\right.
	\end{equation}
	associated with the monotone inclusion problem~\eqref{eq:MI}, where \(R_\lambda(x):=x-J_{\lambda A}(x-\lambda F(x))\)
	denotes the forward-backward residual. The coefficients \(\alpha:[t_0,+\infty)\to(0,+\infty)
	\,\, \text{and} \,\,
	\beta:[t_0,+\infty)\to(0,+\infty)\)
	denote the damping and relaxation functions, respectively.
	The system is defined on a filtered probability space
	\((\Omega,\mathcal F,\{\mathcal F_t\}_{t\geq t_0},\mathbb P)\), where
	\(W(t)\) is a \(\mathbb{U}\)-valued Brownian motion,
	\(\Phi:[t_0,+\infty)\times\mathbb{H}
	\to\mathcal L_2(\mathbb{U}_Q,\mathbb{H})\)
	is a measurable diffusion coefficient, and \(X_0\) and \(V_0\) are
	\(\mathcal F_{t_0}\)-measurable \(\mathbb{H}\)-valued random variables.

	Throughout this section, we assume that the diffusion coefficient satisfies the following conditions.
	
	\begin{assumption}\label{ass:H2}
		The diffusion coefficient \(\Phi\) satisfies:
		\begin{enumerate}[label=\textup{(\roman*)}]
			
			\item There exists \(C_\Phi>0\) such that \(\|\Phi(t,x_1)-\Phi(t,x_2)\|_{\mathcal L_2(\mathbb{U}_Q,\mathbb{H})}
			\le
			C_\Phi\|x_1-x_2\|,\) \,
			for all \(t\ge t_0\) and \(x_1,x_2\in\mathbb{H}\).
			
			\item There exists \(\mathfrak C>0\) such that \(\Phi_\infty(t)
			:=
			\sup_{x\in\mathbb{H}}
			\|\Phi(t,x)\|_{\mathcal L_2(\mathbb{U}_Q,\mathbb{H})}
			\le
			\mathfrak C,
			\,\, \forall t\ge t_0.\)
			
		\end{enumerate}
	\end{assumption}
	
	\begin{remark} \rm{}
		By the identity \(\|M\|_{\mathcal L_2(\mathbb{U}_Q,\mathbb{H})}=\|MQ^{1/2}\|_{\mathcal{L}_2(\mathbb{U},\mathbb{H})}\), Assumption~\ref{ass:H2} is stated in terms of the quantity that governs the It\^o correction and the quadratic variation of the martingale part, namely
		\[
		\|\Phi(t,x)\|_{\mathcal L_2(\mathbb{U}_Q,\mathbb{H})}^{2}
		=
		\operatorname{Tr}\bigl[\Phi(t,x)\,Q\,\Phi(t,x)^{*}\bigr].
		\]
		Since \(\|M\|_{\mathcal L_2(\mathbb{U}_Q,\mathbb{H})}\le \|Q\|^{1/2}\|M\|_{\mathcal{L}_2(\mathbb{U},\mathbb{H})}\), the corresponding conditions expressed in the Hilbert-Schmidt norm \(\|\cdot\|_{\mathcal{L}_2(\mathbb{U},\mathbb{H})}\) imply Assumption~\ref{ass:H2}, and the two formulations coincide when \(Q=I_{\mathbb{U}}\).
	\end{remark}

	To formulate the well-posedness and convergence results for the system \eqref{eq:ssfbds}, we introduce the notion of a strong solution.
	
	\begin{definition}\rm{(Strong solution \cite{bookgawarecki})} \label{def:strong-ssfbds}
		Let \((\Omega,\mathcal F,(\mathcal F_t)_{t\ge t_0},\mathbb P)\) be a filtered probability space satisfying the usual conditions, and let \(W(t)\) be a \(\mathbb{U}\)-valued Brownian motion.
		A pair of stochastic processes \((X(t),V(t))_{t\ge t_0}\) is called a strong solution of \eqref{eq:ssfbds} if:
		
		\begin{enumerate}[label=\textup{(\roman*)}]
			
			\item \(X\) and \(V\) are \((\mathcal F_t)\)-adapted and
			\(
			X(\cdot),\,V(\cdot)\in C([t_0,t],\mathbb{H})
			\)  almost surely for every  \(t>t_0;\)
			
			\item for every \(t>t_0\),
			\[
			\int_{t_0}^{t}\alpha(s)\|V(s)\|\,ds<+\infty,
			\quad
			\int_{t_0}^{t}\beta(s)\|R_\lambda(X(s))\|\,ds<+\infty,
			\quad
			\int_{t_0}^{t}
			\|\Phi(s,X(s))\|_{\mathcal L_2(\mathbb{U}_Q,\mathbb{H})}^2\,ds
			<+\infty
			\,\,\, \text{almost surely};
			\]
			
			\item for every \(t\ge t_0\), the following identities hold almost surely:
			\begin{align*}
				X(t) &= X_0 + \int_{t_0}^t V(s)\,ds,\\
				V(t) &= V_0 + \int_{t_0}^t \bigl(-\alpha(s)V(s)-\beta(s)R_\lambda(X(s))\bigr)\,ds
				+ \int_{t_0}^t \Phi(s,X(s))\,dW(s).
			\end{align*}
		\end{enumerate}
	\end{definition}
	
	For the monotone inclusion problem \eqref{eq:MI}, we impose the following assumptions on the operators \(F\) and \(A\).
	
	\begin{assumption}\label{ass:H1}
		The following conditions hold:
		\begin{enumerate}[label=\textup{(\roman*)}]
			
			\item \(F:\mathbb{H}\to\mathbb{H}\) is \(\gamma_F\)-monotone and \(L\)-Lipschitz continuous.
			
			\item \(A:\mathbb{H}\rightrightarrows\mathbb{H}\) is maximally \(\gamma_A\)-monotone.
			
			\item The operator \(A+F\) is \(\gamma\)-strongly monotone for some \(\gamma>0\).
			
		\end{enumerate}
	\end{assumption}

	\begin{remark}\rm{} \label{rem:converse_strong_mono}
		If \(A\) is maximally \(\gamma_A\)-monotone and \(F\) is \(\gamma_F\)-monotone, then for all \(x,y\in\mathbb{H}\),
		\[
		\langle (A+F)(x)-(A+F)(y),x-y\rangle
		\ge
		(\gamma_A+\gamma_F)\|x-y\|^2.
		\]
		Thus, \(\gamma_A+\gamma_F>0\) is sufficient, but not necessary, for
		the strong monotonicity of \(A+F\). Indeed, for
		\[
		A(x)=
		\begin{pmatrix}
			2 & 0\\
			0 & 0
		\end{pmatrix}x,
		\quad
		F(x)=
		\begin{pmatrix}
			0 & -1\\
			1 & 1
		\end{pmatrix}x,
		\]
		we have \(\gamma_A=\gamma_F=0\), whereas \(A+F\) is
		\(1\)-strongly monotone. Moreover,
		Example~\ref{ex:ssfbds-negative-negative-3d} shows that \(A+F\) may
		remain strongly monotone even when \(\gamma_A+\gamma_F<0\).
		
		Therefore, directly assuming the strong monotonicity of \(A+F\),
		as in Assumption~\ref{ass:H1}, yields a more general framework and
		allows even both \(A\) and \(F\) to be weakly monotone. Such settings
		fall outside the scope of \cite{dao2019,guo2018,guo2017,tran2024},
		where convergence results for  \eqref{eq:MI} are established under the stronger requirement \(\gamma_A+\gamma_F>0\).
	\end{remark}
	
	In this section, we investigate the almost sure convergence and convergence in expectation of the trajectories generated by \eqref{eq:ssfbds} toward the solution of the monotone inclusion problem \eqref{eq:MI}. We begin by establishing several important results that will be used in the subsequent analysis.
	
	The following proposition provides a fundamental estimate that will be used repeatedly in the proofs of the almost sure and mean-square convergence theorems.
	\begin{proposition}\label{prop:residual-estimate-ssfbds}
		Assume that Assumption \ref{ass:H1} holds, and let \(\lambda>0\) be such that \(1+\lambda\gamma_A>0\). For each \(x\in\mathbb{H}\), define \(R_\lambda(x):=x-J_{\lambda A}(x-\lambda F(x)).\)
		Then there exists a unique  solution  \(x^* \in \mathcal{M}\) such that the following statements hold:
		\begin{enumerate}[label=\textup{(\roman*)}]
			
			\item For every \(a>0\) and every \(x\in\mathbb{H}\),
			\begin{equation}\label{eq:residual-main-1}
				\frac{1}{\lambda}\,\langle R_\lambda(x),\,x-x^*\rangle_{\mathbb{H}}
				\ge
				\left(\frac{1}{\lambda}-\frac{1}{2a}\right)\|R_\lambda(x)\|^2
				+
				\left(\gamma-\frac{L^2a}{2}\right)
				\|J_{\lambda A}(x-\lambda F(x)) - x^*\|^2.
			\end{equation}
			
			\item If \(a>0\) satisfies \(a\le \frac{2\gamma}{L^2},
			\,\,
			\lambda\le 2a,\)
			then, for every \(x\in\mathbb{H}\),
			\begin{equation}\label{eq:residual-main-2}
				\langle R_\lambda(x),\,x-x^*\rangle_{\mathbb{H}}
				\ge
				\left(1-\frac{\lambda}{2a}\right)\|R_\lambda(x)\|^2.
			\end{equation}
			
			\item If \(a>0\) satisfies \(a<\frac{2\gamma}{L^2},
			\,\,
			\lambda<2a,\)
			then, for every \(x\in\mathbb{H}\),
			\begin{equation}\label{eq:residual-main-3}
				\left(1-\frac{\lambda}{2a}\right)\|R_\lambda(x)\|
				\le
				\|x-x^*\|
				\le
				\left(
				\frac{2}{\lambda(2\gamma-a L^2)}+2
				\right)\|R_\lambda(x)\|.
			\end{equation}
			
		\end{enumerate}
	\end{proposition}
	
	\vspace{-0.4cm}
	\paragraph{}
	\noindent
	\textbf{Proof}
	Let us define the shifted operators \(\widetilde F:=F-\gamma_F I,
	\,\,
	\widetilde A:=A-\gamma_A I.\)
	By Assumption~\ref{ass:H1}, the operator \(F\) is \(\gamma_F\)-monotone and \(L\)-Lipschitz continuous on \(\mathbb{H}\). Hence, \(F\) is continuous and has full domain, and therefore is maximally \(\gamma_F\)-monotone by \cite[Proposition~3.5(ii)]{dao2019}. It then follows from \cite[Lemma~3.2(ii)]{dao2019} that \(\widetilde F\) is maximally monotone.
	
	Similarly, since \(A\) is maximally \(\gamma_A\)-monotone, \cite[Lemma~3.2(ii)]{dao2019} implies that \(\widetilde A\) is maximally monotone. Since \(\widetilde F\) has full domain, the sum \(\widetilde A+\widetilde F\) is maximally monotone by \cite[Corollary~25.5]{bookcombettes}. Consequently,
	\[
	A+F=(\widetilde A+\widetilde F)+(\gamma_A+\gamma_F)I
	\]
	is maximally \((\gamma_A+\gamma_F)\)-monotone.
	Moreover, by Assumption~\ref{ass:H1}, the operator \(A+F\) is \(\gamma\)-strongly monotone with \(\gamma>0\). Hence, \(A+F\) is both maximally monotone and strongly monotone. Therefore, by \cite[Corollary~23.37]{bookcombettes}, the solution set \(\mathcal M=\operatorname{zer}(A+F)\)
	is a singleton. Thus, there exists a unique solution \(x^*\in\mathcal M\).

	\vspace{-0.6cm}
	\paragraph{}
	\noindent
	\textbf{Proof of (i)}
	Fix \(x\in\mathbb{H}\), and set
	\(y:=J_{\lambda A}(x-\lambda F(x)).\)
	Then
	\[
	x-y=R_\lambda(x),
	\quad
	\frac{1}{\lambda}(x-y)-F(x)\in A(y).
	\]
	Adding \(F(y)\) to both sides gives
	\[
	\frac{1}{\lambda}(x-y)-F(x)+F(y)\in (A+F)(y).
	\]
	On the other hand, since \(x^*\in\mathcal M\), we have \(0\in(A+F)(x^*).\)
	By the \(\gamma\)-strong monotonicity of \(A+F\),
	\[
	\left\langle
	y-x^*,
	\frac{1}{\lambda}(x-y)-F(x)+F(y)
	\right\rangle_{\mathbb{H}}
	\ge
	\gamma\|y-x^*\|^2.
	\]
	Equivalently,
	\[
	\frac{1}{\lambda}\langle x-y,\,y-x^*\rangle_{\mathbb{H}}
	\ge
	\gamma\|y-x^*\|^2
	+
	\langle F(x)-F(y),\,y-x^*\rangle_{\mathbb{H}}.
	\]
	Using
	\(\langle x-y,\,x-x^*\rangle
	=
	\langle x-y,\,x-y\rangle
	+
	\langle x-y,\,y-x^*\rangle,\)
	we obtain
	\begin{equation}\label{eq:aux-res-1-rewrite}
		\frac{1}{\lambda}\langle R_\lambda(x),\,x-x^*\rangle_{\mathbb{H}}
		\ge
		\frac{1}{\lambda}\|R_\lambda(x)\|^2
		+
		\gamma\|y-x^*\|^2
		+
		\langle F(x)-F(y),\,y-x^*\rangle_{\mathbb{H}}.
	\end{equation}
	By the Lipschitz continuity of \(F\) and Young's inequality,
	\begin{align*}
		\langle F(x)-F(y),\,y-x^*\rangle_{\mathbb{H}}
		&\ge
		-\|F(x)-F(y)\|\,\|y-x^*\|\\
		&\ge
		-L\|x-y\|\,\|y-x^*\|\\
		&\ge
		-\frac{1}{2a}\|x-y\|^2
		-\frac{L^2a}{2}\|y-x^*\|^2.
	\end{align*}
	Substituting this estimate into \eqref{eq:aux-res-1-rewrite}, we obtain
	\[
	\frac{1}{\lambda}\,\langle R_\lambda(x),\,x-x^*\rangle_{\mathbb{H}}
	\ge
	\left(\frac{1}{\lambda}-\frac{1}{2a}\right)\|R_\lambda(x)\|^2
	+
	\left(\gamma-\frac{L^2a}{2}\right)\|y-x^*\|^2.
	\]
	Since \(y=J_{\lambda A}(x-\lambda F(x))\), this is exactly
	\eqref{eq:residual-main-1}.
	
	\vspace{-0.4cm}
	\paragraph{}
	\noindent	
	\textbf{Proof of (ii)}
	Under the assumptions of the proposition, multiplying
	\eqref{eq:residual-main-1} by \(\lambda>0\) gives
	\[
	\langle R_\lambda(x),x-x^*\rangle_{\mathbb H}
	\ge
	\left(1-\frac{\lambda}{2a}\right)
	\|R_\lambda(x)\|^2,
	\]
	which is precisely \eqref{eq:residual-main-2}.
	\vspace{-0.4cm}
	\paragraph{}
	\noindent
	\textbf{Proof of (iii)}
	Since \(a<\frac{2\gamma}{L^2}\) and \(\lambda<2a\), the assumptions of part~\textup{(ii)} are satisfied, and estimate~\eqref{eq:residual-main-2} holds. Hence, by the Cauchy-Schwarz inequality,
	\[
	\left(1-\frac{\lambda}{2a}\right)\|R_\lambda(x)\|
	\le
	\|x-x^*\|.
	\]
	
	To prove the upper bound, set \(b:=\gamma-\frac{L^2a}{2}
	=\frac{2\gamma-a L^2}{2}>0.\)
	Since \(\lambda<2a\), we have \(\frac{1}{\lambda}-\frac{1}{2a}>0.\)
	Hence, using \eqref{eq:residual-main-1} and discarding the nonnegative residual term, we obtain
	\[
	b\,\|y-x^*\|^2
	\le
	\frac{1}{\lambda}\,\langle R_\lambda(x),\,x-x^*\rangle
	\le
	\frac{1}{\lambda}\|R_\lambda(x)\|\,\|x-x^*\|.
	\]
	From the identity \(x-x^*=R_\lambda(x)+y-x^*\), we obtain
	\begin{equation}\label{eq:resolvent-bound}
		b\,\|y-x^*\|^2
		\le
		\frac{1}{\lambda}\|R_\lambda(x)\|\bigl(\|R_\lambda(x)\|+\|y-x^*\|\bigr).
	\end{equation}
	Now set, \(q:=\|R_\lambda(x)\|,
	\,\,
	s:=\|y-x^*\|.\)
	Then \eqref{eq:resolvent-bound} becomes
	\[
	b s^2 \le \frac{1}{\lambda}q(q+s),
	\quad\text{that is,}\quad
	\lambda b\,s^2 - q s - q^2 \le 0.
	\]
	Then \eqref{eq:resolvent-bound} becomes \(	\lambda b\,s^2-qs-q^2\le0.\)
	Hence,
	\[
	s\le
	\frac{1+\sqrt{1+4\lambda b}}{2\lambda b}\,q
	\le
	\left(\frac{1}{\lambda b}+1\right)q,
	\]
	where we used \(\sqrt{1+4\lambda b}\le1+2\lambda b\). Consequently,
	\[
	\|x-x^*\|
	\le q+s
	\le
	\left(\frac{1}{\lambda b}+2\right)q.
	\]
	Recalling the definition of \(b\), we obtain
	\[
	\|x-x^*\|
	\le
	\left(
	\frac{2}{\lambda(2\gamma-a L^2)}+2
	\right)\|R_\lambda(x)\|,
	\]
	which proves the upper bound in \eqref{eq:residual-main-3}.
	
	\hfill \(\square\)

	\paragraph{}
	The following lemma plays a key role in the proof of Theorem~\ref{thm:asymptotic-ssfbds}\textup{(ii)}.
	
	\begin{lemma}\label{lem:variable-alpha-limit}
		Let \(t_0\ge 0\), and let \(r:[t_0,+\infty)\to \mathbb R\) be a function such that \(	\lim_{t\to+\infty} r(t)=r_\infty>0.\)
		Let \(\phi:[t_0,+\infty)\to \mathbb R\) be an stochastic process with
		\[
		\phi(t)=\phi(t_0)+\int_{t_0}^t \psi(s)\,ds
		\quad \text{almost surely,}
		\]
		for some process \(\psi\), and assume that \(\lim_{t\to+\infty}\bigl(r(t)\phi(t)+\psi(t)\bigr)=\ell\in\mathbb R
		\quad \text{almost surely.}\)
		Then
		\[
		\lim_{t\to+\infty}\phi(t)=\frac{\ell}{r_\infty}
		\quad \text{almost surely.}
		\]
	\end{lemma}
	
	\vspace{-0.6cm}
	\paragraph{}
	\noindent
	\textbf{Proof}
	Let \(\Omega\) be a measurable set with \(\mathbb P(\Omega)=1\) such that for every \(\omega\in\Omega\) and every \(t\ge t_0\),
	\[
	\phi(\omega,t)=\phi(\omega,t_0)+\int_{t_0}^t \psi(\omega,s)\,ds, \quad
	\text{and} \quad \lim_{t\to+\infty}\bigl(r(t)\phi(\omega,t)+\psi(\omega,t)\bigr)=\ell.
	\]
	Fix \(\omega\in\Omega\). For simplicity of notation, we omit \(\omega\) and write \(\phi(t)\) and \(\psi(t)\).
	Set  \(\zeta(t):=\phi(t)-\frac{\ell}{r_\infty},
	\quad t\ge t_0.\)
	Then, for every \(t\ge t_0\),
	\begin{align*}
		r(t)\zeta(t)+\psi(t)
		=
		r(t)\phi(t)+\psi(t)-r(t)\frac{\ell}{r_\infty}.
	\end{align*}
	Since \(r(t)\phi(t)+\psi(t)\to \ell\) and \(r(t)\to r_\infty\), it follows that \(r(t)\zeta(t)+\psi(t)\to 0 \quad \text{as } t\to+\infty.\)
	Therefore, for every \(\varepsilon>0\), there exists \(T\ge t_0\) such that
	\[
	|r(t)\zeta(t)+\psi(t)|<\varepsilon
	\quad \text{and} \quad
	r(t)\ge \frac{r_\infty}{2}>0,
	\quad \forall t\ge T.
	\]
	
	Define \(A(t):=\int_{T}^{t}r(s)\,ds,
	\quad \text{for} \quad t\ge T,\)
	and consider the function
	\[
	F: \mathbb R\times [T,+\infty)\to \mathbb R,
	\quad
	F(\phi,t):=e^{A(t)}\left(\phi-\frac{\ell}{r_\infty}\right).
	\]
	Since \(d\phi(t)=\psi(t)\,dt\), the process \(\phi\) has finite variation and hence \(d[\phi]_t=0\). Therefore, It\^o's formula gives, for every \(t\ge T\),
	\begin{align*}
		dF(\phi(t),t)
		&=
		\frac{\partial F}{\partial t}(\phi(t),t)\,dt
		+
		\frac{\partial F}{\partial \phi}(\phi(t),t)\,d\phi(t)
		+
		\frac12\frac{\partial^2 F}{\partial \phi^2}(\phi(t),t)\,d[\phi]_t\\
		&=
		r(t)e^{A(t)}
		\left(\phi(t)-\frac{\ell}{r_\infty}\right)dt
		+
		e^{A(t)}\psi(t)\,dt\\
		&=
		e^{A(t)}\bigl(r(t)\zeta(t)+\psi(t)\bigr)\,dt.
	\end{align*}
	Integrating from \(T\) to \(t\ge T\),
	\[
	e^{A(t)}\zeta(t)-\zeta(T)
	=
	\int_T^t e^{A(s)}\bigl(r(s)\zeta(s)+\psi(s)\bigr)\,ds,
	\]
	hence
	\[
	|e^{A(t)}\zeta(t)-\zeta(T)|
	\le
	\varepsilon\int_T^t e^{A(s)}\,ds.
	\]
	Since \(r(s)\ge \frac{r_\infty}{2}\) for \(s\ge T\),
	\[
	\int_T^t e^{A(s)}\,ds
	\le
	\frac{2}{r_\infty}\bigl(e^{A(t)}-1\bigr),
	\]
	and therefore
	\[
	|e^{A(t)}\zeta(t)-\zeta(T)|
	\le
	\frac{2\varepsilon}{r_\infty}\bigl(e^{A(t)}-1\bigr).
	\]
	Consequently,
	\[
	|\zeta(t)|
	\le
	\frac{2\varepsilon}{r_\infty}\bigl(1-e^{-A(t)}\bigr)
	+
	e^{-A(t)}|\zeta(T)|.
	\]
	Since \(r(s)\ge r_\infty/2\) for all \(s\ge T\), we have
	\[
	A(t)=\int_T^t r(s)\,ds
	\ge
	\frac{r_\infty}{2}(t-T)\to+\infty,
	\]
	and hence \(e^{-A(t)}\to 0\) as \(t\to+\infty\). It follows that
	\[
	\limsup_{t\to+\infty}|\zeta(t)|
	\le
	\frac{2\varepsilon}{r_\infty}.
	\]
	since  \(\varepsilon>0\) is arbitrary, we obtain \(\zeta(t)\to 0\), i.e.,
	\(\phi(t)\to \frac{\ell}{r_\infty}.\)
	Hence, the conclusion holds almost surely.
	\hfill \(\square\)
	
	\paragraph{}
	Furthermore, the following It\^o formula provides the fundamental tool for the Lyapunov
	analysis of the stochastic  inertial system \eqref{eq:ssfbds}.
	Since the system is second order in time, the natural state variable is the pair
	\((X,V)\in \mathbb{H}\times\mathbb{H}\), and the Lyapunov functional is defined
	on the product Hilbert space.

	\begin{proposition}\label{prop:ito-ssfbds}
		Let \((X(t),V(t))\) be a solution of \eqref{eq:ssfbds}, and let
		\(\psi:[t_0,+\infty)\times\mathbb{H}\times\mathbb{H}\to\mathbb{R}\)
		be such that \(\psi(\cdot,x,v)\in C^1([t_0,+\infty))\) for every
		\((x,v)\in\mathbb{H}\times\mathbb{H}\), and
		\(\psi(t,\cdot,\cdot)\in C^2(\mathbb{H}\times\mathbb{H})\)
		for every \(t\ge t_0\) in the Fréchet sense.
		Then  \(\psi(t,X(t),V(t))\) is an It\^o process, and for all \(t\ge t_0\),
		\begin{align}
			\psi(t,X(t),V(t))
			&= \psi(t_0,X_0,V_0)
			+ \int_{t_0}^t \frac{\partial\psi}{\partial s}(s,X(s),V(s))\,ds \notag\\
			&\quad + \int_{t_0}^t
			\langle \nabla_x\psi(s,X(s),V(s)),V(s)\rangle_{\mathbb{H}}\,ds \notag\\
			&\quad + \int_{t_0}^t
			\langle \nabla_v\psi(s,X(s),V(s)),
			-\alpha(s)V(s)-\beta(s)R_\lambda(X(s))\rangle_{\mathbb{H}}\,ds \notag\\
			&\quad + \int_{t_0}^t
			\langle \Phi(s,X(s))^{*}\nabla_v\psi(s,X(s),V(s)),
			\,dW(s)\rangle_{\mathbb{U}} \notag\\
			&\quad + \frac12\int_{t_0}^t
			\operatorname{Tr}\!\Bigl[
			\Phi(s,X(s))
			\,Q\,
			\Phi(s,X(s))^{*}
			\nabla^2_{vv}\psi(s,X(s),V(s))
			\Bigr]\,ds .
			\label{eq:ito-ssfbds}
		\end{align}
		moreover, if \(\mathbb E[\psi(t_0,X_0,V_0)]<+\infty\) and for every \(T>t_0\),
		\[
		\mathbb E\!\left[\int_{t_0}^T
		\|Q^{1/2}\Phi(s,X(s))^{*}\nabla_v\psi(s,X(s),V(s))\|_{\mathbb{U}}^{2}
		\,ds\right]<+\infty,
		\]
		then the stochastic integral 
		\[
		\int_{t_0}^t
		\langle \Phi(s,X(s))^{*}\nabla_v\psi(s,X(s),V(s)),
		\,dW(s)\rangle_{\mathbb{U}}
		\]
		is a continuous
		square-integrable martingale with expected value \(0\) . Consequently,
		\begin{align}
			\mathbb E[\psi(t,X(t),V(t))]
			&= \mathbb E[\psi(t_0,X_0,V_0)] \notag\\
			&\quad + \mathbb E\!\left[\int_{t_0}^t
			\frac{\partial\psi}{\partial s}(s,X(s),V(s))\,ds\right] \notag\\
			&\quad + \mathbb E\!\left[\int_{t_0}^t
			\langle\nabla_x\psi(s,X(s),V(s)),V(s)\rangle_{\mathbb{H}}\,ds\right] \notag\\
			&\quad + \mathbb E\!\left[\int_{t_0}^t
			\langle\nabla_v\psi(s,X(s),V(s)),
			-\alpha(s)V(s)-\beta(s)R_\lambda(X(s))\rangle_{\mathbb{H}}\,ds\right] \notag\\
			&\quad + \frac12\,\mathbb E\!\left[\int_{t_0}^t
			\operatorname{Tr}\!\Bigl[
			\Phi(s,X(s))
			\,Q\,
			\Phi(s,X(s))^{*}
			\nabla^2_{vv}\psi(s,X(s),V(s))
			\Bigr]\,ds\right].
			\label{eq:expectation-ssfbds}
		\end{align}
	\end{proposition}
	\begin{remark} \rm{}
		Since \(\Phi(t,X(t))\in \mathcal L_2(\mathbb{U}_Q,\mathbb{H})\), the operator \(\Phi(t,X(t))Q^{1/2}\) is Hilbert-Schmidt from \(\mathbb{U}\) to \(\mathbb{H}\), so that the operator
		\(\Phi(t,X(t))\,Q\,\Phi(t,X(t))^{*}\) belongs to \(\mathcal L_1(\mathbb{H})\).
		Moreover, \(\nabla_{vv}^2\psi(t,X(t),V(t))\in \mathcal L(\mathbb{H})\) is bounded,
		because \(\psi(t,\cdot,\cdot)\) is twice Fr\'echet differentiable.
		Hence
		\[
		\Phi(t,X(t))\,Q\,\Phi(t,X(t))^{*}\nabla_{vv}^2\psi(t,X(t),V(t))
		\in \mathcal L_1(\mathbb{H}),
		\]
		so the trace term is well defined.
	\end{remark}
	\vspace{-0.6cm}
	\paragraph{}
	\noindent
	\textbf{Proof}
	We rewrite \eqref{eq:ssfbds} as a first-order system on \(\mathbb{H}\times\mathbb{H}\) by setting \(	Z(t):=\begin{pmatrix} X(t)\\ V(t)\end{pmatrix}.\)
	Then \(Z\) satisfies
	\[
	dZ(t)=b(t,Z(t))\,dt+\sigma(t,Z(t))\,dW(t),
	\]
	where
	\[
	b(t,Z)=\begin{pmatrix} V\\ -\alpha(t)V-\beta(t)R_\lambda(X)\end{pmatrix},
	\quad
	\sigma(t,Z)=\begin{pmatrix} 0\\ \Phi(t,X)\end{pmatrix}.
	\]
	Applying the infinite-dimensional It\^o formula (see Proposition~\ref{prop:ito-H}) to \(\psi(t,Z)\), we obtain
	\begin{align}
		d\psi(t,Z(t))
		&=
		\frac{\partial\psi}{\partial t}(t,Z(t))\,dt
		+
		\big\langle\nabla\psi(t,Z(t)),\,b(t,Z(t))\big\rangle\,dt \notag\\
		&\quad+
		\big\langle\sigma(t,Z(t))^{*}\nabla\psi(t,Z(t)),\,dW(t)\big\rangle_{\mathbb{U}}
		+
		\frac12
		\operatorname{Tr}\!\Bigl[
		Q^{1/2}\sigma(t,Z(t))^{*}\nabla^2\psi(t,Z(t))\,\sigma(t,Z(t))Q^{1/2}
		\Bigr]dt.
		\label{eq:product_ito}
	\end{align}
	Note that
	\[
	\big\langle\nabla\psi(t,Z(t)),b(t,Z(t))\big\rangle
	=
	\langle\nabla_x\psi(t,X(t),V(t)),V(t)\rangle
	+
	\langle\nabla_v\psi(t,X(t),V(t)),
	-\alpha(t)V(t)-\beta(t)R_\lambda(X(t))\rangle.
	\]
	and
	\begin{align*}
		\left\langle \sigma(t,Z(t))^{*}\nabla\psi(t,Z(t)),\,u\right\rangle_{\mathbb{U}}
		&=
		\left\langle \nabla\psi(t,Z(t)),\,\sigma(t,Z(t))u\right\rangle_{\mathbb{H}\times\mathbb{H}}\\
		&=
		\left\langle
		\begin{pmatrix}
			\nabla_x\psi\\
			\nabla_v\psi
		\end{pmatrix},
		\begin{pmatrix}
			0\\
			\Phi(t,X(t))u
		\end{pmatrix}
		\right\rangle_{\mathbb{H}\times\mathbb{H}}\\
		&=
		\langle \nabla_v\psi(t,X(t),V(t)),\,\Phi(t,X(t))u\rangle_{\mathbb{H}}\\
		&=
		\langle \Phi(t,X(t))^{*}\nabla_v\psi(t,X(t),V(t)),\,u\rangle_{\mathbb{U}}.
	\end{align*}
	Since this holds for every \(u\in\mathbb{U}\), we conclude that
	\[
	\sigma(t,Z(t))^{*}\nabla\psi(t,Z(t))
	=
	\Phi(t,X(t))^{*}\nabla_v\psi(t,X(t),V(t)).
	\]
	Thus,
	\[
	\big\langle\sigma(t,Z(t))^{*}\nabla\psi(t,Z(t)),\,dW(t)\big\rangle_{\mathbb{U}}
	=
	\langle \Phi(t,X(t))^{*}\nabla_v\psi(t,X(t),V(t)),\,dW(t)\rangle_{\mathbb{U}}.
	\]
	Using the block representation of the Hessian,
	\[
	\nabla^{2}\psi(t,Z(t))
	=
	\begin{pmatrix}
		\nabla^2_{xx}\psi(t,X(t),V(t)) & \nabla^2_{xv}\psi(t,X(t),V(t))\\
		\nabla^2_{vx}\psi(t,X(t),V(t)) & \nabla^2_{vv}\psi(t,X(t),V(t))
	\end{pmatrix},
	\]
	it follows that
	\[
	\nabla^{2}\psi(t,Z(t))(0,\Phi_t u)
	=
	\bigl(
	\nabla^2_{xv}\psi(t,X(t),V(t))\,\Phi_t u,\,
	\nabla^2_{vv}\psi(t,X(t),V(t))\,\Phi_t u
	\bigr).
	\]
	Now, for \(w\in\mathbb{U}\), we obtain
	\begin{align*}
		\Big\langle
		\nabla^{2}\psi(t,Z(t))\,\sigma(t,Z(t))u,\,
		\sigma(t,Z(t))w
		\Big\rangle_{\mathbb{H}\times\mathbb{H}}
		&=
		\Big\langle
		\nabla^2_{vv}\psi(t,X(t),V(t))\,\Phi_t u,\,
		\Phi_t w
		\Big\rangle_{\mathbb{H}}.
	\end{align*}
	By the definition of the adjoint operator, this shows that
	\[
	\sigma(t,Z(t))^{*}\,\nabla^{2}\psi(t,Z(t))\,\sigma(t,Z(t))
	=
	\Phi_t^{*}\,\nabla^2_{vv}\psi(t,X(t),V(t))\,\Phi_t
	\]
	as an operator on \(\mathbb{U}\). Therefore,
	\[
	\operatorname{Tr}\!\left[
	Q^{1/2}\sigma(t,Z(t))^{*}\,
	\nabla^{2}\psi(t,Z(t))\,
	\sigma(t,Z(t))Q^{1/2}
	\right]
	=
	\operatorname{Tr}\!\left[
	Q^{1/2}\Phi_t^{*}\,\nabla^2_{vv}\psi(t,X(t),V(t))\,\Phi_tQ^{1/2}
	\right].
	\]
	Using the cyclic property of the trace, we further obtain
	\[
	\operatorname{Tr}\!\left[
	Q^{1/2}\Phi_t^{*}\,\nabla^2_{vv}\psi(t,X(t),V(t))\,\Phi_tQ^{1/2}
	\right]
	=
	\operatorname{Tr}\!\left[
	\Phi(t,X(t))\,Q\,\Phi(t,X(t))^{*}\,
	\nabla^2_{vv}\psi(t,X(t),V(t))
	\right].
	\]
	Substituting the above identities into the It\^o formula \eqref{eq:product_ito}, we obtain
	\begin{align*}
		d\psi(t,Z(t))
		&=
		\frac{\partial\psi}{\partial t}(t,Z(t))\,dt
		+
		\langle\nabla_x\psi(t,X(t),V(t)),V(t)\rangle_{\mathbb{H}}\,dt\\
		&\quad+
		\langle\nabla_v\psi(t,X(t),V(t)),
		-\alpha(t)V(t)-\beta(t)R_\lambda(X(t))\rangle_{\mathbb{H}}\,dt\\
		&\quad+
		\langle \Phi(t,X(t))^{*}\nabla_v\psi(t,X(t),V(t)),
		\,dW(t)\rangle_{\mathbb{U}}\\
		&\quad+
		\frac12
		\operatorname{Tr}\!\Bigl[
		\Phi(t,X(t)) \,Q \,\Phi(t,X(t))^{*}
		\nabla^2_{vv}\psi(t,X(t),V(t))
		\Bigr]\,dt.
	\end{align*}
	Since \(Z(t)=(X(t),V(t))\), integrating from \(t_0\) to \(t\) yields \eqref{eq:ito-ssfbds}. \\
	Finally, under the stated integrability condition, it follows from It\^o's isometry that the stochastic integral
	\[
	\int_{t_0}^t
	\langle \Phi(s,X(s))^{*}\nabla_v\psi(s,X(s),V(s)),
	\,dW(s)\rangle_{\mathbb{U}}
	\]
	is a continuous square-integrable martingale starting from \(t_0\). In particular, for every \(t\ge t_0\),
	\[
	\mathbb E\!\left[
	\int_{t_0}^t
	\langle \Phi(s,X(s))^{*}\nabla_v\psi(s,X(s),V(s)),\,dW(s)\rangle_{\mathbb{U}}
	\right]=0.
	\]
	Taking expectations in \eqref{eq:ito-ssfbds} removes this martingale term and yields \eqref{eq:expectation-ssfbds}.
	\hfill \(\square\)

	\paragraph{}
	We now address the existence and uniqueness of strong solutions to \eqref{eq:ssfbds}, where the notion of a strong solution is understood in the sense of Definition~\ref{def:strong-ssfbds}.
	
	\begin{theorem} (Existence and Uniqueness)\label{thm:EU-SSFBDS}
		Let \(q\geq 2\), and consider the stochastic dynamical system
		\eqref{eq:ssfbds} with \(\mathcal F_{t_0}\)-measurable initial data \((X_0,V_0)\in L^q(\Omega;\mathbb{H}\times\mathbb{H}).\) Assume that the coefficient functions
		\(\alpha,\beta:[t_0,+\infty)\to\mathbb{R}_+\) are measurable and locally bounded, the diffusion coefficient \(\Phi\) satisfies Assumption~\ref{ass:H2}, \(A:\mathbb{H}\rightrightarrows\mathbb{H}\) is maximally \(\gamma_A\)-monotone, \(F:\mathbb{H}\to\mathbb{H}\) is \(\gamma_F\)-monotone and \(L\)-Lipschitz continuous, and \(\lambda>0\) satisfies \(1+\lambda\gamma_A>0\). Then, there exists a unique strong solution
		\(
		(X,V)\in S^{\,q}_{\mathbb{H}\times\mathbb{H}}[t_0]
		\)
		of \eqref{eq:ssfbds}.
	\end{theorem}
	\vspace{-0.6cm}
	\paragraph{}
	\noindent
	\textbf{Proof}
	Fix \(T>0\). We reformulate \eqref{eq:ssfbds} as a stochastic differential equation
	on the product Hilbert space \(\mathbb{H}\times\mathbb{H}\). Define \(	Z(t):=
	\begin{pmatrix}
		X(t)\\
		V(t)
	\end{pmatrix},
	\quad t\in[t_0,T].\)
	Then \(Z\) satisfies
	\begin{equation}\label{eq:Z-SDE}
		dZ(t)=b(t,Z(t))\,dt+\sigma(t,Z(t))\,dW(t),
	\end{equation}
	where, for \(Z=(X,V)\in\mathbb{H}\times\mathbb{H}\),
	\[
	b(t,Z(t)):=
	\begin{pmatrix}
		V(t)\\
		-\alpha(t)V(t)-\beta(t)R_\lambda(X(t))
	\end{pmatrix},
	\quad
	\sigma(t,Z(t)):=
	\begin{pmatrix}
		0\\
		\Phi(t,X(t))
	\end{pmatrix}.
	\]
	We shall verify the assumptions of Theorem~\ref{thm:exist-unique-H} with
	\(\mathbb{H}\times\mathbb{H}\) in place of \(\mathbb{H}\).
	Since \(A\) is maximally \(\gamma_A\)-monotone and \(1+\lambda\gamma_A>0\),
	Lemma~\ref{lem:resolvent-gamma-monotone} ensures that \(J_{\lambda A}\) is
	single-valued on \(\mathbb{H}\). Moreover, for all \(x,y\in\mathbb{H}\),
	\begin{equation}\label{eq:resolvent-lip-eu}
		\|J_{\lambda A}(x)-J_{\lambda A}(y)\|
		\le \frac{1}{1+\lambda\gamma_A}\|x-y\|.
	\end{equation}
	Hence, for all \(x_1,x_2\in\mathbb{H}\),
	\begin{align}
		\|R_\lambda(x_1)-R_\lambda(x_2)\|
		&=
		\|x_1-x_2
		-\bigl(J_{\lambda A}(x_1-\lambda F(x_1))
		-J_{\lambda A}(x_2-\lambda F(x_2))\bigr)\| \notag\\
		&\le
		\|x_1-x_2\|
		+\frac{1}{1+\lambda\gamma_A}
		\|(x_1-\lambda F(x_1))-(x_2-\lambda F(x_2))\| \notag\\
		&\le
		\left(1+\frac{1+\lambda L}{1+\lambda\gamma_A}\right)\|x_1-x_2\|.
		\label{eq:Rlambda-global-lip}
	\end{align}
	Therefore \(R_\lambda\) is globally Lipschitz on \(\mathbb{H}\) with constant \(L_{R}:=
	1+\frac{1+\lambda L}{1+\lambda\gamma_A}.\)

	We first verify condition \textup{(i)(a)} of Theorem~\ref{thm:exist-unique-H}.
	Let \(Z=(X,V)\in C([t_0,T],\mathbb{H}\times\mathbb{H})\). Then, for every
	\(t\in[t_0,T]\) and \(\omega\in\Omega\),
	\begin{align}
		&\|b(t,Z(\omega,t))\|_{\mathbb{H}\times\mathbb{H}}
		+
		\|\sigma(t,Z(\omega,t))\|_{\mathcal L_2(\mathbb{U}_Q,\mathbb{H}\times\mathbb{H})} \notag\\
		&\quad=
		\left\|
		\begin{pmatrix}
			V(\omega,t)\\
			-\alpha(t)V(\omega,t)-\beta(t)R_\lambda(X(\omega,t))
		\end{pmatrix}
		\right\|_{\mathbb{H}\times\mathbb{H}}
		+
		\|\Phi(t,X(\omega,t))\|_{\mathcal L_2(\mathbb{U}_Q,\mathbb{H})} \notag\\
		&\quad=
		\Big(
		\|V(\omega,t)\|^2
		+
		\|-\alpha(t)V(\omega,t)-\beta(t)R_\lambda(X(\omega,t))\|^2
		\Big)^{1/2}
		+
		\|\Phi(t,X(\omega,t))\|_{\mathcal L_2(\mathbb{U}_Q,\mathbb{H})} \notag\\
		&\quad\le
		\Big(
		\|V(\omega,t)\|^2
		+
		2|\alpha(t)|^2\|V(\omega,t)\|^2
		+
		2|\beta(t)|^2\|R_\lambda(X(\omega,t))\|^2
		\Big)^{1/2} \notag\\
		&\quad
		+
		\|\Phi(t,X(\omega,t))\|_{\mathcal L_2(\mathbb{U}_Q,\mathbb{H})} \notag\\
		&\quad\le
		\sqrt{1+2|\alpha(t)|^2}\,\|V(\omega,t)\|
		+
		\sqrt{2}\,|\beta(t)|\,\|R_\lambda(X(\omega,t))\|
		+
		\|\Phi(t,X(\omega,t))\|_{\mathcal L_2(\mathbb{U}_Q,\mathbb{H})}.
		\label{eq:ba-estimate-a}
	\end{align}
	Since \(\alpha\) and \(\beta\) are locally bounded, for any fixed \(T>0\) define
	\begin{equation}\label{eq:alpha-beta-T}
		\alpha_T:=\sup_{t_0\le s\le T}|\alpha(s)|,
		\quad
		\beta_T:=\sup_{t_0\le s\le T}|\beta(s)|,
	\end{equation}
	which are finite. Hence, for all \(t\in[t_0,T]\),
	\[
	|\alpha(t)|\le \alpha_T,
	\quad
	|\beta(t)|\le \beta_T,
	\quad
	\sqrt{1+2|\alpha(t)|^2}\le \sqrt{1+2\alpha_T^2}.
	\]
	By \eqref{eq:Rlambda-global-lip}, taking \(x_1=X(\omega,t)\) and \(x_2=0\), we obtain
	\begin{equation}\label{eq:Rlambda-growth}
		\|R_\lambda(X(\omega,t))\|
		\le
		L_R\|X(\omega,t)\|+\|R_\lambda(0)\|.
	\end{equation}
	On the other hand, by Assumption~\ref{ass:H2},
	\[
	\|\Phi(t,X(\omega,t))\|_{\mathcal L_2(\mathbb{U}_Q,\mathbb{H})}
	\le
	\|\Phi(t,0)\|_{\mathcal L_2(\mathbb{U}_Q,\mathbb{H})}
	+
	C_\Phi\|X(\omega,t)\|.
	\]
	Using the uniform boundedness of \(\Phi\), we further have
	\[
	\|\Phi(t,0)\|_{\mathcal L_2(\mathbb{U}_Q,\mathbb{H})}
	\le
	\sup_{x\in\mathbb{H}}\|\Phi(t,x)\|_{\mathcal L_2(\mathbb{U}_Q,\mathbb{H})}
	\le
	\mathfrak C,
	\]
	which yields
	\begin{equation}\label{eq:Phi-growth}
		\|\Phi(t,X(\omega,t))\|_{\mathcal L_2(\mathbb{U}_Q,\mathbb{H})}
		\le
		\mathfrak C + C_\Phi\|X(\omega,t)\|.
	\end{equation}
	Combining \eqref{eq:ba-estimate-a}-\eqref{eq:Phi-growth}, we obtain
	\begin{align}
		&\|b(t,Z(\omega,t))\|_{\mathbb{H}\times\mathbb{H}}
		+
		\|\sigma(t,Z(\omega,t))\|_{\mathcal L_2(\mathbb{U}_Q,\mathbb{H}\times\mathbb{H})} \notag\\
		&\quad\le
		\sqrt{1+2\alpha_T^2}\,\|V(\omega,t)\|
		+
		\bigl(\sqrt{2}\beta_T L_R + C_\Phi\bigr)\|X(\omega,t)\| \notag\\
		&\quad
		+
		\sqrt{2}\beta_T\|R_\lambda(0)\| + \mathfrak C \notag\\
		&\quad\le
		\ell_1\left(
		1+\sup_{t_0\le s\le T}\|Z(\omega,s)\|_{\mathbb{H}\times\mathbb{H}}
		\right),
		\label{eq:growth-i-a}
	\end{align}
	where
	\[
	\ell_1:=
	\max\Bigl\{
	\sqrt{1+2\alpha_T^2},
	\ \sqrt{2}\beta_T L_R + C_\Phi,
	\ \sqrt{2}\beta_T\|R_\lambda(0)\| + \mathfrak C
	\Bigr\}.
	\]
	Thus condition \textup{(i)(a)} of  Theorem~\ref{thm:exist-unique-H} holds.

	We next verify condition \textup{(i)(b)} of Theorem~\ref{thm:exist-unique-H}.
	Let \(Z_1=(X_1,V_1)\) and \(Z_2=(X_2,V_2)\) belong to
	\(C([t_0,T],\mathbb{H}\times\mathbb{H})\). Then, for every
	\(t\in[t_0,T]\) and \(\omega\in\Omega\),
	\begin{align}
		&\|b(t,Z_1(\omega,t))-b(t,Z_2(\omega,t))\|_{\mathbb{H}\times\mathbb{H}} \notag\\
		&\quad=
		\left\|
		\begin{pmatrix}
			V_1(\omega,t)-V_2(\omega,t)\\
			-\alpha(t)(V_1(\omega,t)-V_2(\omega,t))
			-\beta(t)\bigl(R_\lambda(X_1(\omega,t))-R_\lambda(X_2(\omega,t))\bigr)
		\end{pmatrix}
		\right\|_{\mathbb{H}\times\mathbb{H}} \notag\\
		&\quad\le
		\Big(
		(1+2|\alpha(t)|^2)\|V_1(\omega,t)-V_2(\omega,t)\|^2
		+
		2|\beta(t)|^2\|R_\lambda(X_1(\omega,t))-R_\lambda(X_2(\omega,t))\|^2
		\Big)^{1/2} \notag\\
		&\quad\le
		\Big(
		(1+2|\alpha(t)|^2)\|V_1(\omega,t)-V_2(\omega,t)\|^2
		+
		2|\beta(t)|^2 L_R^2 \|X_1(\omega,t)-X_2(\omega,t)\|^2
		\Big)^{1/2} \notag\\
		&\quad\le
		\sqrt{1+2\alpha_T^2+2\beta_T^2 L_R^2}\,
		\|Z_1(\omega,t)-Z_2(\omega,t)\|_{\mathbb{H}\times\mathbb{H}}.
		\notag
	\end{align}
	On the other hand, by Assumption~\ref{ass:H2},
	\[
	\|\sigma(t,Z_1(\omega,t))-\sigma(t,Z_2(\omega,t))\|_{\mathcal L_2(\mathbb{U}_Q,\mathbb{H}\times\mathbb{H})}
	=
	\|\Phi(t,X_1(\omega,t))-\Phi(t,X_2(\omega,t))\|
	\le
	C_\Phi \|Z_1(\omega,t)-Z_2(\omega,t)\|.
	\]
	Combining the above estimates, we obtain
	\begin{align}
		&\|b(t,Z_1(\omega,t))-b(t,Z_2(\omega,t))\|_{\mathbb{H}\times\mathbb{H}}
		+
		\|\sigma(t,Z_1(\omega,t))-\sigma(t,Z_2(\omega,t))\|_{\mathcal L_2} \notag\\
		&\quad\le
		\ell_2 \|Z_1(\omega,t)-Z_2(\omega,t)\|_{\mathbb{H}\times\mathbb{H}},
		\label{eq:lipschitz-i-b}
	\end{align}
	where
	\[
	\ell_2:=\sqrt{1+2\alpha_T^2+2\beta_T^2 L_R^2}+C_\Phi.
	\]
	Thus condition \textup{(i)(b)} of Theorem~\ref{thm:exist-unique-H} is satisfied.
	Therefore, by Theorem~\ref{thm:exist-unique-H}\textup{(i)}, there exists a unique strong solution \(Z=(X,V)\) on \([t_0,T]\). Since \(T>0\) is arbitrary, standard extension arguments yield a unique strong solution on \([t_0,+\infty)\).
	
	Moreover, the previous estimates imply the pointwise Lipschitz bound
	\begin{equation}\label{eq:pointwise-lipschitz-bsigma}
		\|b(t,Z_1)-b(t,Z_2)\|_{\mathbb{H}\times\mathbb{H}}
		+
		\|\sigma(t,Z_1)-\sigma(t,Z_2)\|_{\mathcal L_2(\mathbb{U}_Q,\mathbb{H}\times\mathbb{H})}
		\le
		\ell_2\|Z_1-Z_2\|_{\mathbb{H}\times\mathbb{H}},
	\end{equation}
	for all \(Z_1,Z_2\in\mathbb{H}\times\mathbb{H}\) and \(t\in[t_0,T]\).
	\noindent
	Hence, by Theorem~\ref{thm:exist-unique-H}\textup{(ii)}, it follows that
	\[
	(X,V)\in S_{\mathbb{H}\times\mathbb{H}}^q[t_0,T],
	\quad \text{for every } q\ge2.
	\]
	Since the above bounds hold on every finite interval, we conclude that
	\[
	(X,V)\in S_{\mathbb{H}\times\mathbb{H}}^q[t_0],
	\quad \text{for every } q\ge2.
	\]

	\hfill \(\square\)

	\paragraph{}
	In the preceding theorem, we established the existence and uniqueness of a strong solution to the system \eqref{eq:ssfbds}. While well-posedness is essential, our primary objective is to analyze the asymptotic behavior of the trajectories and determine whether they converge to a solution of the monotone inclusion problem \eqref{eq:MI}. We are now ready to state the main convergence results of this section.
	
	\subsection{Almost Sure Convergence of the Trajectories of \eqref{eq:ssfbds}}
	In this subsection, we establish the almost sure convergence of the trajectories generated by \eqref{eq:ssfbds} toward the solution of the monotone inclusion problem \eqref{eq:MI}. We begin with a proposition providing energy estimates and uniform moment bounds that will be used throughout the convergence analysis.
	\begin{proposition}(Energy estimates and uniform moment bounds)\label{prop:energy-ssfbds}
		Consider the stochastic second-order system~\eqref{eq:ssfbds} under
		Assumptions~\ref{ass:H1} and~\ref{ass:H2}. Let
		\((X_0,V_0)\in L^2(\Omega;\mathbb H\times\mathbb H)\) be
		\(\mathcal F_{t_0}\)-measurable.
		Assume that \(\alpha\in C^1([t_0,+\infty))\) is nonincreasing and
\(\beta:[t_0,+\infty)\to[0,+\infty)\) is measurable, subject to the bounds
\[
0<\underline{\alpha}
\leq\alpha(t)
\leq\overline{\alpha},
\quad
0\leq\beta(t)\leq\overline{\beta},
\quad t\geq t_0.
\]
		Assume that \(1+\lambda\gamma_A>0\), and suppose that there exist \(a>0\) and \(\eta\in(0,\underline{\alpha})\) such that
		\[
		a < \frac{2\gamma}{L^2},
		\quad
		0<\lambda<2a, \quad \text{and}  \quad	\overline{\beta}
		<
		4\eta(\underline{\alpha}-\eta)
		\left(1-\frac{\lambda}{2a}\right).
		\]
		Assume further that
		\(
		\Phi_\infty(t):=\sup_{x\in\mathbb{H}}\|\Phi(t,x)\|_{\mathcal L_2(\mathbb{U}_Q,\mathbb{H})}
		\in L^2([t_0,+\infty)).
		\)
		Then the unique strong solution \((X(t),V(t)) \in S^{\,2}_{\mathbb{H}\times\mathbb{H}}[t_0]\) to \eqref{eq:ssfbds} satisfies the following properties, where
		\(x^*\) denotes the unique solution of \eqref{eq:MI}:
		
		\begin{enumerate}[label=\textup{(\roman*)}]
			\item
			\(
			\mathbb E\!\left[\int_{t_0}^{+\infty}\|V(s)\|^2\,ds\right]<+\infty,
			\quad
			\mathbb E\!\left[\int_{t_0}^{+\infty}\beta(s)\|R_\lambda(X(s))\|^2\,ds\right]<+\infty.
			\)
			
			If, in addition, \(\beta(t)\ge \underline{\beta}>0\) for all \(t\ge t_0\), then
			\(
			\mathbb E\!\left[	\int_{t_0}^{+\infty}\|R_\lambda(X(s))\|^2\,ds \right]<+\infty.
			\)
			
			\item
			\(
			\sup_{t\ge t_0}\mathbb{E}\bigl[\|X(t)-x^*\|^2\bigr] < +\infty,
			\quad
			\sup_{t\ge t_0}\mathbb{E}\bigl[\|V(t)\|^2\bigr] < +\infty,
			\quad \text{and} \quad
			\sup_{t\ge t_0}\mathbb{E}\bigl[\|X(t)\|^2\bigr] < +\infty.
			\)
		\end{enumerate}
	\end{proposition}
	
	\vspace{-0.5cm}
	\paragraph{}
	\noindent
	\textbf{Proof of (i)}
	Fix \(x^*\in\mathcal M\) and \(\eta\in(0,\underline{\alpha})\) such that
	\[
	0< a < \frac{2\gamma}{L^2},
	\quad
	0<\lambda<2a, \quad \text{and}  \quad	\overline{\beta}
	<
	4\eta(\underline{\alpha}-\eta)
	\left(1-\frac{\lambda}{2a}\right),
	\]  and define the Lyapunov function
	\begin{equation}\label{eq:lyapunov-Psi-energy}
		\Psi_{\eta}(t,x,v)
		:=
		\frac12\|\eta(x-x^*)+v\|^2
		+\frac12\,\eta\bigl(\alpha(t)-\eta\bigr)\|x-x^*\|^2,
	\end{equation}
	for all \((t,x,v)\in [t_0,+\infty)\times\mathbb{H}\times\mathbb{H}\).
	Applying Proposition~\ref{prop:ito-ssfbds} to \eqref{eq:lyapunov-Psi-energy} along the trajectory \((X(t),V(t))\), we obtain, for every \(t\ge t_0\),
	\begin{align}
		\Psi_\eta(t,X(t),V(t))
		&= \Psi_\eta(t_0,X_0,V_0)
		+ \int_{t_0}^t \frac{\partial \Psi_\eta}{\partial s}(s,X(s),V(s))\,ds \notag\\
		&\quad + \int_{t_0}^t \big\langle \nabla_x \Psi_\eta(s,X(s),V(s)),V(s)\big\rangle\,ds \notag\\
		&\quad + \int_{t_0}^t \big\langle \nabla_v \Psi_\eta(s,X(s),V(s)),
		-\alpha(s)V(s)-\beta(s)R_\lambda(X(s))\big\rangle\,ds \notag\\
		&\quad + \int_{t_0}^t \big\langle \Phi(s,X(s))^{*}\nabla_v \Psi_\eta(s,X(s),V(s)),\,dW(s)\big\rangle \notag\\
		&\quad + \frac12 \int_{t_0}^t \operatorname{Tr}\!\Bigl[
		\Phi(s,X(s))\,Q\,\Phi(s,X(s))^{*}
		\nabla^2_{vv}\Psi_\eta(s,X(s),V(s))
		\Bigr]\,ds .
		\label{eq:ito-Psi-energy}
	\end{align}
	We compute
	\begin{align}
		\frac{\partial \Psi_\eta}{\partial t}(t,x,v)
		&= \frac12\,\eta\,\dot{\alpha}(t)\|x-x^*\|^2, \label{eq:dPsi-dt-energy}\\
		\nabla_x \Psi_\eta(t,x,v)
		&= \eta\bigl(\eta(x-x^*)+v\bigr)
		+\eta\bigl(\alpha(t)-\eta\bigr)(x-x^*), \label{eq:gradx-Psi-energy}\\
		\nabla_v \Psi_\eta(t,x,v)
		&= \eta(x-x^*)+v, \label{eq:gradv-Psi-energy}\\
		\nabla^2_{vv}\Psi_\eta(t,x,v)
		&= I. \label{eq:hessvv-Psi-energy}
	\end{align}
	Substituting \eqref{eq:dPsi-dt-energy}--\eqref{eq:hessvv-Psi-energy} into \eqref{eq:ito-Psi-energy} and simplifying, we obtain
	\allowdisplaybreaks
	\begin{align}
		\Psi_\eta(t,X(t),V(t))
		&= \Psi_\eta(t_0,X_0,V_0)
		+\frac{\eta}{2}\int_{t_0}^t
		\dot{\alpha}(s)\|X(s)-x^*\|^2\,ds
		\notag\\
		&\quad
		+\int_{t_0}^t
		\Big\langle
		\eta\bigl(\eta(X(s)-x^*)+V(s)\bigr)
		+\eta(\alpha(s)-\eta)(X(s)-x^*),
		V(s)
		\Big\rangle\,ds
		\notag\\
		&\quad
		+\int_{t_0}^t
		\Big\langle
		\eta(X(s)-x^*)+V(s),
		-\alpha(s)V(s)-\beta(s)R_\lambda(X(s))
		\Big\rangle\,ds
		\notag\\
		&\quad
		+\int_{t_0}^t
		\Big\langle
		\Phi(s,X(s))^*
		\bigl(\eta(X(s)-x^*)+V(s)\bigr),
		dW(s)
		\Big\rangle
		\notag\\
		&\quad
		+\frac12\int_{t_0}^t
		\|\Phi(s,X(s))\|_{\mathcal L_2(\mathbb{U}_Q,\mathbb{H})}^2\,ds
		\notag\\
		&=
		\Psi_\eta(t_0,X_0,V_0)
		\notag\\
		&\quad
		-\underbrace{
			\begin{aligned}[t]
				\int_{t_0}^t
				\Bigl[
				&(\alpha(s)-\eta)\|V(s)\|^2
				-\frac{\eta}{2}\dot{\alpha}(s)
				\|X(s)-x^*\|^2
				\\
				&\quad
				+\eta\beta(s)
				\langle X(s)-x^*,R_\lambda(X(s))\rangle
				\\
				&\quad
				+\beta(s)
				\langle V(s),R_\lambda(X(s))\rangle
				\Bigr]\,ds
			\end{aligned}
		}_{U_t}
		\notag\\
		&\quad
		+\underbrace{
			\int_{t_0}^t
			\Big\langle
			\Phi(s,X(s))^*
			\bigl(\eta(X(s)-x^*)+V(s)\bigr),
			dW(s)
			\Big\rangle
		}_{N_t}
		\notag\\
		&\quad
		+\underbrace{
			\frac12\int_{t_0}^t
			\|\Phi(s,X(s))\|_{\mathcal L_2(\mathbb{U}_Q,\mathbb{H})}^2\,ds
		}_{A_t}.
		\label{eq:ito-final-energy}
	\end{align}

	By Proposition~\ref{prop:ito-ssfbds}, the process \(N_t\) is a square-integrable martingale provided that, for every \(t\ge t_0\),
	\[
	\mathbb{E}\Bigl[\int_{t_0}^t
	\bigl\|Q^{1/2}\Phi(s,X(s))^{*}\bigl(\eta(X(s)-x^*)+V(s)\bigr)\bigr\|_{\mathbb{U}}^{2}\,ds\Bigr]
	< +\infty.
	\]
	To verify this condition, we first note that
	\begin{align*}
		&\mathbb{E}\!\left[\int_{t_0}^t
		\bigl\|Q^{1/2}\Phi(s,X(s))^{*}\bigl(\eta(X(s)-x^*)+V(s)\bigr)\bigr\|_{\mathbb{U}}^{2}\,ds\right] \\
		&\quad\le
		\mathbb{E}\!\left[\int_{t_0}^t
		\|\Phi(s,X(s))\|_{\mathcal L_2(\mathbb{U}_Q,\mathbb{H})}^{2}
		\bigl(4\eta^{2}\|X(s)\|^{2}+4\eta^{2}\|x^*\|^{2}+2\|V(s)\|^{2}\bigr)\,ds\right] \\
		&\quad\le
		\mathbb{E}\!\left[
		\Bigl(
		4\eta^{2}\sup_{s\in[t_0,t]}\|X(s)\|^{2}
		+
		2\sup_{s\in[t_0,t]}\|V(s)\|^{2}
		+
		4\eta^{2}\|x^*\|^{2}
		\Bigr)
		\int_{t_0}^t \Phi_\infty(s)^{2}\,ds
		\right].
	\end{align*}
	Since \((X,V)\in S^{\,2}_{\mathbb{H}\times\mathbb{H}}[t_0]\), we have
	\[
	\mathbb E\!\left[\sup_{s\in[t_0,t]}\|X(s)\|^{2}\right]<+\infty,
	\quad
	\mathbb E\!\left[\sup_{s\in[t_0,t]}\|V(s)\|^{2}\right]<+\infty.
	\]
	Furthermore, since \(\Phi_\infty\in L^2([t_0,+\infty))\).
	It follows that
	\[
	\mathbb{E}\!\left[\int_{t_0}^t
	\bigl\|Q^{1/2}\Phi(s,X(s))^{*}\bigl(\eta(X(s)-x^*)+V(s)\bigr)\bigr\|_{\mathbb{U}}^{2}\,ds\right]
	< +\infty.
	\]
	Thus \(N_t\) is a continuous square-integrable martingale. In particular, \(\mathbb E[N_t]=0,
	\quad \forall t\ge t_0.\)

	Define, for almost every \(s\geq t_0\),
	\begin{align}
		D_\eta(s)
		:={}&
		(\alpha(s)-\eta)\|V(s)\|^2
		-\frac{\eta}{2}\dot{\alpha}(s)
		\|X(s)-x^*\|^2
		\notag\\
		&\quad
		+\eta\beta(s)
		\langle X(s)-x^*,R_\lambda(X(s))\rangle
		\notag\\
		&\quad
		+\beta(s)
		\langle V(s),R_\lambda(X(s))\rangle.
		\label{eq:def-D-eta}
	\end{align}
	We now show that \(D_\eta(s)\) is nonnegative.
	Since
	\(a<\frac{2\gamma}{L^2}\) and \(\lambda<2a\),
	Proposition~\ref{prop:residual-estimate-ssfbds}\textup{(ii)} yields
	\begin{equation}\label{eq:residual-lower-bound}
		\langle R_\lambda(x),x-x^*\rangle_{\mathbb{H}}
		\geq
		\left(1-\frac{\lambda}{2a}\right)
		\|R_\lambda(x)\|^2,
		\quad x\in\mathbb{H}.
	\end{equation}
	Applying \eqref{eq:residual-lower-bound} with \(x=X(s)\), we obtain
	\begin{equation}\label{eq:residual-term-estimate-1}
		\eta\beta(s)
		\langle X(s)-x^*,R_\lambda(X(s))\rangle
		\geq
		\eta\beta(s)
		\left(1-\frac{\lambda}{2a}\right)
		\|R_\lambda(X(s))\|^2.
	\end{equation}
	
	Moreover, Proposition~\ref{prop:residual-estimate-ssfbds}\textup{(iii)}
	gives
	\[
	\left(1-\frac{\lambda}{2a}\right)
	\|R_\lambda(X(s))\|
	\leq
	\|X(s)-x^*\|.
	\]
	Therefore,
	\[
	\|X(s)-x^*\|^2
	\geq
	\left(1-\frac{\lambda}{2a}\right)^2
	\|R_\lambda(X(s))\|^2.
	\]
	Since \(\dot{\alpha}(s)\leq0\), we have
	\(-\frac{\eta}{2}\dot{\alpha}(s)\geq0\). Hence,
	\begin{equation}\label{eq:alpha-dot-residual}
		-\frac{\eta}{2}\dot{\alpha}(s)
		\|X(s)-x^*\|^2
		\geq
		-\frac{\eta}{2}\dot{\alpha}(s)
		\left(1-\frac{\lambda}{2a}\right)^2
		\|R_\lambda(X(s))\|^2.
	\end{equation}
	Furthermore, for every \(\varepsilon>0\), Young's inequality yields
	\begin{equation}\label{eq:residual-term-estimate-2}
		\beta(s)
		\langle V(s),R_\lambda(X(s))\rangle
		\geq
		-\frac{\beta(s)\varepsilon}{2}\|V(s)\|^2
		-\frac{\beta(s)}{2\varepsilon}
		\|R_\lambda(X(s))\|^2.
	\end{equation}
	Combining \eqref{eq:residual-term-estimate-1},
	\eqref{eq:alpha-dot-residual}, and
	\eqref{eq:residual-term-estimate-2} with
	\eqref{eq:def-D-eta}, we obtain
	\begin{align}
		D_\eta(s)
		&\geq
		\left(
		\alpha(s)-\eta-\frac{\beta(s)\varepsilon}{2}
		\right)\|V(s)\|^2
		\notag\\
		&\quad
		+
		\Bigg[
		\beta(s)
		\left(
		\eta\left(1-\frac{\lambda}{2a}\right)
		-\frac{1}{2\varepsilon}
		\right)
		-\frac{\eta}{2}\dot{\alpha}(s)
		\left(1-\frac{\lambda}{2a}\right)^2
		\Bigg]
		\|R_\lambda(X(s))\|^2.
		\label{eq:D-eta-first-lower-bound}
	\end{align}
	Since \(\overline{\beta}
	<
	4\eta(\underline{\alpha}-\eta)
	\left(1-\frac{\lambda}{2a}\right)\),
	it follows that
	\[
	\frac{1}{2\eta\left(1-\frac{\lambda}{2a}\right)}
	<
	\frac{2(\underline{\alpha}-\eta)}{\overline{\beta}}.
	\]
	Therefore, there exists \(\varepsilon>0\) such that
	\begin{equation}\label{eq:choice-epsilon-energy}
		\frac{1}{2\eta\left(1-\frac{\lambda}{2a}\right)}
		<
		\varepsilon
		<
		\frac{2(\underline{\alpha}-\eta)}{\overline{\beta}}.
	\end{equation}
	For this choice, define
	\begin{equation}\label{eq:def-cv-cr-energy}
		c_V:=\underline{\alpha}-\eta-\frac{\overline{\beta}\varepsilon}{2},
		\quad
		c_R:=\eta\left(1-\frac{\lambda}{2a}\right)-\frac{1}{2\varepsilon}.
	\end{equation}
	Then \(c_V>0\) and \(c_R>0\).
	Moreover, since \(\alpha(s)\ge \underline{\alpha}\) and \(\beta(s)\le \overline{\beta}\) for all \(s\ge t_0\), we have
	\begin{equation} \label{eq:V-term-bound}
		\alpha(s)-\eta-\frac{\beta(s)\varepsilon}{2}
		\ge
		c_V.
	\end{equation}
	Also, since \(\dot{\alpha}(s)\le 0\) and \(\eta\left(1-\frac{\lambda}{2a}\right)-\frac{1}{2\varepsilon}=c_R,\)
	we  have
	\begin{equation}\label{eq:R-term-bound}
		\beta(s)\left(\eta\left(1-\frac{\lambda}{2a}\right)-\frac{1}{2\varepsilon}\right)
		-
		\frac12\,\eta \dot{\alpha}(s) \left(1-\frac{\lambda}{2a}\right)^2
		\ge
		\beta(s)c_R.
	\end{equation}
	Substituting \eqref{eq:V-term-bound} and
	\eqref{eq:R-term-bound} into
	\eqref{eq:D-eta-first-lower-bound}, we obtain
	\begin{equation}\label{eq:D-eta-nonnegative}
			D_\eta(s)
			\geq
			c_V\|V(s)\|^2
			+c_R\beta(s)\|R_\lambda(X(s))\|^2
			\geq 0.
	\end{equation}
	This holds for almost every \(s\geq t_0\), almost surely. Therefore,
	\eqref{eq:ito-final-energy} yields
	\begin{align}
		\Psi_\eta(t,X(t),V(t))
		&\leq
		\Psi_\eta(t_0,X_0,V_0)
		-\int_{t_0}^t
		\Bigl[
		c_V\|V(s)\|^2
		+c_R\beta(s)\|R_\lambda(X(s))\|^2
		\Bigr]\,ds
		\notag\\
		&\quad
		+\int_{t_0}^t
		\Big\langle
		\Phi(s,X(s))^*
		\bigl(\eta(X(s)-x^*)+V(s)\bigr),
		dW(s)
		\Big\rangle
		\notag\\
		&\quad
		+\frac12\int_{t_0}^t
		\|\Phi(s,X(s))\|_{\mathcal L_2(\mathbb{U}_Q,\mathbb{H})}^2\,ds.
		\label{eq:ito-final-estimate-energy}
	\end{align}
	Now, taking expectations on both sides of \eqref{eq:ito-final-estimate-energy} and using the assumption
	\[
	\Phi_\infty(t):=\sup_{x\in\mathbb{H}}\|\Phi(t,x)\|_{\mathcal L_2(\mathbb{U}_Q,\mathbb{H})}
	\in L^2([t_0,+\infty)),
	\]
	we obtain
	\begin{align}
		\mathbb E\bigl[\Psi_\eta(t,X(t),V(t))\bigr]
		+
		\mathbb E\!\left[\int_{t_0}^t \Bigl(c_V \|V(s)\|^2 + c_R \beta(s)\|R_\lambda(X(s))\|^2\Bigr)\,ds\right]
		&\le \mathbb E\bigl[\Psi_\eta(t_0,X_0,V_0)\bigr] \notag\\
		&\quad
		+\frac12 \int_{t_0}^{+\infty} \Phi_\infty(s)^2\,ds
		<+\infty.
		\label{eq:uniform-bound-Psi-energy}
	\end{align}
	Consequently,
	\[
	\sup_{t\ge t_0}\mathbb E\bigl[\Psi_\eta(t,X(t),V(t))\bigr]<+\infty,
	\]
	\[
	\sup_{t\ge t_0}
	\mathbb E\!\left[\int_{t_0}^t \|V(s)\|^2\,ds\right]
	<+\infty,
	\quad \text{and} \quad
	\sup_{t\ge t_0}
	\mathbb E\!\left[\int_{t_0}^t \beta(s)\|R_\lambda(X(s))\|^2\,ds\right]
	<+\infty.
	\]
	For each \(\omega\in\Omega\), the functions
	\[
	t\mapsto \int_{t_0}^t \|V(s,\omega)\|^2\,ds,
	\quad
	t\mapsto \int_{t_0}^t \beta(s)\|R_\lambda(X(s,\omega))\|^2\,ds
	\]
	are nondecreasing on \([t_0,+\infty)\). Therefore, as \(t\to+\infty\),
	\[
	\int_{t_0}^t \|V(s,\omega)\|^2\,ds \uparrow \int_{t_0}^{+\infty} \|V(s,\omega)\|^2\,ds,
	\]
	and
	\[
	\int_{t_0}^t \beta(s)\|R_\lambda(X(s,\omega))\|^2\,ds
	\uparrow
	\int_{t_0}^{+\infty} \beta(s)\|R_\lambda(X(s,\omega))\|^2\,ds.
	\]
	Hence, by the monotone convergence theorem,
	\[
	\mathbb E\!\left[\int_{t_0}^{+\infty} \|V(s)\|^2\,ds\right]
	=
	\lim_{t\to+\infty}
	\mathbb E\!\left[\int_{t_0}^t \|V(s)\|^2\,ds\right]
	<+\infty,
	\]
	and similarly,
	\[
	\mathbb E\!\left[\int_{t_0}^{+\infty} \beta(s)\|R_\lambda(X(s))\|^2\,ds\right]
	=
	\lim_{t\to+\infty}
	\mathbb E\!\left[\int_{t_0}^t \beta(s)\|R_\lambda(X(s))\|^2\,ds\right]
	<+\infty.
	\]
	If, in addition, \(\beta(t)\ge \underline{\beta}>0\), then
	\[
	\mathbb E\!\left[	\int_{t_0}^{+\infty}\|R_\lambda(X(s))\|^2\,ds \right]
	\le
	\frac{1}{\underline{\beta} }	\mathbb E\!\left[\int_{t_0}^{+\infty}\beta(s)\|R_\lambda(X(s))\|^2\,ds\right]
	<+\infty.
	\]
	This completes the proof of (i)

	\vspace{-0.4cm}
	\paragraph{}
	\noindent
	\textbf{Proof of (ii)}
	First derive a lower bound for the Lyapunov function. 
	
	Using
	\(\alpha(t)\ge \underline{\alpha}\) and the Cauchy-Schwarz inequality,
	the expansion of \eqref{eq:lyapunov-Psi-energy} gives
	\begin{align*}
		\Psi_\eta(t,X(t),V(t))
		&=
		\frac12\|V(t)\|^2
		+
		\eta\langle X(t)-x^*,V(t)\rangle
		+
		\frac12\eta\alpha(t)\|X(t)-x^*\|^2 \\
		&\ge
		\frac12\|V(t)\|^2
		-\eta\|X(t)-x^*\|\,\|V(t)\| 
		+
		\frac12\eta\underline{\alpha}\|X(t)-x^*\|^2 \\
		&=
		\frac12 z(t)^{T}A_\eta z(t),
	\end{align*}
	where
	\[
	z(t):=
	\begin{pmatrix}
		\|X(t)-x^*\|\\[1mm]
		\|V(t)\|
	\end{pmatrix},
	\quad
	A_\eta:=
	\begin{pmatrix}
		\eta\underline{\alpha} & -\eta\\
		-\eta & 1
	\end{pmatrix}.
	\]
	Since \(\det A_\eta
	=
	\eta(\underline{\alpha}-\eta)>0, \quad \text{and} \quad \eta\underline{\alpha}>0, \)
	the matrix \(A_\eta\) is positive definite.
	Therefore,
	\[
	z(t)^{T}A_\eta z(t)
	\ge
	\lambda_{\min}(A_\eta)\|z(t)\|^2,
	\]
	where
	\[
	\lambda_{\min}(A_\eta)
	=
	\frac{
		1+\eta\underline{\alpha}
		-
		\sqrt{(1-\eta\underline{\alpha})^2+4\eta^2}
	}{2}
	>0.
	\]
	Consequently,
	\begin{equation}\label{eq:lower-bound-Psi-energy}
		\Psi_\eta(t,X(t),V(t))
		\ge
		c_\eta
		\left(
		\|X(t)-x^*\|^2+\|V(t)\|^2
		\right),
		\quad \forall t\ge t_0,
	\end{equation}
	where
	\[
	c_\eta:=
	\frac14
	\left[
	1+\eta\underline{\alpha}
	-
	\sqrt{(1-\eta\underline{\alpha})^2+4\eta^2}
	\right]
	>0.
	\]
	Taking expectations in \eqref{eq:lower-bound-Psi-energy}, we obtain
	\begin{equation}\label{eq:lower-bound-Psi-energy-expectation}
		\mathbb{E}\bigl[\Psi_\eta(t,X(t),V(t))\bigr]
		\ge
		c_\eta
		\left(
		\mathbb{E}\bigl[\|X(t)-x^*\|^2\bigr]
		+
		\mathbb{E}\bigl[\|V(t)\|^2\bigr]
		\right),
		\quad \forall t\ge t_0.
	\end{equation}
	Combining this estimate with the uniform bound
	\[
	\sup_{t\ge t_0}\mathbb{E}\bigl[\Psi_\eta(t,X(t),V(t))\bigr]<+\infty,
	\]
	we conclude that
	\[
	\sup_{t\ge t_0}\mathbb{E}\bigl[\|V(t)\|^2\bigr]<+\infty,
	\quad
	\sup_{t\ge t_0}\mathbb{E}\bigl[\|X(t)-x^*\|^2\bigr]<+\infty.
	\]
	Consequently,
	\[
	\sup_{t\ge t_0}\mathbb{E}\bigl[\|X(t)\|^2\bigr]
	\le
	2\sup_{t\ge t_0}\mathbb{E}\bigl[\|X(t)-x^*\|^2\bigr]+2\|x^*\|^2
	<+\infty.
	\]

	\hfill \(\square\)

	\begin{remark} \rm{} \label{rem:stepsize-condition-ssfbds}
		The condition \(\overline{\beta}
		<
		4\eta(\underline{\alpha}-\eta)
		\left(1-\frac{\lambda}{2a}\right)\), together with
		\(1+\lambda\gamma_A>0\), is equivalent to
		\[
		0<\lambda<
		\Lambda_\eta,
		\]
		where
		\[
		\Lambda_\eta
		:=
		\begin{cases}
			2a\left(
			1-\dfrac{\overline{\beta}}
			{4\eta(\underline{\alpha}-\eta)}
			\right),
			& \text{if } \gamma_A\ge 0,\\[3mm]
			\min\left\{
			2a\left(
			1-\dfrac{\overline{\beta}}
			{4\eta(\underline{\alpha}-\eta)}
			\right),
			-\dfrac1{\gamma_A}
			\right\},
			& \text{if } \gamma_A<0,
		\end{cases}
		\]
		provided that \(\overline{\beta}
		<
		4\eta(\underline{\alpha}-\eta).\)
		For Choosing \(\eta=\frac{\underline{\alpha}}{2},\)
		which maximizes \(4\eta(\underline{\alpha}-\eta)\), gives
		\[
		0<\lambda<
		\Lambda_*,
		\]
		where
		\[
		\Lambda_*
		:=
		\begin{cases}
			2a\left(
			1-\dfrac{\overline{\beta}}{\underline{\alpha}^{2}}
			\right),
			& \text{if } \gamma_A\ge 0,\\[3mm]
			\min\left\{
			2a\left(
			1-\dfrac{\overline{\beta}}{\underline{\alpha}^{2}}
			\right),
			-\dfrac1{\gamma_A}
			\right\},
			& \text{if } \gamma_A<0,
		\end{cases}
		\]
		provided that \(\overline{\beta}<\underline{\alpha}^{2}.\)
	\end{remark}

	The following theorem establishes several almost sure asymptotic properties of the trajectories generated by \eqref{eq:ssfbds}, including boundedness and the existence of trajectory limits.
	
	\begin{theorem}(Almost sure boundedness and asymptotic properties)\label{thm:asymptotic-ssfbds}
		Under the assumptions of Proposition~\ref{prop:energy-ssfbds}, the unique strong solution \((X(t),V(t)) \in S^{\,2}_{\mathbb{H}\times\mathbb{H}}[t_0]\) of the dynamical system~\eqref{eq:ssfbds} satisfies the following properties:
		\begin{enumerate}[label=\textup{(\roman*)}]
			\item
			\(
			\int_{t_0}^{+\infty}\|V(s)\|^2\,ds<+\infty,
			\,\,
			\int_{t_0}^{+\infty}\beta(s)\|R_\lambda(X(s))\|^2\,ds<+\infty
			\) almost surely.
			
			\item For every \(x^*\in\mathcal M\), the limit
			\(
			\lim_{t\to+\infty}\|X(t)-x^*\|
			\) exists almost surely.
			
			\item
			\(
			\sup_{t\ge t_0}\|X(t)\|<+\infty
			\) almost surely.

		\end{enumerate}
	\end{theorem}
	
	\vspace{-0.4cm}
	\paragraph{}
	\noindent
	\textbf{Proof of (i)}
	Let the Lyapunov function \(\Psi_\eta\), and the constants \(c_V\) and \(c_R\), be as in Proposition~\ref{prop:energy-ssfbds}.  From \eqref{eq:ito-final-energy}, define
	\[
	\begin{aligned}
		U_t
		:=
		\int_{t_0}^t
		\Bigl[
		&(\alpha(s)-\eta)\|V(s)\|^2
		-\frac{\eta}{2}\dot{\alpha}(s)
		\|X(s)-x^*\|^2 \\
		&\quad
		+\eta\beta(s)
		\langle X(s)-x^*,R_\lambda(X(s))\rangle \\
		&\quad
		+\beta(s)
		\langle V(s),R_\lambda(X(s))\rangle
		\Bigr]\,ds,
	\end{aligned}
	\]
	together with
	\[
	N_t
	:=
	\int_{t_0}^t
	\Big\langle
	\Phi(s,X(s))^*
	\bigl(\eta(X(s)-x^*)+V(s)\bigr),
	dW(s)
	\Big\rangle
	\]
	and
	\[
	A_t
	:=
	\frac12\int_{t_0}^t
	\|\Phi(s,X(s))\|_{\mathcal L_2(\mathbb{U}_Q,\mathbb{H})}^2\,ds.
	\]
	Then \eqref{eq:ito-final-energy} can be written as
	\[
	\Psi_\eta(t,X(t),V(t))
	=
	\Psi_\eta(t_0,X_0,V_0)-U_t+N_t+A_t.
	\]
	
	By \eqref{eq:D-eta-nonnegative}, \((U_t)_{t\geq t_0}\) is
	nonnegative and nondecreasing. Moreover, \((A_t)_{t\geq t_0}\)
	is nonnegative and nondecreasing, while \((N_t)_{t\geq t_0}\)
	is a continuous local martingale. Since
	\[
	A_t
	\leq
	\frac12\int_{t_0}^{+\infty}\Phi_\infty(s)^2\,ds
	<+\infty,
	\quad t\geq t_0,
	\]
	Theorem~\ref{thm:semimartingale-conv-H} yields
	\begin{equation}\label{eq:psi-limit-as-asym}
		\lim_{t\to+\infty}
		\Psi_\eta(t,X(t),V(t))
		\quad\text{exists and is finite a.s.}
	\end{equation}
	and
	\begin{equation}\label{eq:Ut-limit-as-asym}
		\lim_{t\to+\infty}U_t<+\infty
		\quad\text{a.s.}
	\end{equation}
	On the other hand, \eqref{eq:D-eta-nonnegative} gives
	\[
	U_t
	\geq
	\int_{t_0}^t
	\Bigl[
	c_V\|V(s)\|^2
	+c_R\beta(s)\|R_\lambda(X(s))\|^2
	\Bigr]\,ds.
	\]
	Therefore, letting \(t\to+\infty\) and using
	\eqref{eq:Ut-limit-as-asym}, we obtain
	\[
	\int_{t_0}^{+\infty}\|V(s)\|^2\,ds<+\infty
	\quad\text{a.s.}
	\]
	and
	\[
	\int_{t_0}^{+\infty}
	\beta(s)\|R_\lambda(X(s))\|^2\,ds<+\infty
	\quad\text{a.s.}
	\]
	This proves \textup{(i)}.
	
	\vspace{-0.4cm}
	\paragraph{}
	\noindent
	\textbf{Proof of (ii)}
	\noindent
	Along the trajectory \((X(t),V(t))\), we have
	\begin{align*}
		\Psi_{\eta}(t,X(t),V(t))
		&=
		\frac12\|\eta(X(t)-x^*)+V(t)\|^2
		+\frac12\,\eta\bigl(\alpha(t)-\eta\bigr)\|X(t)-x^*\|^2 \\
		&=
		\frac12\|V(t)\|^2
		+\eta\langle X(t)-x^*,V(t)\rangle
		+\frac12\eta\alpha(t)\|X(t)-x^*\|^2.
	\end{align*}
	Define
	\begin{equation}\label{eq:def-P-process-asym}
		P(t,X(t),V(t))
		:=
		\frac{\alpha(t)}{2}\|X(t)-x^*\|^2
		+\langle X(t)-x^*,V(t)\rangle,
		\quad t\ge t_0.
	\end{equation}
	Then
	\begin{equation}\label{eq:Psi-decomposition-asym}
		\Psi_\eta(t,X(t),V(t))
		=
		\frac12\|V(t)\|^2+\eta\,P(t,X(t),V(t)).
	\end{equation}
	Since the admissibility inequality is strict and depends continuously on
	\(\eta\), it remains valid in a neighborhood of \(\eta\). Hence, there exists
	\(\delta>0\) such that every \(s\in(\eta-\delta,\eta+\delta)
	\subset(0,\underline{\alpha})\)
	satisfies
	\[
	\overline{\beta}
	<
	4s(\underline{\alpha}-s)
	\left(1-\frac{\lambda L^2}{4\mu}\right).
	\]
	Therefore, we may choose two distinct admissible values \(	\eta_1,\eta_2\in(\eta-\delta,\eta+\delta),
	\quad \eta_1\neq\eta_2.\)
	Applying \eqref{eq:Psi-decomposition-asym} with
	\(\eta=\eta_1\) and \(\eta=\eta_2\), we obtain
	\[
	\Psi_{\eta_1}(t,X(t),V(t))
	-
	\Psi_{\eta_2}(t,X(t),V(t))
	=
	(\eta_1-\eta_2)P(t,X(t),V(t)).
	\]
	Hence,
	\begin{equation}\label{eq:P-representation-asym}
		P(t,X(t),V(t))
		=
		\frac{
			\Psi_{\eta_1}(t,X(t),V(t))
			-
			\Psi_{\eta_2}(t,X(t),V(t))
		}{
			\eta_1-\eta_2
		}.
	\end{equation}
	Since both \(\Psi_{\eta_1}(t,X(t),V(t))\) and \(\Psi_{\eta_2}(t,X(t),V(t))\) admit finite limits almost surely by \eqref{eq:psi-limit-as-asym}, it follows that
	\begin{equation}\label{eq:exit-limt-P-asym}
		\lim_{t\to+\infty}P(t,X(t),V(t))<+\infty
		\quad \text{a.s.}
	\end{equation}

	Now define
	\[
	\phi(t):=\|X(t)-x^*\|^2,
	\quad
	\psi(t):=2\langle X(t)-x^*,V(t)\rangle.
	\]
	Since \(dX(t)=V(t)\,dt\), no diffusion term appears in the equation, and therefore
	\[
	\phi(t)=\phi(t_0)+\int_{t_0}^t \psi(s)\,ds,
	\quad \forall t\ge t_0.
	\]
	Moreover, by \eqref{eq:def-P-process-asym},
	\[
	\alpha(t)\phi(t)+\psi(t)=2P(t,X(t),V(t)).
	\]
	Hence, by \eqref{eq:exit-limt-P-asym},
	\[
	\lim_{t\to+\infty}\bigl(\alpha(t)\phi(t)+\psi(t)\bigr)<+\infty
	\quad \text{a.s.}
	\]
	Therefore, Lemma~\ref{lem:variable-alpha-limit} yields
	\[
	\lim_{t\to+\infty}\phi(t)
	=
	\lim_{t\to+\infty}\|X(t)-x^*\|^2
	<+\infty
	\quad \text{a.s.},
	\]
	and thus
	\[
	\lim_{t\to+\infty}\|X(t)-x^*\|
	\quad \text{exists a.s.}
	\]
	This proves \textup{(ii)}.
	\vspace{-0.4cm}
	\paragraph{}
	\noindent
	\textbf{Proof of (iii)} 
	Since \(\mathbb{H}\) is separable, there exists a countable dense subset \(Z\subset\mathcal M\). For each \(z\in Z\), define
	\[
	\Omega_z
	:=
	\left\{\omega\in\Omega:
	\lim_{t\to+\infty}\|X(t,\omega)-z\|
	\ \text{exists and is finite}
	\right\}.
	\]
	By \textup{(iii)}, \(\mathbb P(\Omega_z)=1\) for every \(z\in Z\). Hence
	\[
	\widetilde\Omega:=\bigcap_{z\in Z}\Omega_z
	\]
	satisfies \(\mathbb P(\widetilde\Omega)=1\). Fix \(\omega\in\widetilde\Omega\), and let \(x^*\in\mathcal M\). Choose \(z_k\in Z\) such that \(z_k\to x^*\). Then
	\[
	\theta_k(\omega)-\|z_k-x^*\|
	\le
	\liminf_{t\to+\infty}\|X(t,\omega)-x^*\|
	\le
	\limsup_{t\to+\infty}\|X(t,\omega)-x^*\|
	\le
	\theta_k(\omega)+\|z_k-x^*\|,
	\]
	where \(\theta_k(\omega):=\lim_{t\to+\infty}\|X(t,\omega)-z_k\|\). Passing to the limit in \(k\), we deduce that \(\lim_{t\to+\infty}\|X(t,\omega)-x^*\|\) exists and is finite.
	
	Let \(\Omega_{\mathrm{cont}}\) be the full-measure set on which \(t\mapsto X(t,\omega)\) is continuous. Fix \(\omega\in \widetilde\Omega\cap\Omega_{\mathrm{cont}}\). Since \(\lim_{t\to+\infty}\|X(t,\omega)-x^*\|\) exists and is finite, there exists \(T(\omega)\ge t_0\) such that
	\[
	\|X(t,\omega)-x^*\|
	\le
	1+\lim_{t\to+\infty}\|X(t,\omega)-x^*\|,
	\quad \forall t\ge T(\omega).
	\]
	Continuity on \([t_0,T(\omega)]\) implies that
	\[
	\max_{t\in[t_0,T(\omega)]}\|X(t,\omega)\|<+\infty.
	\]
	Hence
	\[
	\sup_{t\ge t_0}\|X(t,\omega)\|<+\infty.
	\]
	This proves \textup{(iii)} and completes the proof of the theorem.
	
	\hfill \(\square\)
	
	\paragraph{}
	The next theorem establishes the almost sure strong convergence of the trajectories and the decay of the velocity and residual terms.
	
	\begin{theorem}(Almost sure strong convergence and residual decay)\label{thm:strong-conv-ssfbds}
		Let \eqref{eq:ssfbds} be the dynamical system, and suppose that the assumptions of Proposition~\ref{prop:energy-ssfbds} are satisfied. Assume moreover that there exists \(\underline{\beta}>0\) such that \(\beta(t)\ge \underline{\beta}>0,
		\,\, \forall t\ge t_0.\)
		Then the unique strong solution \((X(t),V(t)) \in S^{\,2}_{\mathbb{H}\times\mathbb{H}}[t_0]\) satisfies:
		\begin{enumerate}[label=\textup{(\roman*)}]
			\item \(\lim_{t\to+\infty}\|V(t)\|=0 \) almost surely.
			
			\item \( \lim_{t\to+\infty}\|R_\lambda(X(t))\|=0\) almost surely.
			
			\item \(X(t)\to x^*\) strongly in \(\mathbb{H}\) almost surely, where \(x^*\) is the unique element of \(\mathcal M\).
		\end{enumerate}
	\end{theorem}
	\vspace{-0.4cm}
	\paragraph{}
	\noindent
	\textbf{Proof of \textup{(i)}}
	From the proof of \textup{(ii)} of Theorem~\ref{thm:asymptotic-ssfbds}, we have
	\[
	\Psi_\eta(t,X(t),V(t))
	=
	\frac12\|V(t)\|^2+\eta\,P(t,X(t),V(t)).
	\]
	Using \eqref{eq:psi-limit-as-asym} together with \eqref{eq:exit-limt-P-asym}, it follows that
	\[
	\lim_{t\to+\infty}\|V(t)\|^2<+\infty
	\quad \text{a.s.}
	\]
	Moreover, by \textup{(i)} of Theorem~\ref{thm:asymptotic-ssfbds},
	\[
	\int_{t_0}^{+\infty}\|V(s)\|^2\,ds<+\infty
	\quad \text{a.s.}
	\]
	Combining these facts, we conclude that
	\[
	\lim_{t\to+\infty}\|V(t)\|=0
	\quad \text{a.s.}
	\]
	This proves \textup{(i)}.
	
	\vspace{-0.4cm}
	\paragraph{}
	\noindent
	\textbf{Proof of (ii)}
	By Theorem~\ref{thm:asymptotic-ssfbds}\textup{(i)},
	\[
	\int_{t_0}^{+\infty}\beta(s)\|R_\lambda(X(s))\|^2\,ds<+\infty
	\quad \text{a.s.}
	\]
	Hence, since \(\beta(t)\ge \underline{\beta}>0\),
	\begin{equation}\label{eq:R-L2-as-cor}
		\int_{t_0}^{+\infty}\|R_\lambda(X(s))\|^2\,ds<+\infty
		\quad \text{a.s.}
	\end{equation}
	Fix \(\omega\) in a full-measure set on which \eqref{eq:R-L2-as-cor} holds and \(X(\cdot,\omega)\) is continuous. Define
	\[
	\rho_\omega(t):=\|R_\lambda(X(t,\omega))\|,
	\quad t\ge t_0.
	\]
	Then \(\rho_\omega\in L^2([t_0,+\infty))\), so
	\[
	\liminf_{t\to+\infty}\rho_\omega(t)=0.
	\]
	We claim that \(\limsup_{t\to+\infty}\rho_\omega(t)=0.\)
	
	Suppose, by contradiction, that \(\limsup_{t\to+\infty}\rho_\omega(t)>0.\)
	Then by Lemma~\ref{lem:2.3.10} there exist \(\delta>0\) and a sequence \((t_k)\) such that
	\[
	t_k\to+\infty,
	\quad
	t_{k+1}-t_k>1,
	\quad
	\rho_\omega(t_k)>\delta,
	\quad \forall k.
	\]
	Since \(dX(t)=V(t)\,dt\), we have
	\[
	X(t,\omega)=X(t_k,\omega)+\int_{t_k}^{t}V(r,\omega)\,dr.
	\]
	Hence,
	\[
	\|X(t,\omega)-X(t_k,\omega)\|^2
	=
	\left\|\int_{t_k}^{t}V(r,\omega)\,dr\right\|^2
	\le
	(t-t_k)\int_{t_k}^{t}\|V(r,\omega)\|^2\,dr.
	\]
	By Theorem~\ref{thm:asymptotic-ssfbds}\textup{(i)},
	\[
	\int_{t_0}^{+\infty}\|V(s)\|^2\,ds<+\infty
	\quad \text{a.s.},
	\]
	so, for \(k\) large enough,
	\[
	\int_{t_k}^{+\infty}\|V(s,\omega)\|^2\,ds<1.
	\]
	Hence, for \(t\in[t_k,t_k+\varepsilon]\),
	\[
	\|X(t,\omega)-X(t_k,\omega)\|^2\le \varepsilon.
	\]
	Since \(R_\lambda\) is Lipschitz continuous, there exists \(L_R>0\) such that
	\[
	|\rho_\omega(t)-\rho_\omega(t_k)|
	\le
	L_R\|X(t,\omega)-X(t_k,\omega)\|
	\le
	L_R\sqrt{\varepsilon}.
	\]
	Choose \(\varepsilon\in\left(0,\min\left\{1,\frac{\delta^2}{4L_R^2}\right\}\right).\)
	Then, for all \(k\) large enough and all \(t\in[t_k,t_k+\varepsilon]\), \quad \(\rho_\omega(t)\ge \frac{\delta}{2}.\)
	Since the intervals \([t_k,t_k+\varepsilon]\) are pairwise disjoint, it follows that
	\[
	\int_{t_0}^{+\infty}\rho_\omega(s)^2\,ds
	\ge
	\sum_{k}\int_{t_k}^{t_k+\varepsilon}\rho_\omega(s)^2\,ds
	\ge
	\sum_{k}\frac{\delta^2\varepsilon}{4}
	=+\infty,
	\]
	contradicting \eqref{eq:R-L2-as-cor}. Therefore,
	\[
	\lim_{t\to+\infty}\|R_\lambda(X(t))\|=0
	\quad \text{a.s.}
	\]
	This proves \textup{(ii)}.
	\vspace{-0.4cm}
	\paragraph{}
	\noindent
	\textbf{Proof of (iii)}
	Since \(a<2\gamma/L^2\) and \(\lambda<2a\), Proposition~\ref{prop:residual-estimate-ssfbds}\textup{(iii)} gives
	\[
	\|X(t)-x^*\|
	\le
	\left(
	\frac{2}{\lambda(2\gamma-aL^2)}+2
	\right)\|R_\lambda(X(t))\|,
	\quad \forall t\ge t_0.
	\]
	Hence,
	\[
	X(t)\to x^*
	\quad \text{strongly in }\mathbb{H} \text{ a.s.}
	\]
	Note that, since \(F+A\) is strongly monotone, \(\mathcal M=\{x^*\}\).
	
	\hfill \(\square\)

	\begin{remark} \rm{}
		Proposition~\ref{prop:residual-estimate-ssfbds}\textup{(iii)} shows that the distance to the solution can be characterized in terms of the forward-backward residual:
		\[
		\left(1-\frac{\lambda}{2a}\right)\|R_\lambda(X(t))\|
		\le
		\|X(t)-x^*\|
		\le
		\left(
		\frac{2}{\lambda(2\gamma-a L^2)}+2
		\right)\|R_\lambda(X(t))\|,
		\quad \forall t\ge t_0.
		\]
		Hence, under the conditions \(a<2\gamma/L^2\) and \(\lambda<2a\), convergence of the forward-backward residual is equivalent to strong convergence of the trajectory.
	\end{remark}

	\subsection{ Convergence in Expectation of the Trajectories of \eqref{eq:ssfbds}}
	In this subsection, we derive convergence rates in expectation for \eqref{eq:ssfbds} under Assumption~\ref{ass:H2}. Our first result provides an ergodic estimate for the forward-backward residual \(R_\lambda(X(t))\), providing an explicit bound on its average behavior over finite time intervals.
	\begin{theorem}(Ergodic residual estimate)\label{thm:ergodic-ssfbds}
		Consider the stochastic second-order system~\eqref{eq:ssfbds} under
		Assumptions~\ref{ass:H2} and~\ref{ass:H1}, with
		\(\mathcal F_{t_0}\)-measurable initial data
		\((X_0,V_0)\in L^2(\Omega;\mathbb{H}\times\mathbb{H})\).
		Assume that \(\alpha\in C^1([t_0,+\infty))\) is nonincreasing and
\(\beta:[t_0,+\infty)\to[0,+\infty)\) is measurable, subject to the bounds
\[
0<\underline{\alpha}
\leq\alpha(t)
\leq\overline{\alpha},
\quad
0\leq\beta(t)\leq\overline{\beta},
\quad t\geq t_0.
\]
		Assume that \(1+\lambda\gamma_A>0\), and suppose that there exist \(a>0\) and \(\eta\in(0,\underline{\alpha})\) such that
		\[
		a < \frac{2\gamma}{L^2},
		\quad
		0<\lambda<2a,
		\quad
		\overline{\beta}
		<
		4\eta(\underline{\alpha}-\eta)
		\left(1-\frac{\lambda}{2a}\right).
		\]
		Then there exist constants
		\[
		\varepsilon>0, \quad
		c_V:=\underline{\alpha}-\eta-\frac{\overline{\beta}\varepsilon}{2}>0,
		\quad
		c_R:=\eta\left(1-\frac{\lambda}{2a}\right)-\frac{1}{2\varepsilon}>0,
		\]
		such that the unique strong solution \((X(t),V(t)) \in S^{\,2}_{\mathbb{H}\times\mathbb{H}}[t_0]\) of~\eqref{eq:ssfbds} satisfies the following properties:
		
		\begin{enumerate}[label=\textup{(\roman*)}]
			\item If there exists \(\mathfrak C>0\) such that
			\(
			\|\Phi(t,x)\|_{\mathcal L_2(\mathbb{U}_Q,\mathbb{H})}
			\le \mathfrak C,
			\,\, \forall t\ge t_0,\ \forall x\in\mathbb{H},
			\)
			then, for every \(t>t_0\),
			\begin{equation}\label{eq:ergodic-residual-second}
				\mathbb E\!\left[
				\frac{1}{t-t_0}\int_{t_0}^{t}\|R_\lambda(X(s))\|^2\,ds
				\right]
				\le
				\frac{\mathbb E\bigl[\Psi_\eta(t_0,X_0,V_0)\bigr]}
				{c_R\underline{\beta}(t-t_0)}
				+
				\frac{\mathfrak C^2}{2c_R\underline{\beta}}.
			\end{equation}
			
			\item If
			\(
			\Phi_\infty(t):=\sup_{x\in\mathbb{H}}\|\Phi(t,x)\|_{\mathcal L_2(\mathbb{U}_Q,\mathbb{H})}
			\in L^2([t_0,+\infty)),
			\)
			then
			\begin{equation}\label{eq:ergodic-residual-second-L2}
				\mathbb E\!\left[
				\frac{1}{t-t_0}\int_{t_0}^{t}\|R_\lambda(X(s))\|^2\,ds
				\right]
				=
				\mathcal O\!\left(\frac{1}{t}\right)
				\quad \text{as } t\to+\infty.
			\end{equation}
		\end{enumerate}
	\end{theorem}
	
	\vspace{-0.4cm}
	\paragraph{}
	\noindent
	\textbf{Proof of (i)}
	Let
	\begin{equation}\label{eq:def-psi-erg-second}
		\Psi_\eta(t,x,v)
		:=
		\frac12\|\eta(x-x^*)+v\|^2
		+
		\frac12\eta\bigl(\alpha(t)-\eta\bigr)\|x-x^*\|^2.
	\end{equation}
	From the proof of Proposition~\ref{prop:energy-ssfbds}, more precisely from \eqref{eq:ito-final-estimate-energy}, we know that for every \(t\ge t_0\),
	\begin{align}
		\Psi_\eta(t,X(t),V(t))
		&\le
		\Psi_\eta(t_0,X_0,V_0)
		-\int_{t_0}^{t}\Bigl(c_V\|V(s)\|^2+c_R\beta(s)\|R_\lambda(X(s))\|^2\Bigr)\,ds
		\notag\\
		&\quad
		+
		\underbrace{\int_{t_0}^{t}
			\big\langle
			\Phi(s,X(s))^{*}\bigl(\eta(X(s)-x^*)+V(s)\bigr),\,dW(s)
			\big\rangle}_{N_t}
		\notag\\
		&\quad
		+
		\frac12\int_{t_0}^{t}
		\|\Phi(s,X(s))\|_{\mathcal L_2(\mathbb{U}_Q,\mathbb{H})}^2\,ds.
		\label{eq:main-pathwise-erg-second}
	\end{align}
	Since \(N_t\) is a martingale with zero expectation, taking expectations in \eqref{eq:main-pathwise-erg-second} yields
	\begin{align}
		G(t)
		&+
		c_V\,\mathbb E\!\left[\int_{t_0}^{t}\|V(s)\|^2\,ds\right]
		+
		c_R\,\mathbb E\!\left[\int_{t_0}^{t}\beta(s)\|R_\lambda(X(s))\|^2\,ds\right]
		\notag\\
		&\le
		G(t_0)
		+
		\frac12\,\mathbb E\!\left[\int_{t_0}^{t}
		\|\Phi(s,X(s))\|_{\mathcal L_2(\mathbb{U}_Q,\mathbb{H})}^2\,ds\right],
		\label{eq:G-main-erg-second}
	\end{align}
	where
	\[
	G(t):=\mathbb E\bigl[\Psi_\eta(t,X(t),V(t))\bigr].
	\]
	Since \(G(t)\ge0\), dropping the nonnegative terms \(G(t)\) and \(c_V\int_{t_0}^t \|V(s)\|^2\,ds\) from the left-hand side gives
	\begin{equation}\label{eq:ergodic-pre-second}
		c_R\,\mathbb E\!\left[\int_{t_0}^{t}\beta(s)\|R_\lambda(X(s))\|^2\,ds\right]
		\le
		G(t_0)
		+
		\frac12\,\mathbb E\!\left[\int_{t_0}^{t}
		\|\Phi(s,X(s))\|_{\mathcal L_2(\mathbb{U}_Q,\mathbb{H})}^2\,ds\right].
	\end{equation}
	Using \(\beta(s)\ge \underline{\beta}\), we further infer that
	\begin{equation}\label{eq:ergodic-pre-second-beta}
		c_R\underline{\beta}\,
		\mathbb E\!\left[\int_{t_0}^{t}\|R_\lambda(X(s))\|^2\,ds\right]
		\le
		G(t_0)
		+
		\frac12\,\mathbb E\!\left[\int_{t_0}^{t}
		\|\Phi(s,X(s))\|_{\mathcal L_2(\mathbb{U}_Q,\mathbb{H})}^2\,ds\right].
	\end{equation}
	
	To prove \textup{(i)}, assume that
	\[
	\|\Phi(t,x)\|_{\mathcal L_2(\mathbb{U}_Q,\mathbb{H})}
	\le \mathfrak C,
	\quad \forall t\ge t_0,\ \forall x\in\mathbb{H}.
	\]
	Then
	\[
	\mathbb E\!\left[\int_{t_0}^{t}
	\|\Phi(s,X(s))\|_{\mathcal L_2(\mathbb{U}_Q,\mathbb{H})}^2\,ds\right]
	\le
	\mathfrak C^2(t-t_0),
	\]
	and substitution into \eqref{eq:ergodic-pre-second-beta} yields
	\[
	c_R\underline{\beta}\,
	\mathbb E\!\left[\int_{t_0}^{t}\|R_\lambda(X(s))\|^2\,ds\right]
	\le
	G(t_0)+\frac{\mathfrak C^2}{2}(t-t_0).
	\]
	Dividing by \(c_R\underline{\beta}(t-t_0)\), we obtain \eqref{eq:ergodic-residual-second}.
	
	\noindent
	This completes the proof of (i)
	\vspace{-0.4cm}
	\paragraph{}
	\noindent
	\textbf{Proof of (ii)} Since \(\Phi_\infty\in L^2([t_0,+\infty))\), it follows that, for every \(t\ge t_0\),
	\[
	\mathbb E\!\left[\int_{t_0}^{t}
	\|\Phi(s,X(s))\|_{\mathcal L_2(\mathbb{U}_Q,\mathbb{H})}^2\,ds\right]
	\le
	\int_{t_0}^{t}\Phi_\infty^2(s)\,ds
	\le
	\int_{t_0}^{+\infty}\Phi_\infty^2(s)\,ds
	<+\infty.
	\]
	Hence, by \eqref{eq:ergodic-pre-second-beta},
	\[
	\mathbb E\!\left[
	\frac{1}{t-t_0}\int_{t_0}^{t}\|R_\lambda(X(s))\|^2\,ds
	\right]
	\le
	\frac{G(t_0)}{c_R\underline{\beta}(t-t_0)}
	+
	\frac{1}{2c_R\underline{\beta}(t-t_0)}
	\int_{t_0}^{+\infty}\Phi_\infty^2(s)\,ds.
	\]
	The right-hand side is of order \(\mathcal O((t-t_0)^{-1})\) as \(t\to+\infty\), and therefore \eqref{eq:ergodic-residual-second-L2} follows.

	\hfill \(\square\)
	
	\paragraph{}
	
	While the above theorem characterizes the average decay of the forward-backward residual, the next result provides pointwise estimates in expectation for the trajectory \(X(t)\) and the velocity \(V(t)\), with the asymptotic behavior determined by the stochastic perturbation.
	
	\begin{theorem}(Pointwise estimates in expectation)
		\label{thm:exp-mean-ssfbds}
		Consider the system \eqref{eq:ssfbds} under the assumptions of
		Theorem~\ref{thm:ergodic-ssfbds}. Define \(\kappa_\lambda
		:=
		\frac{2}{\lambda(2\gamma-aL^2)}+2,\)
		and
		\(\rho
		:=
		\min\left\{
		\frac{2c_V}{1+\eta},
		\frac{2c_R\underline{\beta}}
		{\eta(\overline{\alpha}+1)\kappa_\lambda^2}
		\right\},\)
		where \(\eta\), \(c_V\), and \(c_R\) are defined  in
		Theorem~\ref{thm:ergodic-ssfbds}. Let
		\(c_\eta:=
		\frac14
		\left[
		1+\eta\underline{\alpha}
		-
		\sqrt{(1-\eta\underline{\alpha})^2+4\eta^2}
		\right]
		>0.\)
		Then the following statements hold for the unique strong solution \((X(t),V(t))
		\in
		S^{\,2}_{\mathbb{H}\times\mathbb{H}}[t_0]\) of \eqref{eq:ssfbds} and for \(x^*\in\mathcal M\).
		
		\begin{enumerate}[label=\textup{(\roman*)}]
			
			\item
			If there exists \(\mathfrak C>0\) such that
			\(
			\|\Phi(t,x)\|_{\mathcal L_2(\mathbb{U}_Q,\mathbb{H})}
			\le \mathfrak C,
			\,\,
			\forall t\ge t_0,\ \forall x\in\mathbb{H},
			\)
			then, for every \(t\ge t_0\),
			\begin{equation}\label{eq:state-exp-second}
				\mathbb E\!\left[
				\|X(t)-x^*\|^2+\|V(t)\|^2
				\right]
				\le
				\frac{1}{c_\eta}\,
				\mathbb E\bigl[
				\Psi_\eta(t_0,X_0,V_0)
				\bigr]
				e^{-\rho(t-t_0)}
				+
				\frac{\mathfrak C^2}{2\rho\,c_\eta}.
			\end{equation}
			Consequently,
			\begin{equation}\label{eq:X-exp-second}
				\mathbb{E}\bigl[\|X(t)-x^*\|^2\bigr]
				\le
				\frac{1}{c_\eta}\,
				\mathbb{E}\bigl[\Psi_\eta(t_0,X_0,V_0)\bigr]
				e^{-\rho(t-t_0)}
				+
				\frac{\mathfrak C^2}{2\rho\,c_\eta},
			\end{equation}
			and
			\begin{equation}\label{eq:V-exp-second}
				\mathbb{E}\bigl[\|V(t)\|^2\bigr]
				\le
				\frac{1}{c_\eta}\,
				\mathbb{E}\bigl[\Psi_\eta(t_0,X_0,V_0)\bigr]
				e^{-\rho(t-t_0)}
				+
				\frac{\mathfrak C^2}{2\rho\,c_\eta}.
			\end{equation}
			
			\item
			If, in addition, \(\Phi_\infty\) is nonincreasing and vanishes at infinity,
			then for every \(\theta\in(0,1)\) and every \(t\ge t_0\),
			\begin{align}
				\mathbb E\!\left[
				\|X(t)-x^*\|^2+\|V(t)\|^2
				\right]
				&\le
				\frac{1}{c_\eta}\,
				\mathbb E\bigl[
				\Psi_\eta(t_0,X_0,V_0)
				\bigr]
				e^{-\rho(t-t_0)}
				+
				\frac{\mathfrak C^2}{2\rho\,c_\eta}
				e^{-\rho(1-\theta)(t-t_0)}
				+
				\frac{
					\Phi_\infty^2(t_0+\theta(t-t_0))
				}
				{2\rho\,c_\eta}.
				\label{eq:state-exp-second-refined}
			\end{align}
			Consequently,
			\begin{equation}\label{eq:X-exp-second-refined}
				\mathbb{E}\bigl[\|X(t)-x^*\|^2\bigr]
				\le
				\frac{1}{c_\eta}\,
				\mathbb{E}\bigl[\Psi_\eta(t_0,X_0,V_0)\bigr]
				e^{-\rho(t-t_0)}
				+
				\frac{\mathfrak C^2}{2\rho\,c_\eta}
				e^{-\rho(1-\theta)(t-t_0)}
				+
				\frac{\Phi_\infty^2(t_0+\theta(t-t_0))}
				{2\rho\,c_\eta},
			\end{equation}
			and
			\begin{equation}\label{eq:V-exp-second-refined}
				\mathbb{E}\bigl[\|V(t)\|^2\bigr]
				\le
				\frac{1}{c_\eta}\,
				\mathbb{E}\bigl[\Psi_\eta(t_0,X_0,V_0)\bigr]
				e^{-\rho(t-t_0)}
				+
				\frac{\mathfrak C^2}{2\rho\,c_\eta}
				e^{-\rho(1-\theta)(t-t_0)}
				+
				\frac{\Phi_\infty^2(t_0+\theta(t-t_0))}
				{2\rho\,c_\eta}.
			\end{equation}
			
		\end{enumerate}
	\end{theorem}
	
	\vspace{-0.5cm}
	\paragraph{}
	\noindent
	\textbf{Proof of (i)}
	Let
	\begin{equation}\label{eq:def-psi-proof-second-exp}
		\Psi_\eta(t,x,v)
		:=
		\frac12\|\eta(x-x^*)+v\|^2
		+
		\frac12\eta\bigl(\alpha(t)-\eta\bigr)\|x-x^*\|^2,
	\end{equation}
	and set
	\[
	G(t):=\mathbb E\bigl[\Psi_\eta(t,X(t),V(t))\bigr],
	\quad t\ge t_0.
	\]
	By Proposition~\ref{prop:residual-estimate-ssfbds}\textup{(iii)}, since
	\[
	a<\frac{2\gamma}{L^2},
	\quad
	\lambda<2a,
	\]
	we have
	\begin{equation}\label{eq:residual-bound-proof-second}
		\|x-x^*\|
		\le
		\kappa_\lambda\|R_\lambda(x)\|,
		\quad \forall x\in\mathbb{H}.
	\end{equation}
	Expanding \eqref{eq:def-psi-proof-second-exp}, we obtain
	\[
	\Psi_\eta(t,x,v)
	=
	\frac12\|v\|^2
	+
	\eta\langle x-x^*,v\rangle
	+
	\frac12\eta\alpha(t)\|x-x^*\|^2.
	\]
	Using Young's inequality and the estimate \(\alpha(t)\le \overline{\alpha}\), we infer that
	\begin{equation}\label{eq:psi-upper-second}
		\Psi_\eta(t,x,v)
		\le
		\frac{1+\eta}{2}\|v\|^2
		+
		\frac{\eta(\overline{\alpha}+1)}{2}\|x-x^*\|^2.
	\end{equation}
	Combining \eqref{eq:psi-upper-second} with \eqref{eq:residual-bound-proof-second}, we obtain
	\begin{equation}\label{eq:psi-upper-second-R}
		\Psi_\eta(t,x,v)
		\le
		\frac{1+\eta}{2}\|v\|^2
		+
		\frac{\eta(\overline{\alpha}+1)\kappa_\lambda^2}{2}\|R_\lambda(x)\|^2.
	\end{equation}
	
	By the definition of \(\rho\), we have
	\[
	\frac{\rho(1+\eta)}{2}\le c_V,
	\quad
	\frac{\rho\,\eta(\overline{\alpha}+1)\kappa_\lambda^2}{2}\le c_R\underline{\beta}.
	\]
	Hence
	\begin{equation}\label{eq:rho-psi-second}
		\rho\,\Psi_\eta(t,x,v)
		\le
		c_V\|v\|^2+c_R\underline{\beta}\|R_\lambda(x)\|^2
		\le
		c_V\|v\|^2+c_R\beta(t)\|R_\lambda(x)\|^2.
	\end{equation}
	From \eqref{eq:G-main-erg-second}, we know that
	\begin{align}
		G(t)
		&+
		c_V\,\mathbb E\!\left[\int_{t_0}^{t}\|V(s)\|^2\,ds\right]
		+
		c_R\,\mathbb E\!\left[\int_{t_0}^{t}\beta(s)\|R_\lambda(X(s))\|^2\,ds\right]
		\notag\\
		&\le
		G(t_0)
		+
		\frac12\,\mathbb E\!\left[\int_{t_0}^{t}
		\|\Phi(s,X(s))\|_{\mathcal L_2(\mathbb{U}_Q,\mathbb{H})}^2\,ds\right].
		\label{eq:G-main-exp-second}
	\end{align}
	Using \eqref{eq:rho-psi-second}, integrating over \([t_0,t]\), and applying Fubini's theorem, we arrive at
	\begin{equation}\label{eq:G-ineq-second}
		G(t)
		\le
		G(t_0)
		-
		\rho\int_{t_0}^{t}G(s)\,ds
		+
		\frac12\,\mathbb E\!\left[\int_{t_0}^{t}
		\|\Phi(s,X(s))\|_{\mathcal L_2(\mathbb{U}_Q,\mathbb{H})}^2\,ds\right].
	\end{equation}

	To prove \textup{(i)}, we use the uniform boundedness of \(\Phi\) from the Assumption \ref{ass:H2}, namely
	\[
	\|\Phi(t,x)\|_{\mathcal L_2(\mathbb{U}_Q,\mathbb{H})}
	\le \mathfrak C,
	\quad \forall t\ge t_0,\ \forall x\in\mathbb{H}.
	\]
	Then \eqref{eq:G-ineq-second} gives
	\[
	G(t)\le G(t_0)-\rho\int_{t_0}^{t}G(s)\,ds+\frac{\mathfrak C^2}{2}(t-t_0).
	\]
	Let \(y(t)\) be the solution of
	\[
	y'(t)=-\rho y(t)+\frac{\mathfrak C^2}{2},
	\quad
	y(t_0)=G(t_0).
	\]
	Then
	\[
	y(t)=G(t_0)e^{-\rho(t-t_0)}+\frac{\mathfrak C^2}{2\rho}\bigl(1-e^{-\rho(t-t_0)}\bigr),
	\quad t\ge t_0.
	\]
	By Lemma \ref{lem:comparison},
	\begin{equation}\label{eq:energy-exp-second-proof}
		G(t)\le G(t_0)e^{-\rho(t-t_0)}+\frac{\mathfrak C^2}{2\rho},
		\quad t\ge t_0.
	\end{equation}
	
	Next, from the proof of Proposition~\ref{prop:energy-ssfbds}, we have \eqref{eq:lower-bound-Psi-energy-expectation} that is 
	\begin{equation}\label{eq:lower-bound-Psi-exp-second-expect}
		\mathbb{E}\bigl[\Psi_\eta(t,X(t),V(t))\bigr]
		\ge
		c_\eta
		\left(
		\mathbb{E}\bigl[\|X(t)-x^*\|^2\bigr]
		+
		\mathbb{E}\bigl[\|V(t)\|^2\bigr]
		\right),
		\quad \forall t\ge t_0.
	\end{equation}
	Combining \eqref{eq:energy-exp-second-proof} with
	\eqref{eq:lower-bound-Psi-exp-second-expect}, we obtain
	\eqref{eq:state-exp-second}. The estimates
	\eqref{eq:X-exp-second} and \eqref{eq:V-exp-second} then follow immediately.
	
	\noindent
	This proves \textup{(i)}
	\vspace{-0.4cm}
	\paragraph{}
	\noindent
	\textbf{Proof of (ii)} Since \(\Phi_\infty\) is nonincreasing and vanishes at infinity, it follows from \eqref{eq:G-ineq-second} that, for every \(t\ge t_0\),
	\[
	G(t)
	\le
	G(t_0)
	-\rho\int_{t_0}^{t}G(s)\,ds
	+\frac12\int_{t_0}^{t}\Phi_\infty^2(s)\,ds.
	\]
	Let \(y(t)\) be the solution of
	\[
	y'(t)=-\rho y(t)+\frac{\Phi_\infty^2(t)}{2},
	\quad
	y(t_0)=G(t_0).
	\]
	Then
	\[
	y(t)=G(t_0)e^{-\rho(t-t_0)}+e^{-\rho t}\int_{t_0}^{t}\frac{\Phi_\infty^2(s)}{2}e^{\rho s}\,ds.
	\]
	Again by Lemma \ref{lem:comparison},
	\begin{equation}\label{eq:G-refined-pre-second}
		G(t)
		\le
		G(t_0)e^{-\rho(t-t_0)}
		+
		e^{-\rho t}\int_{t_0}^{t}\frac{\Phi_\infty^2(s)}{2}e^{\rho s}\,ds.
	\end{equation}
	Fix \(\theta\in(0,1)\). Splitting the integral over
	\[
	[t_0,t]=[t_0,t_0+\theta(t-t_0)]\cup[t_0+\theta(t-t_0),t]
	\]
	and using the monotonicity of \(\Phi_\infty\), we obtain
	\begin{equation}\label{eq:G-refined-second}
		G(t)
		\le
		G(t_0)e^{-\rho(t-t_0)}
		+
		\frac{\mathfrak C^2}{2\rho}e^{-\rho(1-\theta)(t-t_0)}
		+
		\frac{\Phi_\infty^2(t_0+\theta(t-t_0))}{2\rho}.
	\end{equation}
	Estimate \eqref{eq:state-exp-second-refined} follows from
	\eqref{eq:G-refined-second} together with
	\eqref{eq:lower-bound-Psi-exp-second-expect}. The bounds
	\eqref{eq:X-exp-second-refined} and
	\eqref{eq:V-exp-second-refined} are immediate consequences.
	
	\hfill \(\square\)

	\begin{remark}\rm
		Theorems~\ref{thm:ergodic-ssfbds} and~\ref{thm:exp-mean-ssfbds}
		describe the long-time behavior of \eqref{eq:ssfbds} under stochastic
		perturbations. Under square-integrable diffusion, the averaged
		forward-backward residual has the rate \(\mathcal O(t^{-1})\). Under uniformly
		bounded diffusion, the pointwise mean-square error satisfies
		\[
		\mathbb E\!\left[
		\|X(t)-x^*\|^2+\|V(t)\|^2
		\right]
		=
		\mathcal O\!\left(
		e^{-\rho(t-t_0)}
		+
		\frac{\mathfrak C^2}{2\rho c_\eta}
		\right),
		\]
		and hence decays exponentially toward a noise-dependent neighborhood of the
		solution.
		If \(\Phi_\infty\) is nonincreasing
		and vanishes asymptotically, then, for every \(\theta\in(0,1)\),
		\[
		\mathbb E\!\left[
		\|X(t)-x^*\|^2+\|V(t)\|^2
		\right]
		=
		\mathcal O\!\left(
		\max\left\{
		e^{-\rho(1-\theta)(t-t_0)},
		\Phi_\infty^2\bigl(t_0+\theta(t-t_0)\bigr)
		\right\}
		\right).
		\]
		Hence, the trajectories converge to the solution in mean square at the slower
		rate of the deterministic dynamics and the diffusion decay. In particular, if
		\(\Phi_\infty(t)=\mathcal O((1+t)^{-1})\), then the mean-square error is
		\(\mathcal O((1+t)^{-2})\), while exponential convergence to the solution is
		recovered when the diffusion vanishes identically or decays exponentially.
	\end{remark}

	\begin{remark} \rm{}
		The monotone inclusion framework considered in \cite{bot2018} corresponds to the special case of Assumption~\ref{ass:H1} in which \(A\) is maximally monotone, \(F\) is monotone and Lipschitz continuous, and the composite operator \(A+F\) is strongly monotone. In particular, this corresponds to the choice \(\gamma_A=\gamma_F=0\) and \(\gamma>0\).
		
		While \cite{bot2018} studies the deterministic system, we consider its stochastic counterpart and establish almost sure strong convergence, ergodic residual rates, and pointwise estimates in expectation. The mean-square error decays exponentially toward a noise-dependent neighborhood under bounded diffusion and converges to zero at a rate governed by asymptotically vanishing diffusion.
	\end{remark}
	
	
	Having completed the analysis of the stochastic inertial forward-backward system associated with the monotone inclusion problem \eqref{eq:MI}, we now move to the variational inequality problem \eqref{eq:vi} and its associated stochastic dynamical system.
	\section{Stochastic Inertial Projected Dynamical System} \label{sec:sspds}
	
	In this section, we study a stochastic extension of the inertial projected dynamical system~\eqref{eq:IPDS} for solving the variational inequality problem~\eqref{eq:vi} under strong pseudomonotonicity assumptions.
	
	Recall that the variational inequality problem of finding \(x\in\mathbb{H}\) such that
	\[
	\langle F(x),y-x\rangle_{\mathbb{H}}\ge 0,
	\quad \forall y\in K,
	\]
	can be equivalently reformulated as the inclusion
	\[
	0\in F(x)+N_K(x),
	\]
	where \(N_K\) denotes the normal cone operator
	\[
	N_K(x):=
	\bigl\{v\in\mathbb{H}:\langle v,y-x\rangle_{\mathbb{H}}\le 0,\ \forall y\in K\bigr\}.
	\]
	Thus, \eqref{eq:vi} may be viewed as a particular instance of the monotone inclusion problem~\eqref{eq:MI} with \(A=N_K\). 
	
	However, the monotone operator framework developed in Section~\ref{sec:ssfbds} is not directly applicable in the present setting. Indeed, while the sum of monotone operators remains monotone (see, e.g.,~\cite{bookcombettes}), an analogous stability property does not hold for pseudomonotone operators. In particular, the sum of a pseudomonotone operator and a monotone perturbation need not be pseudomonotone. For example,
	\[
	A(x_1,x_2):=(x_1^2+x_2^2)(-x_2,x_1)^\top
	\]
	is pseudomonotone, whereas \(A+\varepsilon I\) fails to be monotone for every \(\varepsilon>0\); see~\cite{tam2008}, Counterexample~2.1. Consequently, classical maximal monotone operator techniques are no longer available under pseudomonotonicity assumptions.
	
	Nevertheless, the Lyapunov approach developed in the previous section can be adapted to this setting. Motivated by this observation, we propose the following stochastic inertial projected dynamical system for solving the variational inequality problem~\eqref{eq:vi}:
	\begin{equation}\label{eq:sspds}\tag{SIPDS}
		\left\{
		\begin{array}{l}
			dX(t)=V(t)\,dt,\\[0.5ex]
			dV(t)
			=
			-\alpha(t)V(t)\,dt
			-\beta(t)T_\lambda(X(t))\,dt
			+\Phi(t,X(t))\,dW(t),
			\quad t\ge t_0,\\[0.5ex]
			X(t_0)=X_0,\quad
			V(t_0)=V_0.
		\end{array}
		\right.
	\end{equation}
	The system is defined on a filtered probability space
	\((\Omega,\mathcal F,\{\mathcal F_t\}_{t\geq t_0},\mathbb P)\), where
	\(W=\{W(t)\}_{t\geq t_0}\) is a \(\mathbb{U}\)-valued Brownian motion.
	The initial data \(X_0\) and \(V_0\) are
	\(\mathcal F_{t_0}\)-measurable \(\mathbb{H}\)-valued random variables, and the
	diffusion coefficient \(\Phi:[t_0,+\infty)\times\mathbb{H}
	\to\mathcal L_2(\mathbb{U}_Q,\mathbb{H})\)
	is measurable.
	is assumed to satisfy Assumption~\ref{ass:H2}. Here,
	\(T_\lambda(x):=
	x-P_K\bigl(x-\lambda F(x)\bigr),
	\,\,  x\in\mathbb{H},\)
	denotes the projection residual associated with the variational inequality problem. Moreover,
	\(\alpha:[t_0,+\infty)\to(0,+\infty)
	\,\, \text{and} \,\, 
	\beta:[t_0,+\infty)\to(0,+\infty)\)
	denote the damping and relaxation functions, respectively.

	Henceforth, we denote the solution set of \eqref{eq:vi} by \(\mathcal S\). With this notation in hand, our goal is to analyze the asymptotic behavior of the trajectories generated by \eqref{eq:sspds} and establish their convergence to the unique solution \(x^*\in\mathcal S\), both almost surely and in expectation. Before that,  we prove the well-posedness of \eqref{eq:sspds}, where the notion of a strong solution is understood in the sense of Definition~\ref{def:strong-ssfbds}, with  \(R_\lambda\) replaced by \(T_\lambda\).
	
	\begin{theorem}(Existence and uniqueness)
		\label{thm:EU-SSPDS}
		Let \(q\geq 2\), and consider the stochastic projected dynamical system
		\eqref{eq:sspds} with \(\mathcal F_{t_0}\)-measurable initial data
		\((X_0,V_0)\in L^q(\Omega;\mathbb{H}\times\mathbb{H})\), where
		\(\alpha,\beta:[t_0,+\infty)\to\mathbb R_+\) are measurable and locally
		bounded. Assume that \(K\subset\mathbb{H}\) is nonempty, closed, and convex,
		that \(F:\mathbb{H}\to\mathbb{H}\) is \(L\)-Lipschitz continuous, and that
		Assumption~\ref{ass:H2} holds. Then, for every \(\lambda>0\), there exists
		a unique strong solution
		\[
		(X,V)\in S^{\,q}_{\mathbb{H}\times\mathbb{H}}[t_0]
		\]
		of \eqref{eq:sspds}.
	\end{theorem}
	\vspace{-0.6cm}
	\paragraph{}
	\noindent
	\textbf{Proof}
	The proof follows the same lines as that of Theorem~\ref{thm:EU-SSFBDS}, 
	by reformulating \eqref{eq:sspds} as a stochastic differential equation 
	on the product space \(\mathbb{H}\times\mathbb{H}\).
	The only modification concerns the operator \(T_\lambda\), defined by
	\[
	T_\lambda(x)=x-P_K(x-\lambda F(x)).
	\]
	Using the nonexpansiveness of \(P_K\) and the Lipschitz continuity of \(F\),
	one verifies that \(T_\lambda\) is globally Lipschitz on \(\mathbb{H}\), namely
	\[
	\|T_\lambda(x_1)-T_\lambda(x_2)\|
	\le (2+\lambda L)\|x_1-x_2\|,
	\quad \forall x_1,x_2\in\mathbb{H}.
	\]
	
	This ensures that the drift and diffusion coefficients satisfy the same 
	Lipschitz continuity and linear growth conditions as in 
	Theorem~\ref{thm:EU-SSFBDS}. Therefore, Theorem~\ref{thm:exist-unique-H} 
	applies and yields the existence and uniqueness of a strong solution.
	\hfill \(\square\)
	\paragraph{}
	A key ingredient of the convergence analysis is a residual estimate relating the projected residual mapping \(T_\lambda\) to the distance from the unique solution \(x^*\) of the variational inequality. In particular, it allows convergence of the residual to be translated into convergence of the trajectories. The following proposition provides such an estimate and will play a central role in the subsequent analysis.       
	
	\begin{proposition}\rm{\cite{vuong2021}} \label{eq:prop401}
		Let \(K\) be a nonempty, closed, and convex subset of \(\mathbb{H}\), and let
		\(F:\mathbb{H}\to\mathbb{H}\) be globally \(L\)-Lipschitz continuous and
		\(\mu\)-strongly pseudomonotone on \(K\), where \(\mu>0\).
		If \(x^*\) denotes the unique solution of~\eqref{eq:vi},
		then, for every \(\lambda>0\) and \(x\in\mathbb{H}\), the following
		inequalities hold:
		\begin{enumerate}[label=(\roman*)]
			\item \(\langle x - P_K(x - \lambda F(x)),\, x - x^* \rangle
			\ge
			\left(1 - \frac{\lambda L^2}{4\mu}\right)
			\| x - P_K(x - \lambda F(x)) \|^2. \label{eq:r1}\)
			
			\item
			\(\| x - x^* \|
			\le
			\left( \frac{1 + \lambda \mu + \lambda L}{\lambda \mu} \right)
			\| x - P_K(x - \lambda F(x)) \|. \label{eq:r2}\)
		\end{enumerate}
	\end{proposition}
	\begin{remark} \rm{}
		Since \(F\) is strongly pseudomonotone and continuous, the variational inequality \eqref{eq:vi} admits a unique solution; see \cite[Theorem~2.1]{kim2016}. Hence, the solution set \(\mathcal S\) is a singleton.
	\end{remark}

	We now turn to the convergence analysis of \eqref{eq:sspds}. In particular, we establish almost sure convergence of the trajectories, along with convergence in expectation.

	\subsection{Almost Sure Convergence of the Trajectories of \eqref{eq:sspds}}
	In this subsection, we study the almost sure asymptotic behavior of the trajectories generated by \eqref{eq:sspds}. We first establish energy estimates and uniform moment bounds for the stochastic system. These estimates form the basis of the subsequent convergence analysis, leading to asymptotic regularity of the trajectories and convergence of the velocity and residual terms to zero.

	\begin{proposition}(Energy estimates and uniform moment bounds for)\label{prop:energy-sspds}
		Consider the stochastic projected dynamical system~\eqref{eq:sspds} with
		\(\mathcal F_{t_0}\)-measurable initial data \((X_0,V_0)\in L^2(\Omega;\mathbb{H}\times\mathbb{H}).\) Let \((X(t),V(t))\) denote the unique strong solution in \(S^{\,2}_{\mathbb{H}\times\mathbb{H}}[t_0]\), and let \(x^*\in\mathcal S\) be the unique solution of~\eqref{eq:vi}.
		Suppose that \(K\subset\mathbb{H}\) is nonempty, closed, and convex, and
		that \(F:\mathbb{H}\to\mathbb{H}\) is globally \(L\)-Lipschitz continuous
		and \(\mu\)-strongly pseudomonotone on \(K\) for some \(\mu>0\). Assume that \(\alpha\in C^1([t_0,+\infty))\) is nonincreasing and
\(\beta:[t_0,+\infty)\to[0,+\infty)\) is measurable, with
\[
0<\underline{\alpha}
\leq\alpha(t)
\leq\overline{\alpha},
\quad
0\leq\beta(t)\leq\overline{\beta},
\quad t\geq t_0.
\]
		In addition, let \(0<\lambda<4\mu/L^2\), and suppose that there exists \(\eta\in(0,\underline{\alpha})\) such that
		\[
		\overline{\beta}
		<
		4\eta(\underline{\alpha}-\eta)
		\left(1-\frac{\lambda L^2}{4\mu}\right).
		\]
		Assume also that \(\Phi_\infty(t):=\sup_{x\in\mathbb{H}}
		\|\Phi(t,x)\|_{\mathcal L_2(\mathbb{U}_Q,\mathbb{H})}
		\in L^2([t_0,+\infty)).\)
		Then the following statements hold:
		\begin{enumerate}[label=\textup{(\roman*)}]
			\item
			\(
			\mathbb E\!\left[\int_{t_0}^{+\infty}\|V(s)\|^2\,ds\right]<+\infty,
			\quad
			\mathbb E\!\left[\int_{t_0}^{+\infty}\beta(s)\|T_\lambda(X(s))\|^2\,ds\right]<+\infty.
			\)
			
			If, in addition, \(\beta(t)\ge \underline{\beta}>0\) for all \(t\ge t_0\), then
			\(
			\mathbb E\!\left[\int_{t_0}^{+\infty}\|T_\lambda(X(s))\|^2\,ds\right]<+\infty.
			\)
			
			\item
			\(
			\sup_{t\ge t_0}\mathbb E\bigl[\|X(t)-x^*\|^2\bigr] < +\infty,
			\quad
			\sup_{t\ge t_0}\mathbb E\bigl[\|V(t)\|^2\bigr] < +\infty,
			\quad
			\sup_{t\ge t_0}\mathbb E\bigl[\|X(t)\|^2\bigr] < +\infty.
			\)
		\end{enumerate}
	\end{proposition}

	\vspace{-0.4cm}
	\paragraph{}
	\noindent
	\textbf{Proof}
	Fix \(x^*\in\mathcal S\) and \(\eta\in(0,\underline{\alpha})\) such that
	\[
	0<\lambda<\frac{4\mu}{L^2}
	\quad\text{and}\quad
	\overline{\beta}
	<
	4\eta(\underline{\alpha}-\eta)
	\left(1-\frac{\lambda L^2}{4\mu}\right).
	\]
	Define the Lyapunov function
	\begin{equation}\label{eq:lyapunov-Psi-sspds}
		\Psi_{\eta}(t,x,v)
		:=
		\frac12\bigl\|\eta(x-x^*)+v\bigr\|^2
		+\frac{\eta}{2}\bigl(\alpha(t)-\eta\bigr)
		\|x-x^*\|^2,
	\end{equation}
	for every \((t,x,v)\in[t_0,+\infty)\times\mathbb{H}\times\mathbb{H}.\)
	Since \(\eta<\underline{\alpha}\leq\alpha(t)\), we have
	\(\Psi_\eta(t,x,v)\geq0\).
	Applying Proposition~\ref{prop:ito-ssfbds} to
	\(\Psi_\eta(t,X(t),V(t))\) along the trajectory of
	\eqref{eq:sspds}, with \(R_\lambda\) replaced by \(T_\lambda\), we obtain,
	for every \(t\geq t_0\),
	\begin{align}
		\Psi_\eta(t,X(t),V(t))
		&=
		\Psi_\eta(t_0,X_0,V_0)
		+\frac{\eta}{2}\int_{t_0}^t
		\dot{\alpha}(s)\|X(s)-x^*\|^2\,ds
		\notag\\
		&\quad
		-\int_{t_0}^t
		(\alpha(s)-\eta)\|V(s)\|^2\,ds
		\notag\\
		&\quad
		-\eta\int_{t_0}^t
		\beta(s)
		\langle X(s)-x^*,T_\lambda(X(s))\rangle\,ds
		\notag\\
		&\quad
		-\int_{t_0}^t
		\beta(s)
		\langle V(s),T_\lambda(X(s))\rangle\,ds
		\notag\\
		&\quad
		+\int_{t_0}^t
		\Big\langle
		\Phi(s,X(s))^*
		\bigl(\eta(X(s)-x^*)+V(s)\bigr),
		dW(s)
		\Big\rangle
		\notag\\
		&\quad
		+\frac12\int_{t_0}^t
		\|\Phi(s,X(s))\|_{\mathcal L_2(\mathbb{U}_Q,\mathbb{H})}^2\,ds.
		\label{eq:ito--energy-sspds}
	\end{align}
	
	Define, for almost every \(s\geq t_0\),
	\begin{align}
		D_\eta^{\mathrm P}(s)
		:={}&
		(\alpha(s)-\eta)\|V(s)\|^2
		-\frac{\eta}{2}\dot{\alpha}(s)
		\|X(s)-x^*\|^2
		\notag\\
		&\quad
		+\eta\beta(s)
		\langle X(s)-x^*,T_\lambda(X(s))\rangle
		\notag\\
		&\quad
		+\beta(s)
		\langle V(s),T_\lambda(X(s))\rangle.
		\label{eq:def-D-eta-sspds}
	\end{align}
	Then \eqref{eq:ito--energy-sspds} can be written as
	\begin{align}
		\Psi_\eta(t,X(t),V(t))
		&=
		\Psi_\eta(t_0,X_0,V_0)
		\notag\\
		&\quad
		-\underbrace{
			\int_{t_0}^t
			D_\eta^{\mathrm P}(s) ds
		}_{U_t}
		\notag\\
		&\quad
		+\underbrace{
			\int_{t_0}^t
			\Big\langle
			\Phi(s,X(s))^*
			\bigl(\eta(X(s)-x^*)+V(s)\bigr),
			dW(s)
			\Big\rangle
		}_{N_t}
		\notag\\
		&\quad
		+\underbrace{
			\frac12\int_{t_0}^t
			\|\Phi(s,X(s))\|_{\mathcal L_2(\mathbb{U}_Q,\mathbb{H})}^2\,ds
		}_{A_t}.
		\label{eq:ito-final-energy-sspds}
	\end{align}
	
	We now estimate \(D_\eta^{\mathrm P}(s)\). By
	Proposition~\ref{eq:prop401}\textup{(i)}, for every \(x\in\mathbb{H}\),
	\begin{equation}\label{eq:Tlambda-lower-bound-sspds}
		\langle T_\lambda(x),x-x^*\rangle
		\geq
		\left(1-\frac{\lambda L^2}{4\mu}\right)
		\|T_\lambda(x)\|^2.
	\end{equation}
	Applying \eqref{eq:Tlambda-lower-bound-sspds} with \(x=X(s)\), we obtain
	\begin{equation}\label{eq:Tlambda-term-estimate-1-sspds}
		\eta\beta(s)
		\langle X(s)-x^*,T_\lambda(X(s))\rangle
		\geq
		\eta\beta(s)
		\left(1-\frac{\lambda L^2}{4\mu}\right)
		\|T_\lambda(X(s))\|^2.
	\end{equation}
	Moreover, by the Cauchy--Schwarz inequality,
	\eqref{eq:Tlambda-lower-bound-sspds} gives
	\[
	\left(1-\frac{\lambda L^2}{4\mu}\right)
	\|T_\lambda(X(s))\|
	\leq
	\|X(s)-x^*\|.
	\]
	Consequently,
	\[
	\|X(s)-x^*\|^2
	\geq
	\left(1-\frac{\lambda L^2}{4\mu}\right)^2
	\|T_\lambda(X(s))\|^2.
	\]
	Since \(\dot{\alpha}(s)\leq0\), we have
	\(-\frac{\eta}{2}\dot{\alpha}(s)\geq0\). Hence,
	\begin{equation}\label{eq:alpha-dot-Tlambda-sspds}
		-\frac{\eta}{2}\dot{\alpha}(s)
		\|X(s)-x^*\|^2
		\geq
		-\frac{\eta}{2}\dot{\alpha}(s)
		\left(1-\frac{\lambda L^2}{4\mu}\right)^2
		\|T_\lambda(X(s))\|^2.
	\end{equation}
	Furthermore, for every \(\varepsilon>0\), Young's inequality yields
	\begin{equation}\label{eq:Tlambda-term-estimate-2-sspds}
		\beta(s)\langle V(s),T_\lambda(X(s))\rangle
		\geq
		-\frac{\beta(s)\varepsilon}{2}\|V(s)\|^2
		-\frac{\beta(s)}{2\varepsilon}
		\|T_\lambda(X(s))\|^2.
	\end{equation}
	Combining \eqref{eq:Tlambda-term-estimate-1-sspds},
	\eqref{eq:alpha-dot-Tlambda-sspds}, and
	\eqref{eq:Tlambda-term-estimate-2-sspds} with
	\eqref{eq:def-D-eta-sspds}, we obtain
	\begin{align}
		D_\eta^{\mathrm P}(s)
		&\geq
		\left(
		\alpha(s)-\eta-\frac{\beta(s)\varepsilon}{2}
		\right)\|V(s)\|^2
		\notag\\
		&\quad
		+\Bigg[
		\beta(s)
		\left(
		\eta\left(1-\frac{\lambda L^2}{4\mu}\right)
		-\frac{1}{2\varepsilon}
		\right)
		\notag\\
		&\hspace{4.2cm}
		-\frac{\eta}{2}\dot{\alpha}(s)
		\left(1-\frac{\lambda L^2}{4\mu}\right)^2
		\Bigg]
		\|T_\lambda(X(s))\|^2.
		\label{eq:D-eta-first-lower-bound-sspds}
	\end{align}
	The assumption
	\[
	\overline{\beta}
	<
	4\eta(\underline{\alpha}-\eta)
	\left(1-\frac{\lambda L^2}{4\mu}\right)
	\]
	implies that
	\[
	\frac{1}{
		2\eta\left(1-\frac{\lambda L^2}{4\mu}\right)}
	<
	\frac{2(\underline{\alpha}-\eta)}{\overline{\beta}}.
	\]
	Therefore, we can choose \(\varepsilon>0\) such that
	\begin{equation}\label{eq:choice-epsilon-energy-sspds}
		\frac{1}{
			2\eta\left(1-\frac{\lambda L^2}{4\mu}\right)}
		<
		\varepsilon
		<
		\frac{2(\underline{\alpha}-\eta)}{\overline{\beta}}.
	\end{equation}
	For this choice, define
	\begin{equation}\label{eq:def-cv-cT-energy-sspds}
		c_V
		:=
		\underline{\alpha}-\eta
		-\frac{\overline{\beta}\varepsilon}{2},
		\quad
		c_T
		:=
		\eta\left(1-\frac{\lambda L^2}{4\mu}\right)
		-\frac{1}{2\varepsilon}.
	\end{equation}
	Then \(c_V>0\) and \(c_T>0\).
	
	Since \(\alpha(s)\geq\underline{\alpha}\) and
	\(\beta(s)\leq\overline{\beta}\), we have
	\begin{equation}\label{eq:V-term-bound-sspds}
		\alpha(s)-\eta-\frac{\beta(s)\varepsilon}{2}
		\geq c_V.
	\end{equation}
	Moreover, since \(\dot{\alpha}(s)\leq0\),
	\begin{align}
		&\beta(s)
		\left(
		\eta\left(1-\frac{\lambda L^2}{4\mu}\right)
		-\frac{1}{2\varepsilon}
		\right)
		-\frac{\eta}{2}\dot{\alpha}(s)
		\left(1-\frac{\lambda L^2}{4\mu}\right)^2
		\notag\\
		&\qquad\geq
		c_T\beta(s).
		\label{eq:T-term-bound-sspds}
	\end{align}
	Substituting \eqref{eq:V-term-bound-sspds} and
	\eqref{eq:T-term-bound-sspds} into
	\eqref{eq:D-eta-first-lower-bound-sspds}, we obtain
	\begin{equation}\label{eq:D-eta-nonnegative-sspds}
			D_\eta^{\mathrm P}(s)
			\geq
			c_V\|V(s)\|^2
			+c_T\beta(s)\|T_\lambda(X(s))\|^2
			\geq0.
	\end{equation}
	This holds for almost every \(s\geq t_0\), almost surely. Therefore,
	\eqref{eq:ito-final-energy-sspds} yields
	\begin{align}
		\Psi_\eta(t,X(t),V(t))
		&\leq
		\Psi_\eta(t_0,X_0,V_0)
		-\int_{t_0}^t
		\Bigl[
		c_V\|V(s)\|^2
		+c_T\beta(s)\|T_\lambda(X(s))\|^2
		\Bigr]\,ds
		\notag\\
		&\quad
		+\int_{t_0}^t
		\Big\langle
		\Phi(s,X(s))^*
		\bigl(\eta(X(s)-x^*)+V(s)\bigr),
		dW(s)
		\Big\rangle
		\notag\\
		&\quad
		+\frac12\int_{t_0}^t
		\|\Phi(s,X(s))\|_{\mathcal L_2(\mathbb{U}_Q,\mathbb{H})}^2\,ds.
		\label{eq:ito-final-estimate-energy-sspds}
	\end{align}
	
	The rest of the proof proceeds similarly to that of Proposition~\ref{prop:energy-ssfbds}, 
	and therefore the conclusions \textup{(i)} and \textup{(ii)} follow. 
	
	\hfill \(\square\)

	\begin{remark}\rm{}\label{rem:stepsize-condition-sspds}
		The condition
		\(\overline{\beta}
		<
		4\eta(\underline{\alpha}-\eta)
		\left(
		1-\frac{\lambda L^2}{4\mu}
		\right)\)
		is equivalent to the admissible stepsize restriction
		\[
		0<\lambda<
		\frac{4\mu}{L^2}
		\left(
		1-
		\frac{\overline{\beta}}
		{4\eta(\underline{\alpha}-\eta)}
		\right),
		\]
		provided that
		\(\overline{\beta}
		<
		4\eta(\underline{\alpha}-\eta)\).
		Moreover, choosing \(\eta=\frac{\underline{\alpha}}{2}\),
		which maximizes \(4\eta(\underline{\alpha}-\eta)\), yields the largest admissible range for \(\lambda\):
		\[
		0<\lambda<
		\frac{4\mu}{L^2}
		\left(
		1-
		\frac{\overline{\beta}}
		{\underline{\alpha}^{2}}
		\right),
		\]
		provided that \(\overline{\beta}<\underline{\alpha}^{2}\).
	\end{remark}
	
	We now turn to the asymptotic behavior of the trajectories generated by \eqref{eq:sspds}. The following theorem establishes several fundamental almost sure properties of the stochastic projected dynamical system. These properties will play a key role in proving the almost sure strong convergence of the trajectories.

	\begin{theorem}(Almost sure boundedness and asymptotic properties)\label{thm:asymptotic-sspds}
		Consider the stochastic projected dynamical system \eqref{eq:sspds} under the same assumptions as in Proposition~\ref{prop:energy-sspds}. 
		Then the unique strong solution \((X(t),V(t)) \in S^{\,2}_{\mathbb{H}\times\mathbb{H}}[t_0]\) of \eqref{eq:sspds} satisfies the following properties:
		\begin{enumerate}[label=\textup{(\roman*)}]
			\item
			\(
			\int_{t_0}^{+\infty}\|V(s)\|^2\,ds<+\infty,
			\quad
			\int_{t_0}^{+\infty}\beta(s)\|T_\lambda(X(s))\|^2\,ds<+\infty
			\) almost surely.

			\item For the unique solution \(x^*\in\mathcal S\), the limit
			\(
			\lim_{t\to+\infty}\|X(t)-x^*\|
			\)
			exists almost surely.
			
			\item
			\(
			\sup_{t\ge t_0}\|X(t)\|<+\infty
			\) almost surely.
		\end{enumerate}
	\end{theorem}
	\vspace{-0.6cm}
	\paragraph{}
	\noindent
	\textbf{Proof}
	The proof proceeds along the same lines as that of Theorem~\ref{thm:asymptotic-ssfbds}, 
	with \(R_\lambda\) replaced by \(T_\lambda\). We only outline the main steps.
	
	Let \(\Psi_\eta\), \(c_V\), and \(c_T\) be as in Proposition~\ref{prop:energy-sspds}. 
	From Proposition~\ref{prop:energy-sspds}, we have
	\[
	\Psi_\eta(t,X(t),V(t))
	=
	\Psi_\eta(t_0,X_0,V_0)-U_t+N_t+A_t,
	\]
	where
	\[
	U_t:=\int_{t_0}^t D_\eta^{\mathrm P}(s) ds,
	\]
	and \(N_t\), \(A_t\) are defined as in Proposition~\ref{prop:energy-sspds}.
	Since \(U_t\) and \(A_t\) are nondecreasing processes, while \(N_t\) is a continuous martingale, and
	\[
	A_t\le \frac12\int_{t_0}^{+\infty}\Phi_\infty(s)^2\,ds<+\infty,
	\]
	it follows from Theorem~\ref{thm:semimartingale-conv-H} that the limit 
	\(\lim_{t\to+\infty}\Psi_\eta(t,X(t),V(t))\) exists and is finite, and that 
	\(\lim_{t\to+\infty}U_t<+\infty\) almost surely. Consequently, conclusion~\textup{(i)} follows from	\eqref{eq:D-eta-nonnegative-sspds}.
	
	For \textup{(ii)}, define
	\[
	P(t,X,V)
	:=
	\frac{\alpha(t)}{2}\|X-x^*\|^2+\langle X-x^*,V\rangle.
	\]
	Since
	\[
	\Psi_\eta(t,X(t),V(t))
	=
	\frac12\|V(t)\|^2+\eta\,P(t,X(t),V(t))
	\]
	admits a finite limit almost surely, we obtain
	\[
	\lim_{t\to+\infty}P(t,X(t),V(t))<+\infty
	\quad \text{a.s.}
	\]
	Now, setting \(\phi(t):=\|X(t)-x^*\|^2\) and \(\psi(t):=2\langle X(t)-x^*,V(t)\rangle\), we have
	\[
	\phi(t)=\phi(t_0)+\int_{t_0}^t \psi(s)\,ds,
	\quad
	\alpha(t)\phi(t)+\psi(t)=2P(t,X(t),V(t)).
	\]
	The conclusion follows from Lemma~\ref{lem:variable-alpha-limit}.
	
	Finally, \textup{(iii)} follows exactly as in Theorem~\ref{thm:asymptotic-ssfbds}\textup{(iii)}, using the continuity of the trajectories together with the separability of \(\mathbb{H}\).
	
	\hfill \(\square\)

	\paragraph{}
	The preceding theorem establishes boundedness and asymptotic regularity properties of the trajectories. We now show that, under the additional assumption that the relaxation parameter is bounded away from zero, these properties imply almost sure strong convergence to the unique solution of the variational inequality.

	\begin{theorem}(Almost sure strong convergence and residual decay)\label{thm:strong-conv-sspds}
		Consider the stochastic projected dynamical system~\eqref{eq:sspds} under the assumptions of Proposition~\ref{prop:energy-sspds}. Assume in addition that there exists \(\underline{\beta}>0\) such that \(\beta(t)\ge \underline{\beta}>0,
		\,\, \forall t\ge t_0.\)
		Let \((X(t),V(t)) \in S^{\,2}_{\mathbb{H}\times\mathbb{H}}[t_0]\) denote the unique strong solution of~\eqref{eq:sspds}. Then:
		\begin{enumerate}[label=\textup{(\roman*)}]
			\item \(\|V(t)\|\to 0\) almost surely as \(t\to+\infty\).
			
			\item \(\|T_\lambda(X(t))\|\to 0\) almost surely as \(t\to+\infty\).
			
			\item \(X(t)\to x^*\) strongly in \(\mathbb{H}\) almost surely, where \(x^*\) is the unique element of \(\mathcal S\).
		\end{enumerate}
	\end{theorem}   
	\vspace{-0.6cm}
	\paragraph{}
	\noindent
	\textbf{Proof}
	The proof follows the same line of argument as in Theorem~\ref{thm:strong-conv-ssfbds}, with \(R_\lambda\) replaced by \(T_\lambda\).
	
	For \textup{(i)}, arguing exactly as in Theorem~\ref{thm:strong-conv-ssfbds}\textup{(i)}, the finiteness of
	\[
	\int_{t_0}^{+\infty}\|V(s)\|^2\,ds
	\]
	together with the existence of the limit of \(\Psi_\eta(t,X(t),V(t))\) yields
	\[
	\lim_{t\to+\infty}\|V(t)\|=0
	\quad \text{a.s.}
	\]
	
	By Theorem~\ref{thm:asymptotic-sspds}\textup{(i)},
	\[
	\int_{t_0}^{+\infty}\beta(s)\|T_\lambda(X(s))\|^2\,ds<+\infty
	\quad \text{a.s.}
	\]
	Since \(\beta(t)\ge \underline{\beta}>0\), it follows that
	\[
	\int_{t_0}^{+\infty}\|T_\lambda(X(s))\|^2\,ds<+\infty
	\quad \text{a.s.}
	\]
	Using the continuity of the trajectories and the Lipschitz continuity of \(T_\lambda\), the same contradiction argument as in Theorem~\ref{thm:strong-conv-ssfbds}\textup{(ii)} shows that
	\[
	\lim_{t\to+\infty}\|T_\lambda(X(t))\|=0
	\quad \text{a.s.}
	\]
	
	Finally, by the projection residual estimate (Proposition~\ref{eq:prop401}\textup{(ii)}),
	\[
	\|X(t)-x^*\|
	\le
	\frac{1+\lambda\mu+\lambda L}{\lambda\mu}\,
	\|T_\lambda(X(t))\|,
	\quad \forall t\ge t_0,
	\]
	and therefore
	\[
	X(t)\to x^*
	\quad \text{strongly in }\mathbb{H} \text{ almost surely}.
	\]
	\hfill \(\square\)
	\paragraph{}
	The following remark records an error bound that will be useful in interpreting the convergence results.

	\begin{remark} \rm{}
		By Proposition~\ref{eq:prop401}, the following error bound holds:
		\[
		\left(1-\frac{\lambda L^2}{4\mu}\right)\|T_\lambda(X(t))\|
		\le
		\|X(t)-x^*\|
		\le
		\frac{1+\lambda\mu+\lambda L}{\lambda\mu}\|T_\lambda(X(t))\|,
		\quad \forall t\ge t_0.
		\]
		Thus, whenever \(0<\lambda<4\mu/L^2\), the projection residual and the distance to the solution are equivalent up to positive constants.
	\end{remark}

	\subsection{ Convergence in Expectation of the Trajectories of \eqref{eq:sspds}}
	
	Having established almost sure convergence of the trajectories, we now study their behavior in expectation. We first derive ergodic estimates for the projection residual and then establish pointwise estimates and mean-square convergence rates for the state and velocity variables.
	
	\begin{theorem}(Ergodic residual estimate)\label{thm:ergodic-sspds}
		Consider the stochastic projected dynamical system~\eqref{eq:sspds},
		where \(F:\mathbb{H}\to\mathbb{H}\) is globally \(L\)-Lipschitz
		continuous and \(\mu\)-strongly pseudomonotone on \(K\), and suppose
		that Assumption~\ref{ass:H2} holds. Let the initial data
		\((X_0,V_0)\in L^2(\Omega;\mathbb{H}\times\mathbb{H})\) be
		\(\mathcal F_{t_0}\)-measurable.
		Assume further that  \(\alpha\in C^1([t_0,+\infty))\) is nonincreasing and
\(\beta:[t_0,+\infty)\to[0,+\infty)\) is measurable, subject to the bounds
\[
0<\underline{\alpha}
\leq\alpha(t)
\leq\overline{\alpha},
\quad
0\leq\beta(t)\leq\overline{\beta},
\quad t\geq t_0.
\]
		Suppose that there exists \(\eta\in(0,\underline{\alpha})\) such that
		\[
		0<\lambda<\frac{4\mu}{L^2},
		\quad
		\overline{\beta}
		<
		4\eta(\underline{\alpha}-\eta)
		\left(1-\frac{\lambda L^2}{4\mu}\right).
		\]
		Then there exist constants
		\[
		\varepsilon>0, \quad 
		c_V:=\underline{\alpha}-\eta-\frac{\overline{\beta}\varepsilon}{2}>0,
		\quad
		c_T:=\eta\left(1-\frac{\lambda L^2}{4\mu}\right)-\frac{1}{2\varepsilon}>0,
		\]
		such that the unique strong solution \((X(t),V(t)) \in S^{\,2}_{\mathbb{H}\times\mathbb{H}}[t_0]\) of~\eqref{eq:sspds} satisfies the following properties.
		
		\begin{enumerate}[label=\textup{(\roman*)}]
			\item If there exists \(\mathfrak C>0\) such that
			\(
			\|\Phi(t,x)\|_{\mathcal L_2(\mathbb{U}_Q,\mathbb{H})}
			\le \mathfrak C,
			\,\, \forall t\ge t_0,\ \forall x\in\mathbb{H},
			\)
			then, for every \(t>t_0\),
			\begin{equation}\label{eq:ergodic-residual-sspds}
				\mathbb E\!\left[
				\frac{1}{t-t_0}\int_{t_0}^{t}\|T_\lambda(X(s))\|^2\,ds
				\right]
				\le
				\frac{\mathbb E\bigl[\Psi_\eta(t_0,X_0,V_0)\bigr]}
				{c_T\underline{\beta}(t-t_0)}
				+
				\frac{\mathfrak C^2}{2c_T\underline{\beta}}.
			\end{equation}
			
			\item If
			\(
			\Phi_\infty(t):=\sup_{x\in\mathbb{H}}\|\Phi(t,x)\|_{\mathcal L_2(\mathbb{U}_Q,\mathbb{H})}
			\in L^2([t_0,+\infty)),
			\)
			then
			\begin{equation}\label{eq:ergodic-residual-sspds-L2}
				\mathbb E\!\left[
				\frac{1}{t-t_0}\int_{t_0}^{t}\|T_\lambda(X(s))\|^2\,ds
				\right]
				=
				\mathcal O\!\left(\frac{1}{t}\right)
				\quad \text{as } t\to+\infty.
			\end{equation}
		\end{enumerate}
	\end{theorem}

	\vspace{-0.6cm}
	\paragraph{}
	\noindent
	\textbf{Proof}
	The proof follows the same arguments as in Theorem~\ref{thm:ergodic-ssfbds}, with the residual mapping \(R_\lambda\) replaced by \(T_\lambda\). We briefly outline the main steps.
	
	Let \(\Psi_\eta\) be defined as in Proposition~\ref{prop:energy-sspds}, and set
	\[
	G(t):=\mathbb E\bigl[\Psi_\eta(t,X(t),V(t))\bigr].
	\]
	Taking expectations in \eqref{eq:ito-final-estimate-energy-sspds} and using \(\mathbb E[N_t]=0\), we obtain
	\begin{align}
		G(t)
		&+
		\mathbb E\!\left[\int_{t_0}^{t}
		\Bigl(c_V\|V(s)\|^2+c_T\beta(s)\|T_\lambda(X(s))\|^2\Bigr)\,ds\right]\notag\\
		&\le
		G(t_0)
		+
		\frac12\,\mathbb E\!\left[\int_{t_0}^{t}
		\|\Phi(s,X(s))\|_{\mathcal L_2(\mathbb{U}_Q,\mathbb{H})}^2\,ds\right].
		\label{eq:G-inequality-sspds}
	\end{align}
	In particular,
	\[
	c_T\,\mathbb E\!\left[\int_{t_0}^{t}
	\beta(s)\|T_\lambda(X(s))\|^2\,ds\right]
	\le
	G(t_0)
	+
	\frac12\,\mathbb E\!\left[\int_{t_0}^{t}
	\|\Phi(s,X(s))\|_{\mathcal L_2(\mathbb{U}_Q,\mathbb{H})}^2\,ds\right].
	\]
	Using \(\beta(s)\ge \underline{\beta}\), we deduce
	\[
	c_T\underline{\beta}\,
	\mathbb E\!\left[\int_{t_0}^{t}\|T_\lambda(X(s))\|^2\,ds\right]
	\le
	G(t_0)
	+
	\frac12\,\mathbb E\!\left[\int_{t_0}^{t}
	\|\Phi(s,X(s))\|_{\mathcal L_2}^2\,ds\right].
	\]
	Statement~\textup{(i)} follows from the uniform boundedness of \(\Phi\), while \textup{(ii)} follows from the integrability of \(\Phi_\infty\), by the same reasoning as in Theorem~\ref{thm:ergodic-ssfbds}, which yields the rate \(\mathcal O(1/t)\) as \(t\to+\infty\).
	\hfill \(\square\)

	\paragraph{}
	We now derive quantitative pointwise estimates in expectation for the trajectories generated by \eqref{eq:sspds}. The following result provides bounds for the state and velocity variables under bounded or asymptotically vanishing diffusion, with the convergence rate determined by the decay of the diffusion intensity.
	\begin{theorem}(Pointwise estimates in expectation)
		\label{thm:exp-mean-sspds}
		Consider the stochastic projected dynamical system~\eqref{eq:sspds} under the assumptions of Theorem~\ref{thm:ergodic-sspds}. Define
		\(\kappa_\lambda
		:=
		\frac{1+\lambda\mu+\lambda L}{\lambda\mu}\)
		and
		\(\rho
		:=
		\min\left\{
		\frac{2c_V}{1+\eta},
		\frac{2c_T\underline{\beta}}
		{\eta(\overline{\alpha}+1)\kappa_\lambda^2}
		\right\}.\)
		where \(\eta\), \(c_V\), and \(c_T\) are given in Theorem~\ref{thm:ergodic-sspds}. Set
		\(c_\eta
		:=
		\frac14
		\left[
		1+\eta\underline{\alpha}
		-
		\sqrt{(1-\eta\underline{\alpha})^2+4\eta^2}
		\right]>0.\)
		Then the following statements hold for the unique strong solution
		\((X(t),V(t))\in S^{\,2}_{\mathbb{H}\times\mathbb{H}}[t_0]\) and
		\(x^*\in\mathcal S\).
		
		\begin{enumerate}[label=\textup{(\roman*)}]
			\item If there exists \(\mathfrak C>0\) such that
			\(
			\|\Phi(t,x)\|_{\mathcal L_2(\mathbb{U}_Q,\mathbb{H})}
			\le \mathfrak C,
			\,\, \forall t\ge t_0,\ \forall x\in\mathbb{H},
			\)
			then, for every \(t\ge t_0\),
			\begin{equation}\label{eq:state-exp-sspds}
				\mathbb E\!\left[\|X(t)-x^*\|^2+\|V(t)\|^2\right]
				\le
				\frac{1}{c_\eta}
				\mathbb E\bigl[\Psi_\eta(t_0,X_0,V_0)\bigr]e^{-\rho(t-t_0)}
				+
				\frac{\mathfrak C^2}{2\rho c_\eta}.
			\end{equation}
			Consequently,
			\begin{align}
				\mathbb{E}\bigl[\|X(t)-x^*\|^2\bigr]
				&\le
				\frac{1}{c_\eta}
				\mathbb E\bigl[\Psi_\eta(t_0,X_0,V_0)\bigr]e^{-\rho(t-t_0)}
				+
				\frac{\mathfrak C^2}{2\rho c_\eta},
				\label{eq:X-exp-sspds}\\
				\mathbb{E}\bigl[\|V(t)\|^2\bigr]
				&\le
				\frac{1}{c_\eta}
				\mathbb E\bigl[\Psi_\eta(t_0,X_0,V_0)\bigr]e^{-\rho(t-t_0)}
				+
				\frac{\mathfrak C^2}{2\rho c_\eta}.
				\label{eq:V-exp-sspds}
			\end{align}
			
			\item If, in addition, \(\Phi_\infty\) is nonincreasing and vanishes at infinity, then for every \(\theta\in(0,1)\) and every \(t\ge t_0\),
			\begin{align}
				\mathbb E\!\left[\|X(t)-x^*\|^2+\|V(t)\|^2\right]
				&\le
				\frac{1}{c_\eta}
				\mathbb E\bigl[\Psi_\eta(t_0,X_0,V_0)\bigr]e^{-\rho(t-t_0)}
				+
				\frac{\mathfrak C^2}{2\rho c_\eta}
				e^{-\rho(1-\theta)(t-t_0)}
				+
				\frac{\Phi_\infty^2(t_0+\theta(t-t_0))}{2\rho c_\eta}.
				\label{eq:state-exp-sspds-refined}
			\end{align}
			Consequently,
			\begin{align}
				\mathbb{E}\bigl[\|X(t)-x^*\|^2\bigr]
				&\le
				\frac{1}{c_\eta}
				\mathbb E\bigl[\Psi_\eta(t_0,X_0,V_0)\bigr]e^{-\rho(t-t_0)}
				+
				\frac{\mathfrak C^2}{2\rho c_\eta}
				e^{-\rho(1-\theta)(t-t_0)}
				+
				\frac{\Phi_\infty^2(t_0+\theta(t-t_0))}{2\rho c_\eta},
				\label{eq:X-exp-sspds-refined}\\
				\mathbb{E}\bigl[\|V(t)\|^2\bigr]
				&\le
				\frac{1}{c_\eta}
				\mathbb E\bigl[\Psi_\eta(t_0,X_0,V_0)\bigr]e^{-\rho(t-t_0)}
				+
				\frac{\mathfrak C^2}{2\rho c_\eta}
				e^{-\rho(1-\theta)(t-t_0)}
				+
				\frac{\Phi_\infty^2(t_0+\theta(t-t_0))}{2\rho c_\eta}.
				\label{eq:V-exp-sspds-refined}
			\end{align}
		\end{enumerate}
	\end{theorem}
	\vspace{-0.6cm}
	\paragraph{}
	\noindent
	\textbf{Proof}      
	The proof follows the same lines as that of Theorem~\ref{thm:exp-mean-ssfbds}, with \(R_\lambda\) replaced by \(T_\lambda\). We only indicate the main modifications.
	
	Let \(\Psi_\eta\) be as in Proposition~\ref{prop:energy-sspds}, and set \(G(t):=\mathbb E\bigl[\Psi_\eta(t,X(t),V(t))\bigr].\)
	By the projection residual estimate from Proposition~\ref{eq:prop401}\textup{(ii)}, we have
	\begin{equation}\label{eq:projection-res-bound-exp-sspds}
		\|x-x^*\|
		\le
		\kappa_\lambda\|T_\lambda(x)\|,
		\quad
		\kappa_\lambda:=\frac{1+\lambda\mu+\lambda L}{\lambda\mu}.
	\end{equation}
	Using \eqref{eq:projection-res-bound-exp-sspds}, Young's inequality, and the bound \(\alpha(t)\le \overline{\alpha}\), we obtain
	\begin{equation}\label{eq:Psi-upper-exp-sspds}
		\Psi_\eta(t,x,v)
		\le
		\frac{1+\eta}{2}\|v\|^2
		+
		\frac{\eta(\overline{\alpha}+1)\kappa_\lambda^2}{2}\|T_\lambda(x)\|^2.
	\end{equation}
	Therefore, by the definition of \(\rho\) and the lower bound \(\beta(t)\ge \underline{\beta}\), \eqref{eq:Psi-upper-exp-sspds} gives
	\begin{equation}\label{eq:rho-Psi-exp-sspds}
		\rho\,\Psi_\eta(t,x,v)
		\le
		c_V\|v\|^2
		+
		c_T\beta(t)\|T_\lambda(x)\|^2.
	\end{equation}
	Using \eqref{eq:rho-Psi-exp-sspds}, integrating \eqref{eq:G-inequality-sspds} over \([t_0,t]\), and applying Fubini's theorem, we obtain
	\begin{equation}\label{eq:G-ineq-sspds}
		G(t)
		\le
		G(t_0)
		-
		\rho\int_{t_0}^{t}G(s)\,ds
		+
		\frac12\,\mathbb E\!\left[\int_{t_0}^{t}
		\|\Phi(s,X(s))\|_{\mathcal L_2(\mathbb{U}_Q,\mathbb{H})}^2\,ds\right].
	\end{equation}
	
	Next, using the uniform bound \(\|\Phi(t,x)\|_{\mathcal L_2(\mathbb{U}_Q,\mathbb{H})}
	\le \mathfrak C,
	\quad \forall t\ge t_0,\ \forall x\in\mathbb{H},\)
	in \eqref{eq:G-ineq-sspds}, and applying Lemma~\ref{lem:comparison} to the linear differential equation
	\[
	y'(t)=-\rho y(t)+\frac{\mathfrak C^2}{2},
	\]
	we obtain
	\begin{equation}\label{eq:G-exp-sspds}
		G(t)\le G(t_0)e^{-\rho(t-t_0)}+\frac{\mathfrak C^2}{2\rho}.
	\end{equation}
	Since the Lyapunov function is the same as that in Proposition~\ref{prop:energy-ssfbds}, the estimate \eqref{eq:lower-bound-Psi-energy-expectation} remains valid, namely,
	\begin{equation}\label{eq:lower-bound-Psi-energy-expectation-sspds}
		\mathbb{E}\bigl[\Psi_\eta(t,X(t),V(t))\bigr]
		\ge
		c_\eta
		\left(
		\mathbb E\bigl[\|X(t)-x^*\|^2\bigr]
		+
		\mathbb E\bigl[\|V(t)\|^2\bigr]
		\right),
		\quad \forall t\ge t_0.
	\end{equation}
	where
	\[
	c_\eta
	:=
	\frac14
	\left[
	1+\eta\underline{\alpha}
	-
	\sqrt{(1-\eta\underline{\alpha})^2+4\eta^2}
	\right]
	>0.
	\]   
	Therefore, \eqref{eq:state-exp-sspds} follows from
	\eqref{eq:G-exp-sspds} and
	\eqref{eq:lower-bound-Psi-energy-expectation-sspds}. The estimates
	\eqref{eq:X-exp-sspds} and \eqref{eq:V-exp-sspds} are immediate consequences.
	This completes the proof of \textup{(i)}.

	To prove \textup{(ii)}, replace the constant bound with \(\Phi_\infty(t)\) in \eqref{eq:G-ineq-sspds}, use Lemma~\ref{lem:comparison}, and split the resulting integral as in Theorem~\ref{thm:exp-mean-ssfbds}. This gives \eqref{eq:state-exp-sspds-refined}-\eqref{eq:X-exp-sspds-refined}.
	\hfill \(\square\)

	\begin{remark}\rm
		The deterministic inertial projected dynamical system studied in
		\cite{vuong2021} is recovered from \eqref{eq:sspds} when the diffusion vanishes identically.
		Under suitable stochastic perturbations, we establish almost sure strong
		convergence, ergodic residual estimates, and pointwise estimates in expectation.
		For uniformly bounded diffusion,
		\[
		\mathbb E\!\left[
		\|X(t)-x^*\|^2+\|V(t)\|^2
		\right]
		=
		O\!\left(e^{-\rho(t-t_0)}+\mathfrak C^2\right),
		\]
		which gives exponential convergence toward a noise-dependent neighborhood.
		If \(\Phi_\infty\) is nonincreasing and vanishes asymptotically, then, for every
		\(\theta\in(0,1)\),
		\[
		\mathbb E\!\left[
		\|X(t)-x^*\|^2+\|V(t)\|^2
		\right]
		=
		O\!\left(
		\max\left\{
		e^{-\rho(1-\theta)(t-t_0)},
		\Phi_\infty^2\bigl(t_0+\theta(t-t_0)\bigr)
		\right\}
		\right).
		\]
		Hence, mean-square convergence holds at the slower rate of the deterministic
		dynamics and the diffusion decay. In particular, if
		\(\Phi_\infty(t)=O((1+t)^{-1})\), the mean-square error is
		\(O((1+t)^{-2})\). Exponential convergence to the solution is recovered when
		the diffusion vanishes identically or decays exponentially.
	\end{remark}
	
	\begin{remark} \rm{}
		The framework considered here differs from that of the deterministic inertial projected system studied in \cite{vuong2021}. In particular, the convergence result in \cite[Theorem~2.8]{vuong2021} assumes
		\(
		0<\lambda<\frac{4\mu}{L^2},
		\quad
		\kappa:=1-\frac{\lambda L^2}{4\mu}>0,
		\)
		and requires the damping and relaxation coefficients to satisfy
		\(
		\dot{\alpha}(t)\le0,
		\quad
		\frac{d}{dt}\!\left(\frac{\alpha(t)}{\beta(t)}\right)\le0,
		\)
		together with
		\[
		1<\underline{\alpha}\le\alpha(t)
		\le
		\frac{\kappa\lambda^2\mu^2}{(1+\lambda\mu+\lambda L)^2}\beta(t)+1,
		\quad
		\alpha^2(t)-\alpha(t)-\frac{2\beta(t)}{\kappa}\ge0.
		\]
		
		By contrast, our analysis is based on uniform bounds on the damping and relaxation coefficients,
		\[
		0<\underline{\alpha}\le \alpha(t)\le \overline{\alpha},
		\quad
		\dot{\alpha}(t)\le0,
		\quad
		0<\underline{\beta}\le \beta(t)\le \overline{\beta},
		\]
		together with the stepsize condition
		\(
		0<\lambda<\frac{4\mu}{L^2},
		\)
		and the admissibility requirement
		\[
		\overline{\beta}
		<
		4\eta(\underline{\alpha}-\eta)
		\left(1-\frac{\lambda L^2}{4\mu}\right),
		\]
		for some \(\eta\in(0,\underline{\alpha})\).
		
		In particular, coefficient functions such as
		\[
		\alpha(t)=4+\frac{1}{1+t},
		\quad
		\beta(t)=0.20+0.03\sin t,
		\]
		satisfy the assumptions of the present framework, while
		\(
		\frac{d}{dt}\!\left(\frac{\alpha(t)}{\beta(t)}\right)\le0
		\)
		does not hold in general because of the oscillatory term in \(\beta\).
	\end{remark}
	
	\section{Numerical Simulations} \label{sec:simulation}
	In this section, we present numerical simulations for the stochastic systems \eqref{eq:ssfbds} and \eqref{eq:sspds} for representative monotone inclusion \eqref{eq:MI} and variational inequality \eqref{eq:vi} problems, respectively. Although the underlying test problems are deterministic, they serve as benchmarks for illustrating that the proposed stochastic dynamics remain stable and converge in the presence of random perturbations, consistent with our theoretical findings. 
	
	The examples are chosen to illustrate different regimes covered by the proposed framework. Example~\ref{ex:ssfbds-linear} corresponds to the classical setting \(\gamma_A+\gamma_F>0\), whereas Example~\ref{ex:ssfbds-negative-negative-3d} considers the more challenging case \(\gamma_A+\gamma_F<0\). Although the latter falls outside the standard assumption \(\gamma_A+\gamma_F>0\), the stochastic forward-backward dynamical system \eqref{eq:ssfbds} remains applicable because the sum operator \(A+F\) is strongly monotone and Assumption~\ref{ass:H1} is satisfied. Finally, Example~\ref{ex:sspds-nonlinear} illustrates the stochastic projected dynamical system for a strongly pseudomonotone variational inequality problem.

	In all three examples, the trajectories of the dynamical systems
	\eqref{eq:ssfbds} and \eqref{eq:sspds} are approximated using the explicit
	Euler--Maruyama method:
	\begin{equation}\label{eq:euler-maruyama-scheme}
		\left\{
		\begin{aligned}
			X_{k+1}
			&=X_k+hV_k,\\
			V_{k+1}
			&=V_k-h\alpha(t_k)V_k-h\beta(t_k)\mathcal G_\lambda(X_k)
			+\Phi(t_k,X_k)\Delta W_k.
		\end{aligned}
		\right.
		\tag{EM}
	\end{equation}
	where \(\mathcal G_\lambda=R_\lambda\) for the dynamical system \eqref{eq:ssfbds} and \(\mathcal G_\lambda=T_\lambda\) for the
	system \eqref{eq:sspds}. Here,
	\[
	t_k=t_0+kh,
	\quad
	\Delta W_k=W(t_{k+1})-W(t_k)=\sqrt{h}\,Q^{1/2}\xi_k,
	\]
	where \(\{\xi_k\}_{k\geq0}\) is a sequence of independent standard Gaussian
	random vectors of the appropriate dimension. In all experiments \(\mathbb{U}=\mathbb{H}=\mathbb R^d\) and \(Q=I_{\mathbb{U}}\), so that \(W\) is a standard \(d\)-dimensional Brownian motion and \(\|\cdot\|_{\mathcal L_2(\mathbb{U}_Q,\mathbb{H})}\) coincides with the Frobenius norm.  We use the time-step size \(h=0.01\) in all simulations, while the terminal time \(T\) is specified in each figure caption.
	
	For \(M\) independent realizations, the empirical root-mean-square error is
	defined by
	\[
	\operatorname{RMSE}(t_k)
	=
	\left(
	\frac{1}{M}\sum_{m=1}^{M}
	\|X_k^{(m)}-x^*\|^2
	\right)^{1/2}.
	\]
	In all experiments, the RMSE is estimated using \(M=100\) independent sample
	paths. Common Brownian increments are used when comparing different initial
	conditions or coefficient choices, whereas independent Brownian paths are
	generated for the Monte Carlo estimation of the RMSE. The random seed is fixed at \(11\) to ensure reproducibility of the numerical results. All numerical
	simulations are implemented in \textsc{MATLAB}.

	\begin{example}\label{ex:ssfbds-linear}
		Let \(\mathbb{H}\) be a real separable Hilbert space. Let \(S:\mathbb{H}\to\mathbb{H}\) be a bounded skew-adjoint operator \((S^*=-S)\), and let \(N:\mathbb{H}\to\mathbb{H}\) be a bounded self-adjoint operator satisfying
		\[
		\langle Nx,x\rangle \ge m\|x\|^2,
		\quad \forall x\in\mathbb{H},
		\]
		for some \(m>0\). Define \(A(x):=(-bI+S)x\) and \(F(x):=Nx\), where \(b>0\) and \(m>b\). Then \(A\) is maximally \(\gamma_A\)-monotone with \(\gamma_A=-b<0\), while \(F\) is \(\gamma_F\)-monotone with \(\gamma_F=m>0\) and Lipschitz continuous with constant \(L=\|N\|\). Consequently, \(\gamma=\gamma_A+\gamma_F=m-b>0\).
	\end{example}
	
	For the numerical simulations, we consider \(\mathbb{H}=\mathbb R^2\) with
	\[
	b  =0.1,
	\quad
	S=
	\begin{pmatrix}
		0 & 2\\
		-2 & 0
	\end{pmatrix},
	\quad
	N=
	\begin{pmatrix}
		1 & 0.2\\
		0.2 & 1
	\end{pmatrix}.
	\]
	Then \(\gamma_A=-0.1\), \(\gamma_F=0.8\), \(L=1.2\), and \(\gamma=0.7>0\).
	
\begin{figure}[H]
		\centering
		\includegraphics[width=0.8\textwidth]{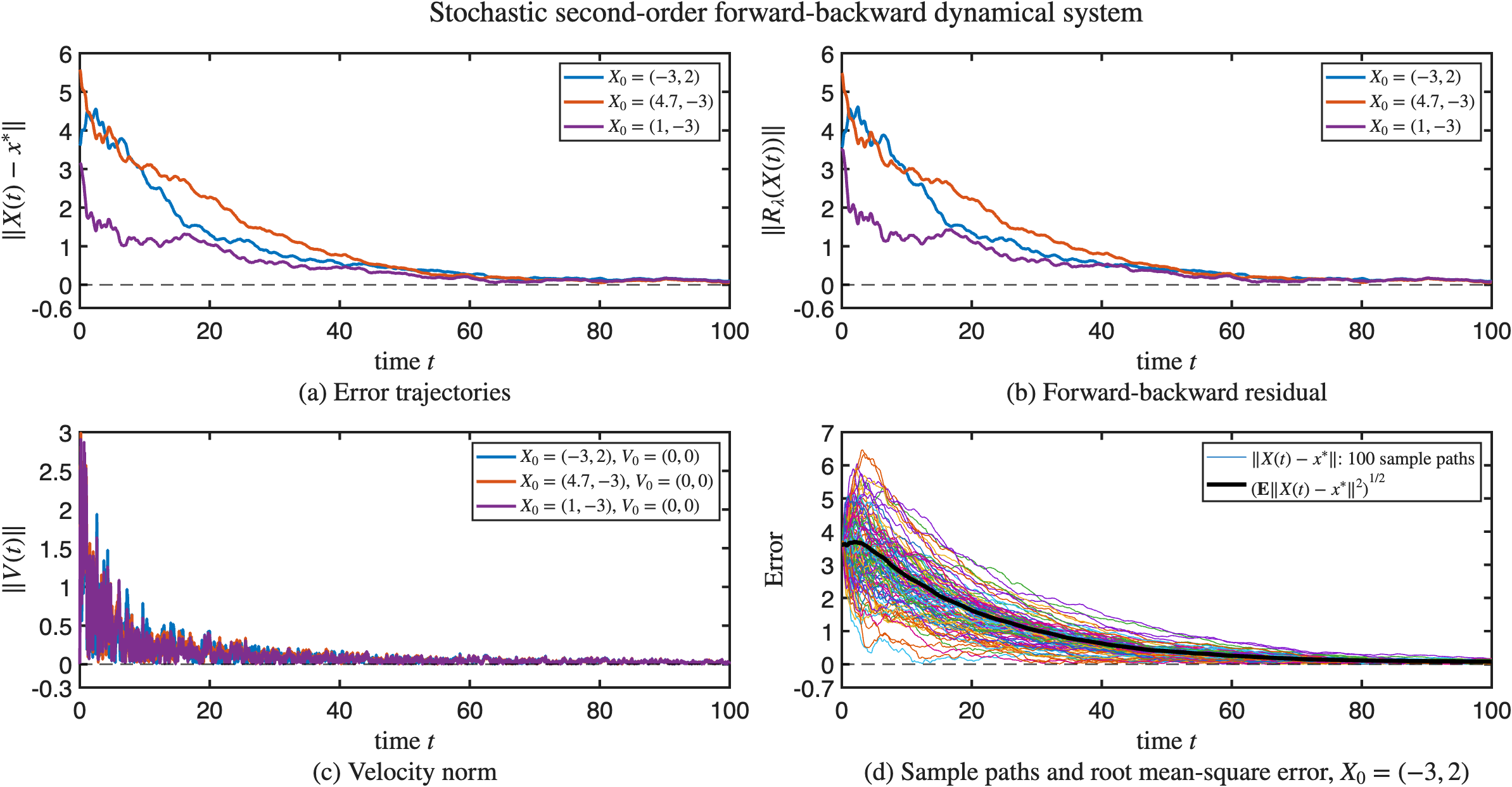}
		\caption{
			Simulation of the system~\eqref{eq:ssfbds} under the time-dependent diffusion coefficient \(\Phi_1(t,x)=\frac{6}{1+t}I_2\)
			and \(\lambda=1.5\).
		}
		\label{fig:ssfbds-two-init}
	\end{figure}

\begin{figure}[H]
		\centering
		\includegraphics[width=0.8\textwidth]{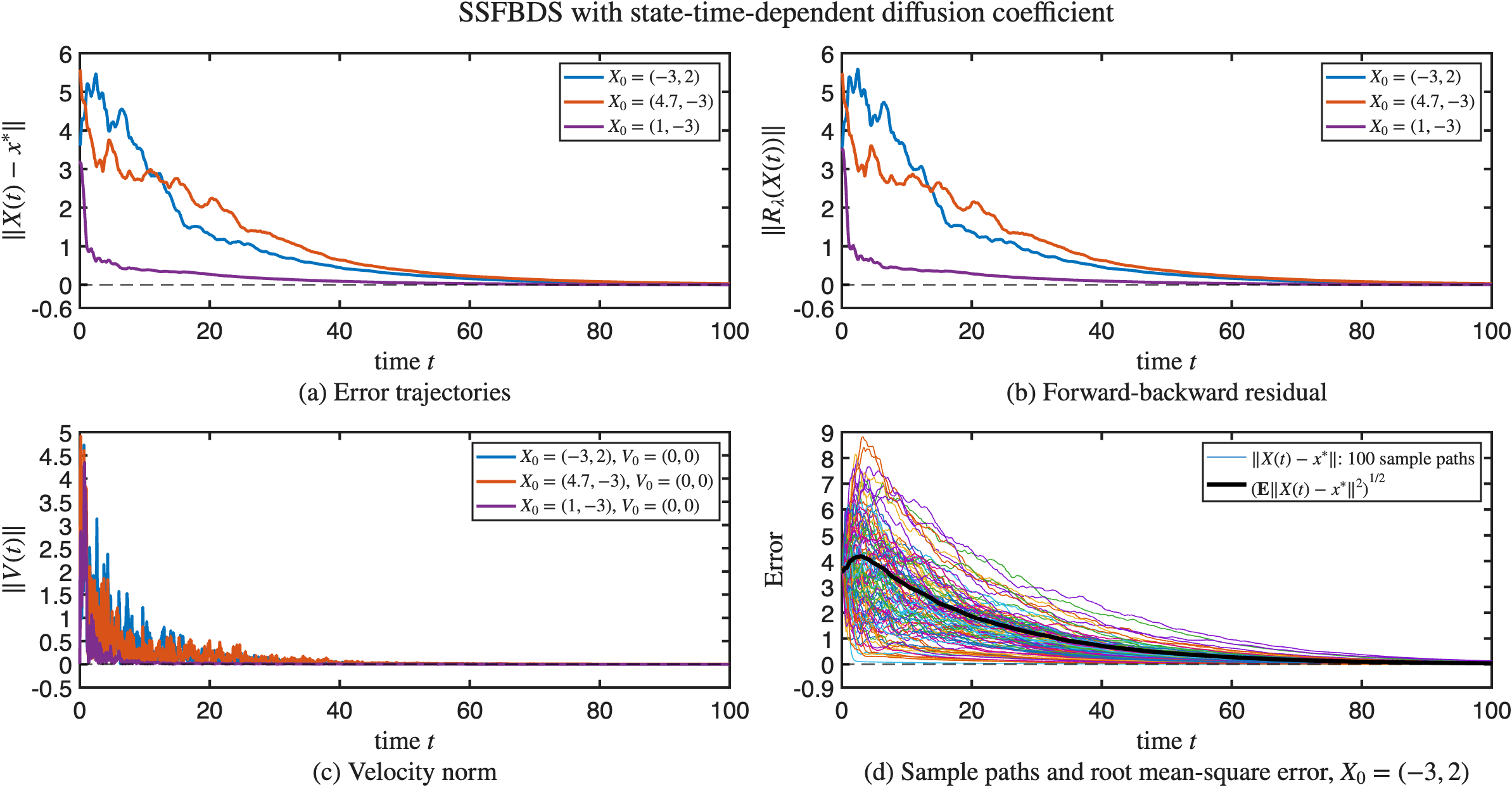}
		\caption{
			Simulation of~\eqref{eq:ssfbds} with the state-time-dependent diffusion coefficient
			\(
			\Phi_2(t,x)=\frac{10}{1+t}
			\operatorname{diag}\!\left(1-e^{-x_1^2},\,1-e^{-x_2^2}\right)
			\)
			and \(\lambda=1.5\).
		}
		\label{fig:ssfbds-state-time-noise}
	\end{figure}

	For the simulations in ~\cref{fig:ssfbds-two-init,fig:ssfbds-state-time-noise}, we use
	\[
	\alpha(t)=4+\frac{1}{1+t},
	\quad
	\beta(t)=0.20+0.03\sin t.
	\]
	Then \(\alpha(t)\in C^1([0,+\infty))\) with \(\dot\alpha(t) \le0\), so \(\alpha(t)\) is nonincreasing. Moreover, \(4\le\alpha(t)\le5,
	\,\,
	0.17\le\beta(t)\le0.23,\)
	and hence \(\underline{\alpha}=4\) and \(\overline{\beta}=0.23\).
	Take \(a=0.972\) and \(\eta=\underline{\alpha}/2=2\). Then, by Remark~\ref{rem:stepsize-condition-ssfbds}, the admissible interval for the step-size parameter is
	\[
	0<\lambda<
	\min\{
	2a\left(1-\frac{\overline{\beta}}{\underline{\alpha}^2}\right),
	-\frac1{\gamma_A}
	\}
	=1.9161.
	\]
	Thus, we use $\lambda=1.5$ for simulation.
	
	For the diffusion coefficients we consider the time-dependent diffusion $\Phi_1(t,x)=\frac{6}{1+t}I_2,$ and the state-time-dependent diffusion $\Phi_2(t,x)= \frac{10}{1+t}\operatorname{diag}\!\left(1-e^{-x_1^2},\,1-e^{-x_2^2}\right)$. 
	
	To illustrate the behavior of the trajectories of
	system~\eqref{eq:ssfbds} under different choices of the damping and
	relaxation coefficients, we consider the five cases listed in
	\cref{tab:ssfbds-simulation-colors}. For Cases~1--4, the corresponding
	bounds are
	\[
	\underline{\alpha}=\alpha_0,
	\quad
	\overline{\beta}=\beta_0.
	\]
	Hence, by Remark~\ref{rem:stepsize-condition-ssfbds}, the admissible range
	of the step-size parameter is
	\[
	0<\lambda
	<
	2(0.972)
	\left(
	1-\frac{\beta_0}{\alpha_0^2}
	\right).
	\]
	For Case~5, we use the same coefficient functions as those used in the
	simulations presented in
	\cref{fig:ssfbds-two-init,fig:ssfbds-state-time-noise}.
	The coefficient choices, the resulting admissible intervals, and the
	corresponding chosen values of \(\lambda\) are summarized in
	\cref{tab:ssfbds-simulation-colors}.

	\begin{table}[H]
		\centering
		\small
		\renewcommand{\arraystretch}{1.2}
		\setlength{\tabcolsep}{5pt}
		\caption{Coefficient choices and the corresponding admissible ranges of
			the step-size parameter \(\lambda\) for
			Example~\ref{ex:ssfbds-linear}.}
		\label{tab:ssfbds-simulation-colors}
		
		\begin{tabular}{c c c c c c}
			\toprule
			Case
			&
			\(\alpha(t)\)
			&
			\(\beta(t)\)
			&
			Admissible range of \(\lambda\)
			&
			Chosen \(\lambda\)
			&
			Color
			\\
			\midrule
			
			1
			&
			\(\displaystyle 4+\frac{1}{1+t}\)
			&
			\(\displaystyle 1-\frac{0.90}{1+t}\)
			&
			\(\displaystyle 0<\lambda<1.8225\)
			&
			\(1.5\)
			&
			Blue
			\\
			\addlinespace[6pt]
			
			2
			&
			\(\displaystyle 7+\frac{1}{1+t}\)
			&
			\(\displaystyle 1-\frac{0.80}{1+t}\)
			&
			\(\displaystyle 0<\lambda<1.9043\)
			&
			\(1.5\)
			&
			Orange
			\\
			\addlinespace[6pt]
			
			3
			&
			\(\displaystyle 4+\frac{1}{1+t}\)
			&
			\(\displaystyle 2-\frac{1}{1+t}\)
			&
			\(\displaystyle 0<\lambda<1.7010\)
			&
			\(1.5\)
			&
			Yellow
			\\
			\addlinespace[6pt]
			
			4
			&
			\(\displaystyle 7+\frac{1}{1+t}\)
			&
			\(\displaystyle 4-\frac{1}{1+t}\)
			&
			\(\displaystyle 0<\lambda<1.7853\)
			&
			\(1.5\)
			&
			Black
			\\
			\addlinespace[6pt]
			
			5
			&
			\(\displaystyle 4+\frac{1}{1+t}\)
			&
			\(\displaystyle 0.20+0.03\sin t\)
			&
			\(\displaystyle 0<\lambda<1.9161\)
			&
			\(1.5\)
			&
			Purple
			\\
			
			\bottomrule
		\end{tabular}
	\end{table}
	
	\begin{figure}[H]
		\centering
		\includegraphics[width=0.8\textwidth]{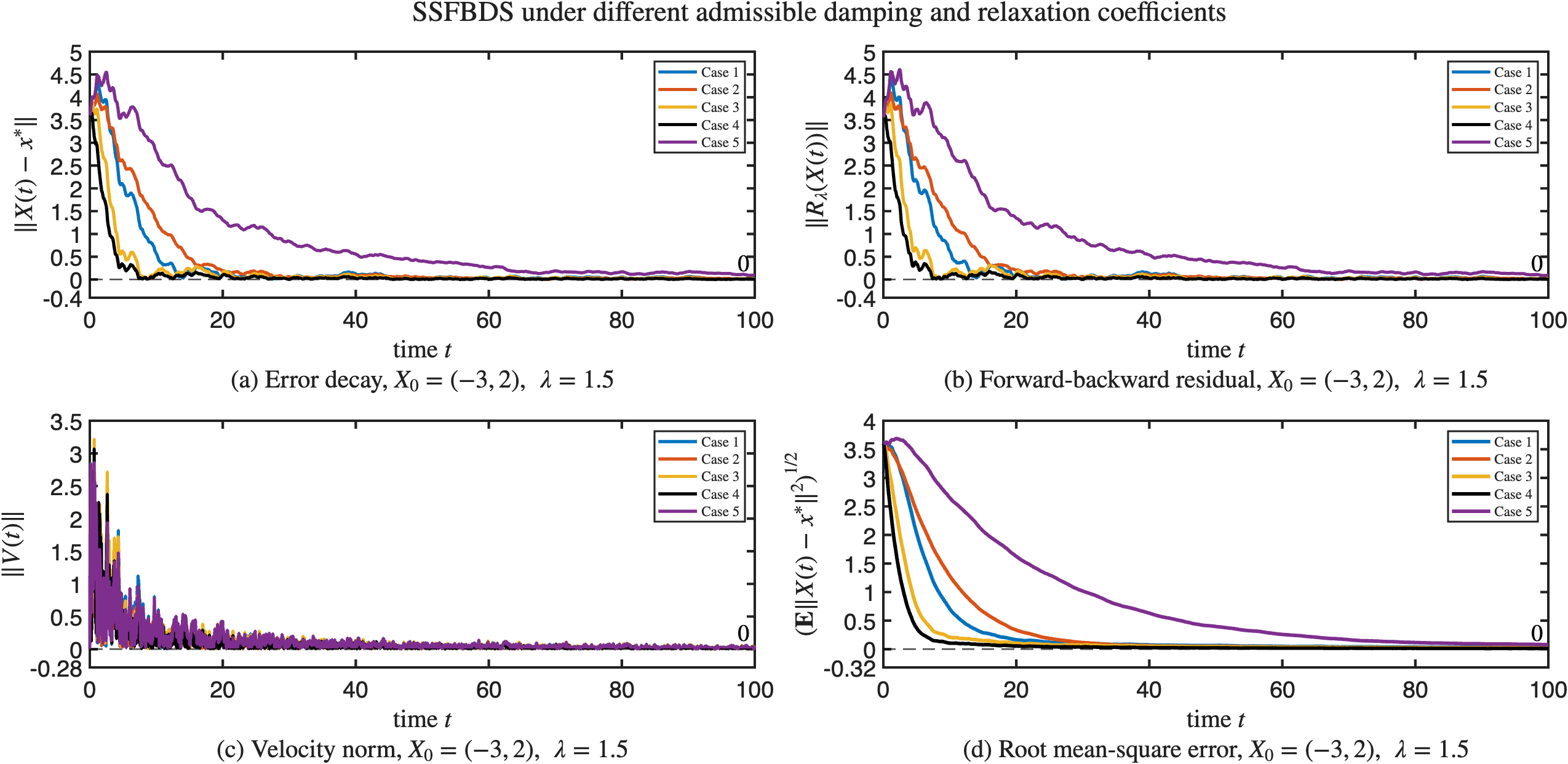}
		\caption{
			Simulation of \eqref{eq:ssfbds} for different damping and relaxation coefficients listed in \cref{tab:ssfbds-simulation-colors} for Example~\ref{ex:ssfbds-linear}, under the time-dependent diffusion coefficient
			\(
			\Phi_1(t,x)=\frac{6}{1+t}I_2.
			\)
		}
		\label{fig:ssfbds-parameter-comparison}
	\end{figure}
	
	\textbf{Illustration of the figures.}
	\Cref{fig:ssfbds-two-init,fig:ssfbds-state-time-noise} illustrate the behavior of system~\eqref{eq:ssfbds} under the diffusion coefficients \(\Phi_1\) and \(\Phi_2\), respectively, for different initial conditions. In both cases, the error \(\|X(t)-x^*\|\) and the forward-backward residual \(\|R_\lambda(X(t))\|\) decay toward zero, indicating  convergence of the trajectories to the equilibrium \(x^*=0\). The velocity norm \(\|V(t)\|\) exhibits more pronounced oscillations due to the direct action of the stochastic perturbation in the velocity equation.	
	Subfigure~(d) of both figures shows \(100\) sample paths of
	\(\|X(t)-x^*\|\), starting from a fixed initial condition, together with the
	empirical root-mean-square error. Their decay toward zero is consistent with the
	almost sure convergence established in Theorem~\ref{thm:strong-conv-ssfbds}
	and the pointwise estimates in expectation established in
	Theorem~\ref{thm:exp-mean-ssfbds}.
	Finally, ~\cref{fig:ssfbds-parameter-comparison} shows the effect of different damping and relaxation coefficients listed in ~\cref{tab:ssfbds-simulation-colors}.  Case~5, corresponding to the oscillatory relaxation coefficient, exhibits relatively slower convergence, whereas the fastest convergence is observed in Case~4 due to the stronger damping and relaxation coefficients.

	\begin{example}\label{ex:ssfbds-negative-negative-3d}
		Let \(A,F:\mathbb R^3\to\mathbb R^3\) be defined by
		\[
		A(x)=Mx,
		\quad
		M=
		\begin{pmatrix}
			-1 & 0 & 0\\
			0 & 4 & 0\\
			0 & 0 & 4
		\end{pmatrix},
		\quad
		F(x)=Nx,
		\quad
		N=
		\begin{pmatrix}
			4 & 0 & 0\\
			0 & -1 & 0\\
			0 & 0 & -1
		\end{pmatrix}.
		\]
		Then \(A\) is maximally \(\gamma_A\)-monotone with \(\gamma_A=-1\), \(F\) is \(\gamma_F\)-monotone with \(\gamma_F=-1\) and Lipschitz continuous, and \(A+F\) is \(3\)-strongly monotone.
		
		Indeed, \(M\) and \(N\) are symmetric matrices. Hence, their monotonicity constants are given by their smallest eigenvalues. Since \(\gamma_A:=\lambda_{\min}(M)=-1,\)  \(\gamma_F:=\lambda_{\min}(N)=-1,\)
		we have \(\gamma_A+\gamma_F=-2<0.\)
		Thus \(A\) and  \(F\) both are weakly monotone. Since \(F\) is linear, it is globally Lipschitz continuous with \(L=\|N\|_2=4.\)
		Furthermore, \(M+N=3I_3.\)
		therefore \(A+F\) is \(3\)-strongly monotone.
	\end{example}
	
	For the numerical simulations, we use the same coefficient functions as in Example~\ref{ex:ssfbds-linear}, namely,
	\[
	\alpha(t)=4+\frac{1}{1+t},
	\quad
	\beta(t)=0.20+0.03\sin t.
	\]
	Consequently, \(\underline{\alpha}=4\) and \(\overline{\beta}=0.23\).
	For Example~\ref{ex:ssfbds-negative-negative-3d}, we have \(\gamma=3\) and \(L=4\). Choose \(a=0.374\), which satisfies \(0<a<\frac{2\gamma}{L^2}=0.375.\)
	Taking \(\eta=\underline{\alpha}/2=2\), Remark~\ref{rem:stepsize-condition-ssfbds} gives the admissible interval for the step-size parameter:
	\[
	0<\lambda<
	\min\left\{
	2a\left(1-\frac{\overline{\beta}}{\underline{\alpha}^2}\right),
	-\frac{1}{\gamma_A}
	\right\}
	=
	0.7372.
	\]
	Thus, we  choose \(\lambda=0.2\) for the simulation. Moreover, we consider the diffusion coefficients
	\[
	\Phi_1(t,x)=\frac{6}{1+t}I_3,
	\quad
	\Phi_2(t,x)=\frac{10}{1+t}
	\operatorname{diag}\!\left(1-e^{-x_1^2},\,1-e^{-x_2^2}, \, 1-e^{-x_3^2}\right),
	\]
	corresponding to time-dependent and state-time-dependent noise, respectively.

	\begin{figure}[H]
		\centering
		\includegraphics[width=0.8\textwidth]{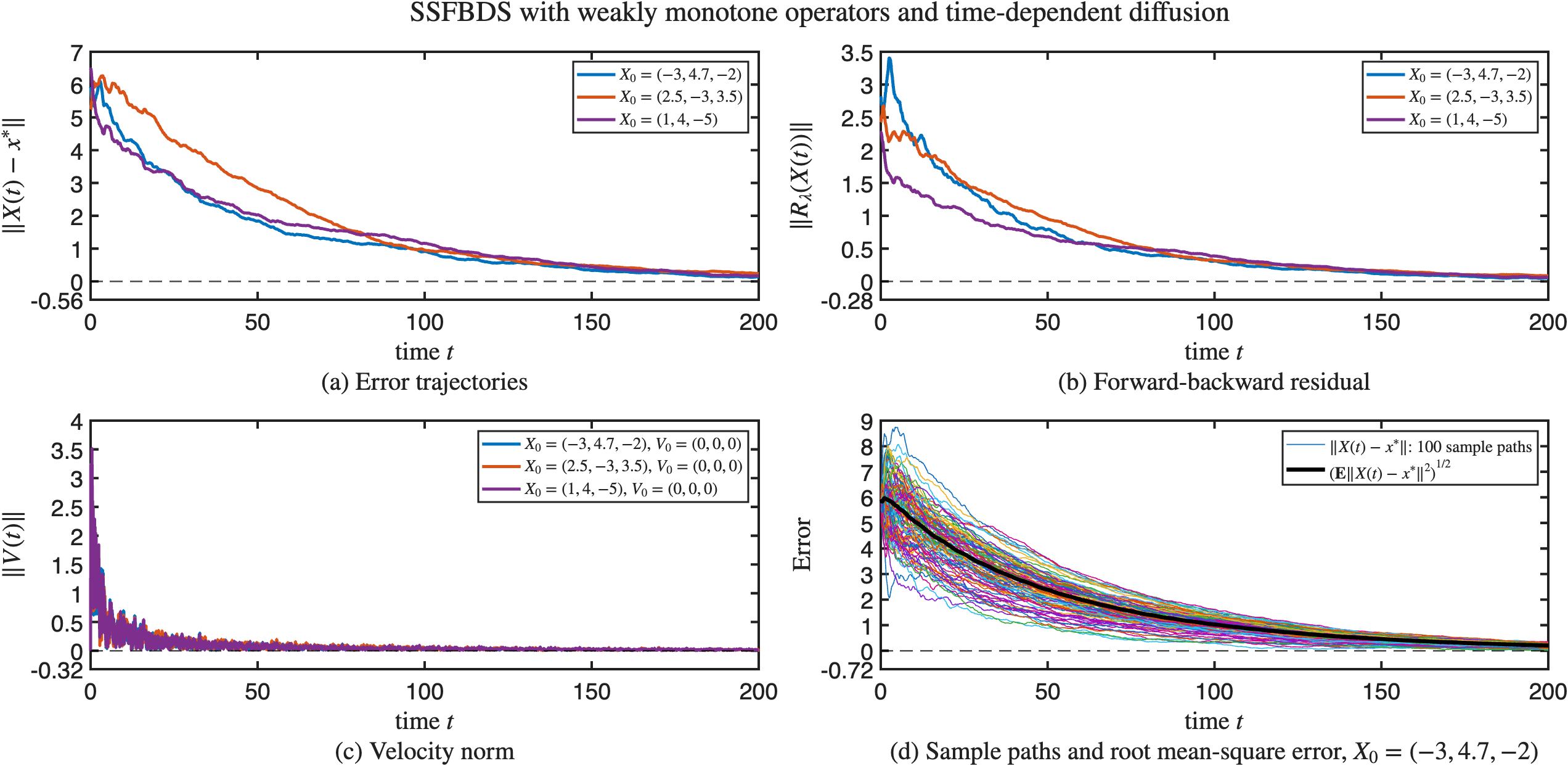}
		\caption{
			Simulation of system~\eqref{eq:ssfbds} for Example~\ref{ex:ssfbds-negative-negative-3d} under the time-dependent diffusion coefficient
			\(\Phi_1(t,x)=\frac{6}{1+t}I_3\) with \(\lambda=0.2\).
		}
		\label{fig:ssfbds-gamma-0-two-init}
	\end{figure}

	\begin{figure}[H]
		\centering
		\includegraphics[width=0.8\textwidth]{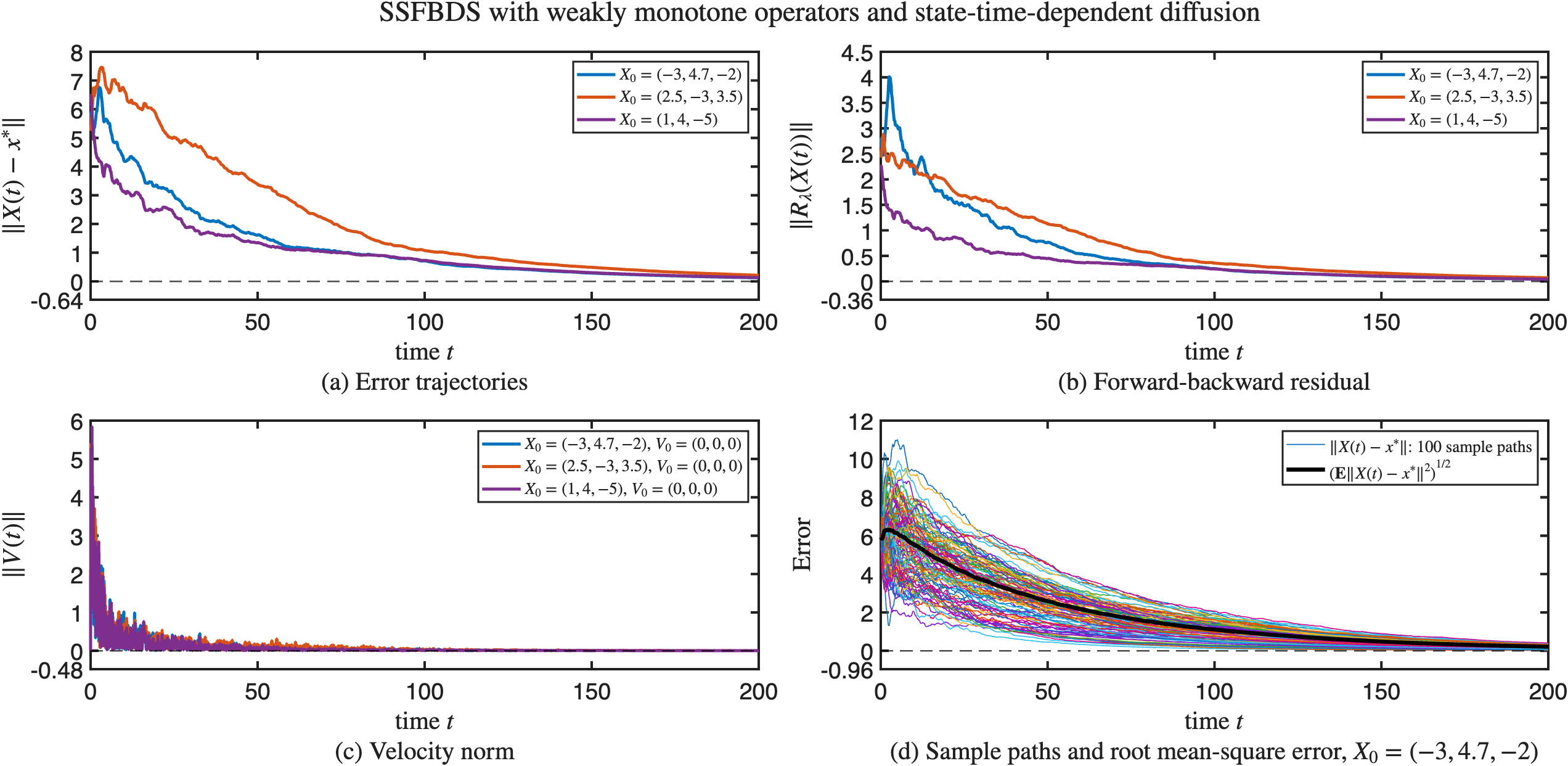}
		\caption{
			Simulation of~\eqref{eq:ssfbds} for Example~\ref{ex:ssfbds-negative-negative-3d} under the state-time-dependent diffusion coefficient
			\(
			\Phi_2(t,x)=\frac{10}{1+t}
			\operatorname{diag}\!\left(1-e^{-x_1^2},\,1-e^{-x_2^2}, \,1-e^{-x_3^2}\right)
			\)
			and \(\lambda=0.2\).
		}
		\label{fig:ssfbds-gamma-0-state-time-noise}
	\end{figure}

	We next examine the effect of different damping and relaxation coefficients on the convergence behavior of \eqref{eq:ssfbds}. The coefficient choices considered in the simulations, together with the corresponding admissible ranges of the step-size parameter \(\lambda\), are listed in \cref{tab:ssfbds_ex2-simulation-colors}.
	
	\begin{table}[H]
		\centering
		\small
		\renewcommand{\arraystretch}{1.2}
		\setlength{\tabcolsep}{5pt}
		\caption{Coefficient choices and the corresponding admissible ranges of
			the step-size parameter \(\lambda\) for
			Example~\ref{ex:ssfbds-negative-negative-3d}.}
		\label{tab:ssfbds_ex2-simulation-colors}
		
		\begin{tabular}{c c c c c c}
			\toprule
			Case
			&
			\(\alpha(t)\)
			&
			\(\beta(t)\)
			&
			Admissible range of \(\lambda\)
			&
			Chosen \(\lambda\)
			&
			Color
			\\
			\midrule
			
			1
			&
			\(\displaystyle 4+\frac{1}{1+t}\)
			&
			\(\displaystyle 1-\frac{0.90}{1+t}\)
			&
			\(\displaystyle 0<\lambda<0.7013\)
			&
			\(0.2\)
			&
			Blue
			\\
			\addlinespace[6pt]
			
			2
			&
			\(\displaystyle 7+\frac{1}{1+t}\)
			&
			\(\displaystyle 1-\frac{0.80}{1+t}\)
			&
			\(\displaystyle 0<\lambda<0.7327\)
			&
			\(0.2\)
			&
			Orange
			\\
			\addlinespace[6pt]
			
			3
			&
			\(\displaystyle 4+\frac{1}{1+t}\)
			&
			\(\displaystyle 2-\frac{1}{1+t}\)
			&
			\(\displaystyle 0<\lambda<0.6545\)
			&
			\(0.2\)
			&
			Yellow
			\\
			\addlinespace[6pt]
			
			4
			&
			\(\displaystyle 7+\frac{1}{1+t}\)
			&
			\(\displaystyle 4-\frac{1}{1+t}\)
			&
			\(\displaystyle 0<\lambda<0.6869\)
			&
			\(0.2\)
			&
			Black
			\\
			\addlinespace[6pt]
			
			5
			&
			\(\displaystyle 4+\frac{1}{1+t}\)
			&
			\(\displaystyle 0.20+0.03\sin t\)
			&
			\(\displaystyle 0<\lambda<0.7372\)
			&
			\(0.2\)
			&
			Purple
			\\
			
			\bottomrule
		\end{tabular}
	\end{table}
	
\begin{figure}[H]
		\centering
		\includegraphics[width=0.8\textwidth]{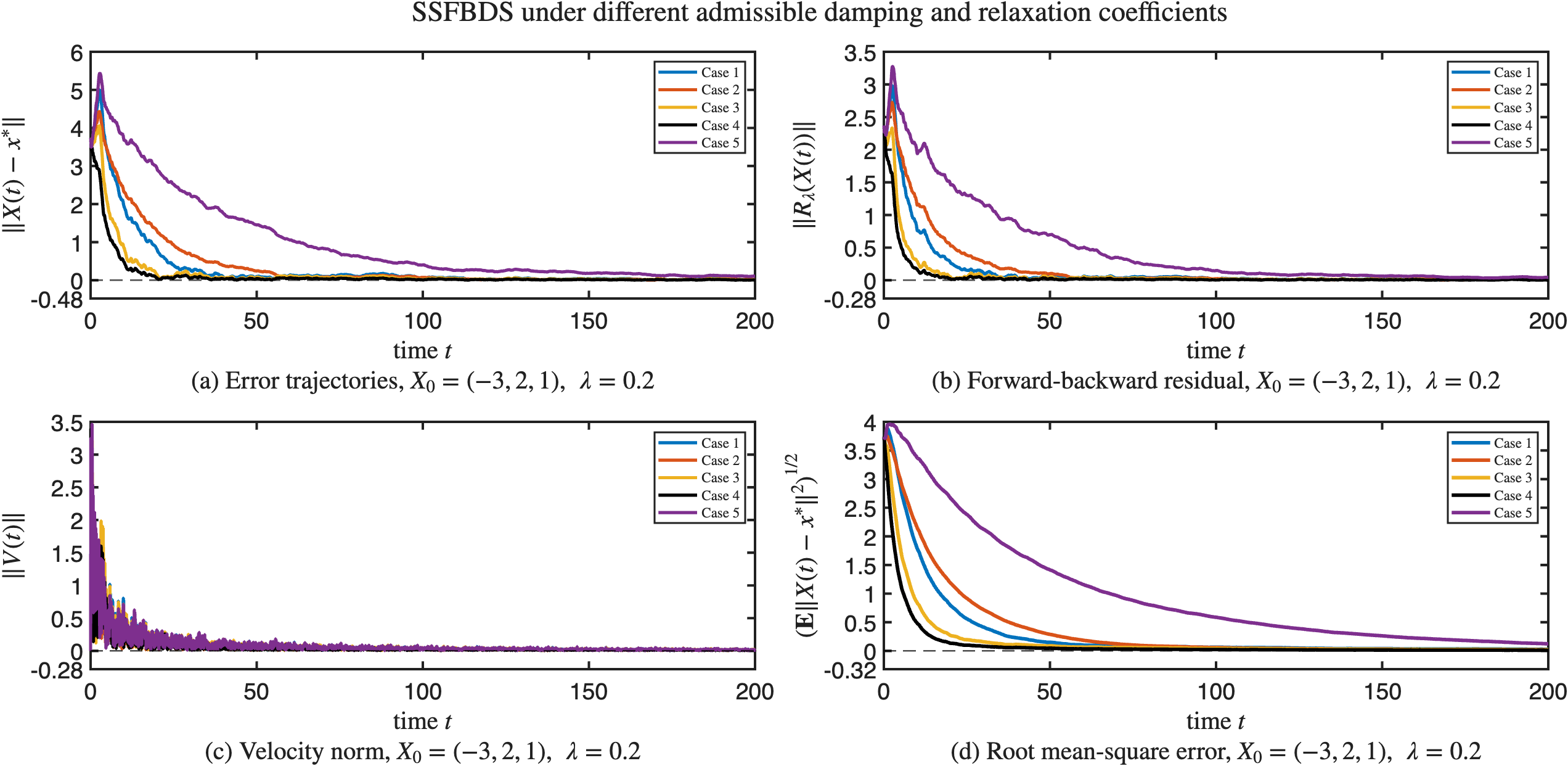}
		\caption{
			Simulation of \eqref{eq:ssfbds} for different damping and relaxation coefficients listed in \cref{tab:ssfbds_ex2-simulation-colors} for Example~\ref{ex:ssfbds-negative-negative-3d}, under the time-dependent diffusion coefficient
			\(
			\Phi_1(t,x)=\frac{6}{1+t}I_3
			\).
		}	
		\label{fig:ssfbds_ex2-parameter-comparison}
	\end{figure}

	\textbf{Illustration of the figures.}
	~\cref{fig:ssfbds-gamma-0-two-init,fig:ssfbds-gamma-0-state-time-noise} illustrate the behavior of system~\eqref{eq:ssfbds} for Example~\ref{ex:ssfbds-negative-negative-3d} under the diffusion coefficients \(\Phi_1\) and \(\Phi_2\), respectively. In both cases, the error \(\|X(t)-x^*\|\), the forward-backward residual \(\|R_\lambda(X(t))\|\), and the velocity norm \(\|V(t)\|\) decay to zero, showing  convergence toward the equilibrium \(x^*=0\). The sample paths and root mean-square error in subfigure~(d) of both figures corroborate the almost sure convergence established in Theorem~\ref{thm:strong-conv-ssfbds} and the pointwise  convergence in expectation proved in Theorem~\ref{thm:exp-mean-ssfbds}. Moreover, it can be observed from \cref{fig:ssfbds_ex2-parameter-comparison} that the damping and relaxation coefficients listed in \cref{tab:ssfbds_ex2-simulation-colors} influence the convergence rate. Case~5, associated with an oscillatory relaxation coefficient, exhibits comparatively slower convergence, whereas Case~4 converges most rapidly due to its larger damping and relaxation coefficients.

	\begin{example}\label{ex:sspds-nonlinear}
		Let \(\mathbb{H}=\ell^2\), endowed with its usual inner product and norm, and let \(K=\{x\in\mathbb{H}:\|x\|\le\delta\},\)
		where \(\delta>0\). Define \(q:[0,+\infty)\to[0,2\delta)\) by
		\[
		q(r)=
		\begin{cases}
			r, & 0\le r\le\delta,\\[1mm]
			2\delta-\dfrac{\delta^2}{r}, & r>\delta,
		\end{cases}
		\]
		and define \(F:\mathbb{H}\to\mathbb{H}\) by
		\[
		F(x)=\bigl(\xi-\rho q(\|x\|)\bigr)x,
		\]
		where \(\xi,\rho,\delta>0\) satisfy \(	\xi>\rho\delta>\frac{\xi}{2}>0.\)
		Then \(F\) is globally Lipschitz continuous on \(\mathbb{H}\) and
		\(\mu\)-strongly pseudomonotone on \(K\), but it is not monotone.
		
		Since \(q(r)=r\) for \(0\le r\le\delta\), we have
		\[
		F(x)=\bigl(\xi-\rho\|x\|\bigr)x,
		\quad x\in K.
		\]
		Let \(x,y\in K\) and suppose that \(\langle F(x),y-x\rangle\ge0.\)
		Since \(\xi-\rho\|x\|>0\), it follows that \(\langle x,y-x\rangle\ge0.\)
		Consequently,
		\[
		\langle y,y-x\rangle
		=
		\langle x,y-x\rangle+\|y-x\|^2
		\ge
		\|y-x\|^2.
		\]
		Using \(\xi-\rho\|y\|\ge\xi-\rho\delta\), we obtain
		\[
		\begin{aligned}
			\langle F(y),y-x\rangle
			&=
			(\xi-\rho\|y\|)\langle y,y-x\rangle\\
			&\ge
			(\xi-\rho\delta)\|y-x\|^2.
		\end{aligned}
		\]
		Thus, \(F\) is \(\mu\)-strongly pseudomonotone on \(K\), where \(\mu=\xi-\rho\delta>0.\)

		We next verify the global Lipschitz continuity. Define
		\[
		G(x)=q(\|x\|)x.
		\]
		The function \(q\) is continuously differentiable and satisfies \(0\le q(r)<2\delta,
		\,\,\, \text{and } \,\,\, 
		r|q'(r)|\le\delta, \,\,\, \text{for} \,\, r\ge0.\)
		For \(x\ne0\), the Fr\'echet derivative of \(G\) is
		\[
		DG(x)h
		=
		q(\|x\|)h
		+
		q'(\|x\|)
		\frac{\langle x,h\rangle}{\|x\|}x.
		\]
		Moreover, \(DG(0)=0\), since
		\[
		\frac{\|G(h)-G(0)\|}{\|h\|}
		=
		q(\|h\|)
		\longrightarrow 0
		\quad\text{as }h\to0.
		\]
		Therefore,
		\[
		\|DG(x)h\|
		\le
		\bigl(q(\|x\|)+\|x\||q'(\|x\|)|\bigr)\|h\|
		\le
		3\delta\|h\|.
		\]
		Hence, by the mean-value inequality, \(G\) is globally
		\(3\delta\)-Lipschitz continuous.
		Since
		\[
		F(x)=\xi x-\rho G(x),
		\]
		it follows that
		\[
		\|F(x)-F(y)\|
		\le
		(\xi+3\rho\delta)\|x-y\|,
		\quad x,y\in\mathbb{H}.
		\]
		Thus, \(F\) is globally Lipschitz continuous with constant \(	L=\xi+3\rho\delta.\)
		
		To show that \(F\) is not monotone, take
		\[
		x=\left(\frac{\xi}{2\rho},0,0,\ldots\right),
		\quad
		y=(\delta,0,0,\ldots).
		\]
		Since \(\rho\delta>\xi/2\),
		both \(x\) and \(y\) belong to \(K\). Moreover, \(F\) agrees with
		\((\xi-\rho\|\cdot\|)(\cdot)\) on \(K\), and hence
		\[ 
		\langle F(x)-F(y),x-y\rangle
		=
		\rho\left(\frac{\xi}{2\rho}-\delta\right)^3<0.
		\]
		Therefore, \(F\) is not monotone.
		
		Finally, since \(F(0)=0\), it follows that \(x^*=0\) solves
		\(\operatorname{VI}(F,K)\). The uniqueness of the solution follows from
		the strong pseudomonotonicity of \(F\).
	\end{example}

	For the numerical simulation, we take
	\(\mathbb{H}=\mathbb R^3\),
	\(K=\{x\in\mathbb R^3:\|x\|\le5\}\),
	\(\xi=0.25\), and \(\rho=0.026\). Then
	\[
	\mu=\xi-5\rho=0.12,
	\quad
	L=\xi+15\rho=0.64.
	\]
	We use the coefficient functions from
	Example~\ref{ex:ssfbds-linear}, for which
	\(\underline{\alpha}=4\) and \(\overline{\beta}=0.23\).
	Using Remark~\ref{rem:stepsize-condition-sspds} with
	\(\eta=\underline{\alpha}/2=2\), we obtain
	\[
	0<\lambda<
	\frac{4\mu}{L^2}
	\left(
	1-\frac{\overline{\beta}}{\underline{\alpha}^2}
	\right)
	\approx1.1550.
	\]
	Thus, we choose \(\lambda=1\).

	We consider the diffusion coefficients
	\[
	\Phi_1(t,x)=\frac{6}{1+t}I_3,
	\quad
	\Phi_2(t,x)=\frac{6}{1+t}
	\operatorname{diag}\!\left(1-e^{-x_1^2},\,1-e^{-x_2^2},\,1-e^{-x_3^2}\right),
	\]
	corresponding to time-dependent and state-time-dependent noise, respectively.

	\begin{figure}[H]
		\centering
		\includegraphics[width=0.8\textwidth]{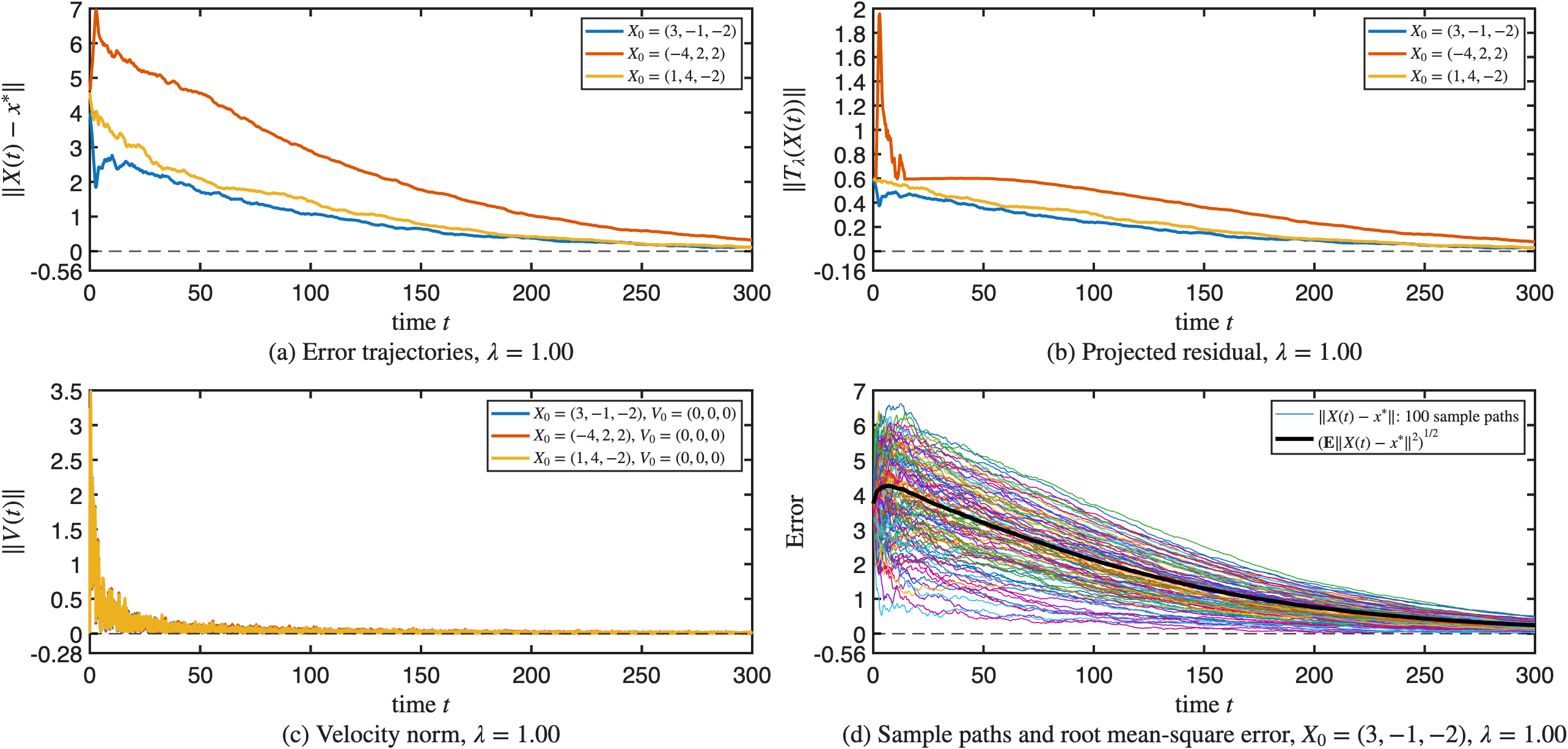}
		\caption{
			Simulation of system~\eqref{eq:sspds} for Example~\ref{ex:sspds-nonlinear} under the time-dependent diffusion coefficient
			\(\Phi_1(t,x)=\frac{6}{1+t}I_3\) with \(\lambda=1\).
		}
		\label{fig:sspds-two-init}
	\end{figure}
	
	\begin{figure}[H]
		\centering
		\includegraphics[width=0.8\textwidth]{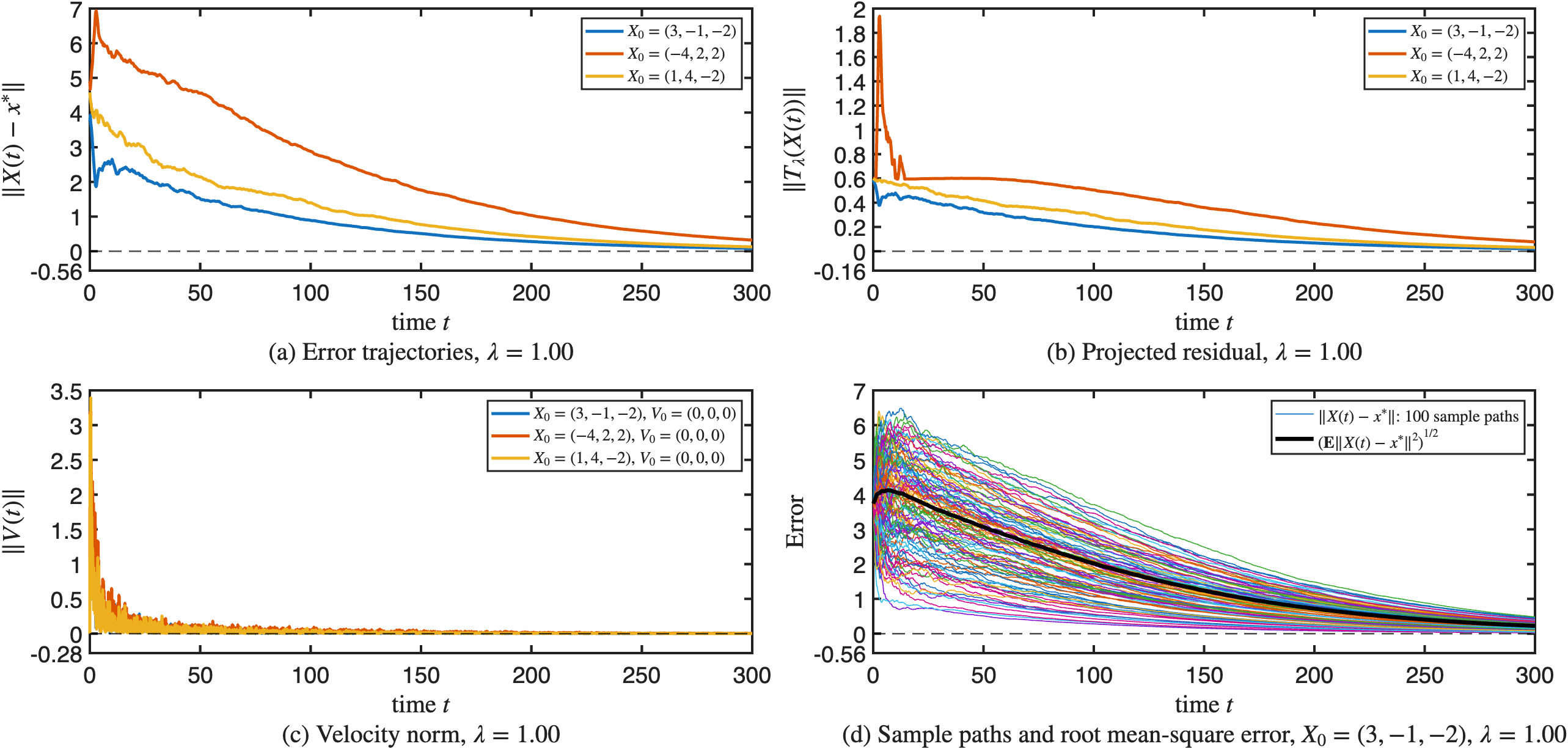}
		\caption{
			Simulation of~\eqref{eq:sspds} for Example~\ref{ex:sspds-nonlinear} under the state-time-dependent diffusion coefficient
			\(
			\Phi_2(t,x)=\frac{6}{1+t}
			\operatorname{diag}\!\left(1-e^{-x_1^2},\,1-e^{-x_2^2},\,1-e^{-x_3^2}\right)
			\)
			and \(\lambda=1\).
		}
		\label{fig:sspds-state-time-noise}
	\end{figure}

	To further investigate the influence of the damping and relaxation coefficients on the convergence behavior of the stochastic projected dynamical system \eqref{eq:sspds}, we consider several admissible choices of \(\alpha(\cdot)\) and \(\beta(\cdot)\). The corresponding admissible ranges of the step-size parameter \(\lambda\), together with the values used in the simulations, are reported in \cref{tab:sspds-radial-parameter-comparison}.
	
\begin{figure}[H]
		\centering
		\includegraphics[width=0.8\textwidth]{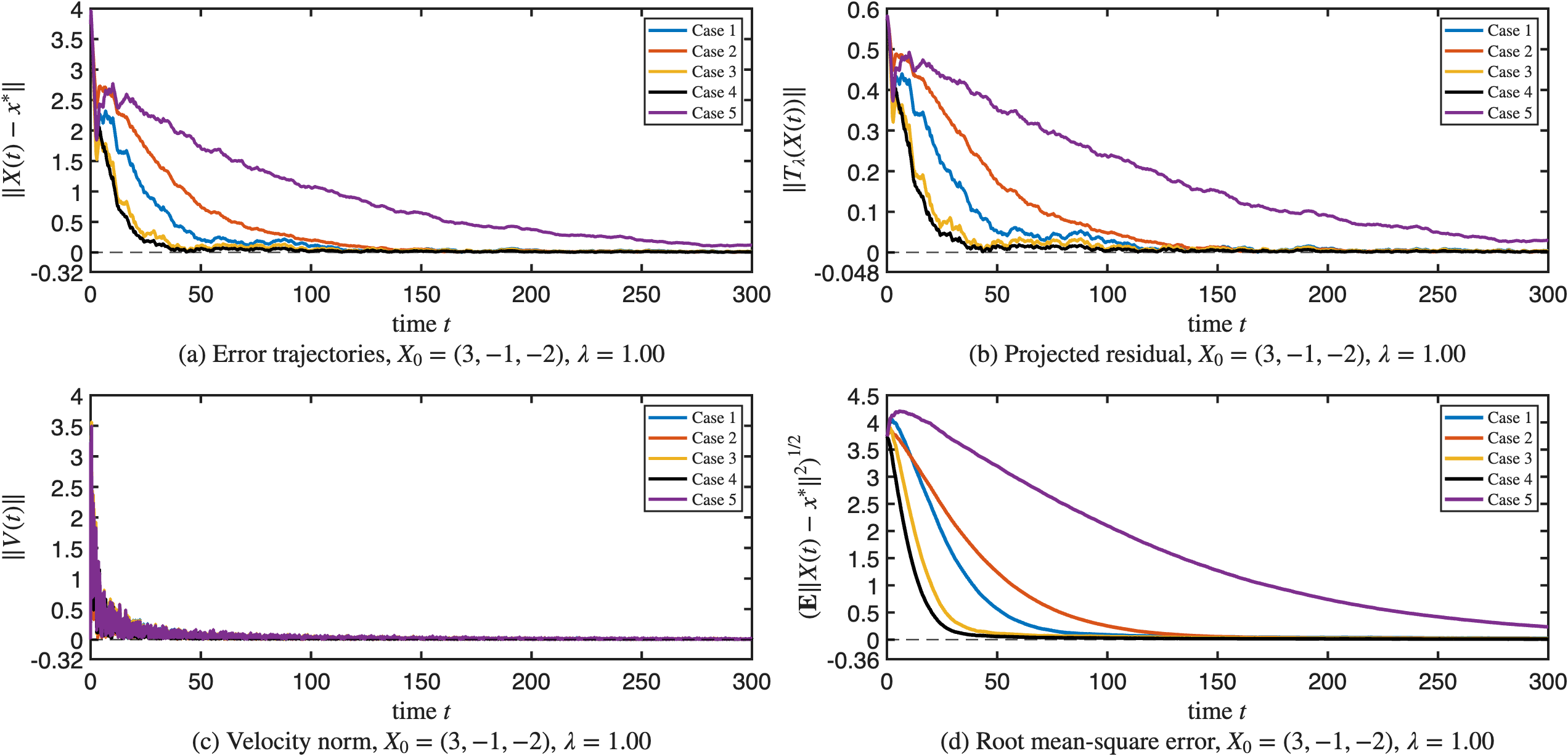}
		\caption{
			Simulation of \eqref{eq:sspds} for different damping and relaxation coefficients listed in \cref{tab:sspds-radial-parameter-comparison} for Example~\ref{ex:sspds-nonlinear}, under the time-dependent diffusion coefficient
			\(
			\Phi_1(t,x)=\frac{6}{1+t}I_3
			\).
		}
		\label{fig:sspds-parameter-comparison}
	\end{figure}

	\textbf{Illustration of the figures.}
	The trajectories shown in ~\cref{fig:sspds-two-init,fig:sspds-state-time-noise}, corresponding to the diffusion coefficients \(\Phi_1\) and \(\Phi_2\), demonstrate the asymptotic convergence of system~\eqref{eq:sspds}. In both cases, the error \(\|X(t)-x^*\|\), the projection residual \(\|T_\lambda(X(t))\|\), and the velocity norm \(\|V(t)\|\) decay to zero, indicating  convergence toward the solution \(x^*=0\). The sample paths and root mean-square error in subfigure~(d) of both figures provide numerical evidence supporting the almost sure convergence established in Theorem~\ref{thm:strong-conv-sspds} and the mean-square decay proved in Theorem~\ref{thm:exp-mean-sspds}. Moreover, \cref{fig:sspds-parameter-comparison} illustrates how the damping and relaxation coefficients listed in \cref{tab:sspds-radial-parameter-comparison} affect the convergence rate. Case~5 exhibits slower convergence due to lowest damping and relaxation coefficient, whereas Case~4 converges most rapidly due to its larger damping and relaxation coefficients.

	\begin{table}[H]
		\centering
		\small
		\renewcommand{\arraystretch}{1.2}
		\setlength{\tabcolsep}{5pt}
		\caption{Coefficient choices and the corresponding admissible ranges of
			the step-size parameter \(\lambda\) for
			Example~\ref{ex:sspds-nonlinear}.}
		\label{tab:sspds-radial-parameter-comparison}
		
		\begin{tabular}{c c c c c c}
			\toprule
			Case
			&
			\(\alpha(t)\)
			&
			\(\beta(t)\)
			&
			Admissible range of \(\lambda\)
			&
			Chosen \(\lambda\)
			&
			Color
			\\
			\midrule
			
			1
			&
			\(\displaystyle 4+\frac{1}{1+t}\)
			&
			\(\displaystyle 1-\frac{0.90}{1+t}\)
			&
			\(\displaystyle 0<\lambda<1.0986\)
			&
			\(1\)
			&
			Blue
			\\
			\addlinespace[6pt]
			
			2
			&
			\(\displaystyle 7+\frac{1}{1+t}\)
			&
			\(\displaystyle 1-\frac{0.80}{1+t}\)
			&
			\(\displaystyle 0<\lambda<1.1470\)
			&
			\(1\)
			&
			Orange
			\\
			\addlinespace[6pt]
			
			3
			&
			\(\displaystyle 4+\frac{1}{1+t}\)
			&
			\(\displaystyle 2-\frac{1}{1+t}\)
			&
			\(\displaystyle 0<\lambda<1.0254\)
			&
			\(1\)
			&
			Yellow
			\\
			\addlinespace[6pt]
			
			4
			&
			\(\displaystyle 7+\frac{1}{1+t}\)
			&
			\(\displaystyle 4-\frac{1}{1+t}\)
			&
			\(\displaystyle 0<\lambda<1.0753\)
			&
			\(1\)
			&
			Black
			\\
			\addlinespace[6pt]
			
			5
			&
			\(\displaystyle 4+\frac{1}{1+t}\)
			&
			\(\displaystyle 0.20+0.03\sin t\)
			&
			\(\displaystyle 0<\lambda<1.1550\)
			&
			\(1\)
			&
			Purple
			\\
			
			\bottomrule
		\end{tabular}
	\end{table}

	\section{Applications}\label{sec:applications}
	We now illustrate the applicability of the proposed framework to two important classes of optimization problems. The first application concerns composite optimization problems, which lead to stochastic inertial proximal-gradient dynamics, while the second concerns constrained optimization problems and gives rise to stochastic inertial projected-gradient dynamics.

	\subsection{Application to Composite Optimization Problems}
	Let \(\mathbb{H}\) be a real Hilbert space and consider
	\begin{equation}\label{eq:composite-problem} \tag{COM-OP}
		\min_{x\in\mathbb{H}}\; \mathcal J(x):=f(x)+g(x),
	\end{equation}
	where \(f:\mathbb{H}\to\mathbb R\) is continuously Fréchet differentiable and
	\(g:\mathbb{H}\to(-\infty,+\infty]\) is proper and lower semicontinuous.
	
	\begin{definition}
		Let \(\rho\in\mathbb R\). A function
		\(h:\mathbb{H}\to(-\infty,+\infty]\) is said to be \(\rho\)-convex if
		\[
		x\mapsto h(x)-\frac{\rho}{2}\|x\|^2
		\]
		is convex. In particular, \(h\) is convex when \(\rho=0\), strongly convex
		when \(\rho>0\), and weakly convex when \(\rho<0\).
	\end{definition}
	
	For a proper lower semicontinuous function \(h:\mathbb{H}\to(-\infty,+\infty]\),
	we use the Fréchet subdifferential
	\[
	\widehat{\partial} h(x)
	:=
	\left\{
	u\in\mathbb{H}:
	\liminf_{z\to x}
	\frac{h(z)-h(x)-\langle u,z-x\rangle}{\|z-x\|}
	\ge 0
	\right\}.
	\]
	When \(h\) is convex, this coincides with the classical convex subdifferential.
	
	\begin{lemma} \rm{\cite{dao2019}} \label{lem:subdiff-beta-convex}
		Let \(g:\mathbb{H}\to(-\infty,+\infty]\) be proper, lower semicontinuous,
		and \(\gamma_g\)-convex. Then \(\widehat{\partial}g\) is maximally
		\(\gamma_g\)-monotone. Moreover, if \(\lambda>0\) satisfies \(1+\lambda\gamma_g>0,\)
		then \(\operatorname{prox}_{\lambda g}(x)
		:=
		\operatorname*{argmin}_{z\in\mathbb{H}}
		\left\{
		g(z)+\frac{1}{2\lambda}\|z-x\|^2
		\right\}\)
		is single-valued and \(	\operatorname{prox}_{\lambda g}
		=
		J_{\lambda\widehat{\partial}g}.\)
	\end{lemma}
	
	For the composite optimization problem \eqref{eq:composite-problem}, we impose the following assumptions to analyze the convergence of the associated dynamical system.
	
	\begin{assumption}\label{ass:composite}
		The following conditions hold:
		\begin{enumerate}[label=\textup{(\roman*)}]
			\item \(f:\mathbb{H}\to\mathbb R\) is continuously Fréchet differentiable,
			\(\gamma_f\)-convex, and \(\nabla f\) is \(L\)-Lipschitz continuous.
			
			\item \(g:\mathbb{H}\to(-\infty,+\infty]\) is proper, lower semicontinuous,
			and \(\gamma_g\)-convex.
			
			\item The composite objective \(\mathcal J:=f+g\) is
			\(\gamma\)-strongly convex for some \(\gamma>0\).
		\end{enumerate}
	\end{assumption}
	
	The following result shows that problem \eqref{eq:composite-problem} can be embedded into the monotone inclusion framework considered in \cref{sec:ssfbds}.

	\begin{lemma}\label{lem:composite-operator}
		Assume that Assumption~\eqref{ass:composite} holds, and define \(	A:=\widehat{\partial}g,
		\, \, 
		F:=\nabla f.\)
		Then \(A\) is maximally \(\gamma_g\)-monotone, \(F\) is \(\gamma_f\)-monotone and
		\(L\)-Lipschitz continuous, while \(A+F\) is \(\gamma\)-strongly monotone.
		Moreover,
		\[
		\operatorname{zer}(\nabla f+\widehat{\partial}g)
		=
		\operatorname{argmin}\mathcal J
		=
		\{x^*\}
		\]
		for a unique \(x^*\in\mathbb{H}\).
	\end{lemma}
	
	\vspace{-0.6cm}
	\paragraph{}
	\noindent
	\textbf{Proof}
	By Lemma~\ref{lem:subdiff-beta-convex}, \(A=\widehat{\partial}g\) is
	maximally \(\gamma_g\)-monotone. Since \(f\) is \(\gamma_f\)-convex and
	continuously Fréchet differentiable, \(F=\nabla f\) is \(\gamma_f\)-monotone,
	and by assumption, \(F\) is \(L\)-Lipschitz continuous.
	
	Since \(\mathcal J=f+g\) is \(\gamma\)-strongly convex,
	\(\widehat{\partial}\mathcal J\) is \(\gamma\)-strongly monotone. Moreover,
	by the Fréchet subdifferential sum rule
	\cite[Proposition 1.107(i)]{bookmordukhovich2006},
	\[
	\widehat{\partial}\mathcal J
	=
	\widehat{\partial}(f+g)
	=
	\nabla f+\widehat{\partial}g.
	\]
	Hence \(A+F\) is \(\gamma\)-strongly monotone.
	
	Finally, by Fermat's rule,
	\[
	x^*\in\operatorname{argmin}\mathcal J
	\iff
	0\in\widehat{\partial}\mathcal J(x^*)
	\iff
	0\in\nabla f(x^*)+\widehat{\partial}g(x^*).
	\]
	Since \(\mathcal J\) is strongly convex, the minimizer is unique, which gives \(\operatorname{zer}(\nabla f+\widehat{\partial}g)
	=
	\operatorname{argmin}\mathcal J
	=
	\{x^*\}.\)
	\hfill \(\square\)
	\paragraph{}
	We now derive the stochastic dynamical system associated with the composite optimization problem. For \(\lambda>0\) satisfying \(1+\lambda\gamma_g>0\), Lemma~\ref{lem:subdiff-beta-convex} yields
	\(J_{\lambda A}
	=
	J_{\lambda\widehat{\partial}g}
	=
	\operatorname{prox}_{\lambda g}.\)
	Therefore, the forward-backward residual takes the form
	\[
	R_\lambda(x)
	=
	x-\operatorname{prox}_{\lambda g}
	\bigl(x-\lambda\nabla f(x)\bigr).
	\]
	Substituting this expression into \eqref{eq:ssfbds}, we obtain the stochastic inertial proximal-gradient dynamical system
	\begin{equation}\label{eq:sspgds}\tag{SIPGDS}
		\left\{
		\begin{aligned}
			dX(t)
			&=
			V(t)\,dt,
			\\
			dV(t)
			&=
			-\alpha(t)V(t)\,dt
			-\beta(t)
			\Big[
			X(t)-\operatorname{prox}_{\lambda g}
			\bigl(X(t)-\lambda\nabla f(X(t))\bigr)
			\Big]dt
			+\Phi(t,X(t))\,dW(t),
			\quad t\ge t_0,
			\\
			X(t_0)&=X_0,
			\quad
			V(t_0)=V_0.
		\end{aligned}
		\right.
	\end{equation}
	
	Since \eqref{eq:sspgds} is a particular instance of the stochastic inertial system \eqref{eq:ssfbds}, all the well-posedness and convergence results established in \cref{sec:ssfbds} remain applicable. The following theorem summarizes the resulting properties of the stochastic inertial proximal-gradient dynamics.

	\begin{theorem}(Convergence of the stochastic inertial proximal-gradient system)
		\label{thm:composite-convergence}
		Assume that Assumptions~\ref{ass:composite} and~\ref{ass:H2} hold, and let
		\((X_0,V_0)\in L^2(\Omega;\mathbb{H}\times\mathbb{H})\) be
		\(\mathcal F_{t_0}\)-measurable. Suppose that \(1+\lambda\gamma_g>0.\) Assume that \(\alpha\in C^1([t_0,+\infty))\) is nonincreasing,
		\(\beta:[t_0,+\infty)\to[0,+\infty)\) is measurable, and
		\[
		0<\underline{\alpha}
		\leq\alpha(t)
		\leq\overline{\alpha},
		\quad
		0\leq\beta(t)\leq\overline{\beta},
		\quad t\geq t_0.
		\]
		Suppose further that there exist \(a>0\) and
		\(\eta\in(0,\underline{\alpha})\) such that
		\[
		a<\frac{2\gamma}{L^2},
		\quad
		0<\lambda<2a,
		\quad\text{and}\quad
		\overline{\beta}
		<
		4\eta(\underline{\alpha}-\eta)
		\left(1-\frac{\lambda}{2a}\right).
		\]
		Then the stochastic inertial proximal-gradient system
		\eqref{eq:sspgds} admits a unique global strong solution
		\((X,V)\in S^{\,2}_{\mathbb{H}\times\mathbb{H}}[t_0]\).
		Moreover, the composite problem~\eqref{eq:composite-problem} admits a
		unique minimizer \(x^*\in\mathbb{H}\), characterized by
		\(0\in\nabla f(x^*)+\widehat{\partial}g(x^*)\).
		The following conclusions hold:
		
		\begin{enumerate}[label=\textup{(\roman*)}]
			
			\item If
			\[
			\Phi_\infty(t)
			:=
			\sup_{x\in\mathbb{H}}
			\|\Phi(t,x)\|_{\mathcal L_2(\mathbb{U}_Q,\mathbb{H})}
			\in L^2([t_0,+\infty)),
			\]
			then all the energy estimates and uniform moment bounds of
			Proposition~\ref{prop:energy-ssfbds}, as well as all the almost-sure
			boundedness and asymptotic conclusions of
			Theorem~\ref{thm:asymptotic-ssfbds}, hold for
			\eqref{eq:sspgds}.
			
			\item If, in addition to the assumptions in \textup{(i)}, there exists
			\(\underline{\beta}>0\) such that
			\(\beta(t)\geq\underline{\beta}\) for all \(t\geq t_0\), then
			\[
			\lim_{t\to+\infty}\|V(t)\|=0,
			\quad
			\lim_{t\to+\infty}
			\left\|
			X(t)-\operatorname{prox}_{\lambda g}
			\bigl(X(t)-\lambda\nabla f(X(t))\bigr)
			\right\|=0
			\]
			almost surely. Moreover, \(X(t)\to x^*\) strongly in \(\mathbb{H}\)
			almost surely as \(t\to+\infty\).
			
			\item Suppose that
			\(0<\underline{\beta}\leq\beta(t)\leq\overline{\beta}\) for all
			\(t\geq t_0\). If there exists \(\mathfrak C>0\) such that
			\[
			\|\Phi(t,x)\|_{\mathcal L_2(\mathbb{U}_Q,\mathbb{H})}
			\leq\mathfrak C,
			\quad t\geq t_0,\quad x\in\mathbb{H},
			\]
			then the ergodic residual estimate in
			Theorem~\ref{thm:ergodic-ssfbds}\textup{(i)} and the pointwise estimates in expectation established in
			Theorem~\ref{thm:exp-mean-ssfbds}\textup{(i)} also hold for
			\eqref{eq:sspgds}.
			
			\item Suppose that
			\(0<\underline{\beta}\leq\beta(t)\leq\overline{\beta}\) for all
			\(t\geq t_0\), and that
			\(\Phi_\infty\in L^2([t_0,+\infty))\). Then
			\[
			\mathbb E\!\left[
			\frac{1}{t-t_0}
			\int_{t_0}^{t}
			\left\|
			X(s)-\operatorname{prox}_{\lambda g}
			\bigl(X(s)-\lambda\nabla f(X(s))\bigr)
			\right\|^2\,ds
			\right]
			=
			\mathcal O\!\left(\frac{1}{t}\right) 
			\quad\text{as } t\to+\infty.
			\]

			\item Under the assumptions of \textup{(iii)}, if, in addition,
			\(\Phi_\infty\) is nonincreasing and vanishes at infinity, then the refined
			pointwise convergence rates established in
			Theorem~\ref{thm:exp-mean-ssfbds}\textup{(ii)} also hold for
			\eqref{eq:sspgds}.
			
		\end{enumerate}
	\end{theorem}
	
	\vspace{-0.6cm}
	\paragraph{}
	\noindent
	\textbf{Proof}
	By Lemma~\ref{lem:composite-operator}, the operators \(A:=\widehat{\partial}g
	\quad\text{and}\quad
	F:=\nabla f\)
	satisfy Assumption~\ref{ass:H1} with
	\(\gamma_A=\gamma_g\) and \(\gamma_F=\gamma_f\). Moreover,
	\(A+F\) is \(\gamma\)-strongly monotone. Since
	\(1+\lambda\gamma_g>0\), Lemma~\ref{lem:subdiff-beta-convex} gives
	\(	J_{\lambda A}=\operatorname{prox}_{\lambda g}.\)
	Consequently,
	\[
	R_\lambda(x)
	=
	x-\operatorname{prox}_{\lambda g}
	\bigl(x-\lambda\nabla f(x)\bigr),
	\]
	and \eqref{eq:sspgds} is precisely the specialization of
	\eqref{eq:ssfbds} to the composite optimization problem.
	
	The existence and uniqueness assertion therefore follows from the
	well-posedness result for \eqref{eq:ssfbds}. Statements
	\textup{(i)}--\textup{(v)} follow, under their respective additional
	assumptions, from Proposition~\ref{prop:energy-ssfbds} and
	Theorems~\ref{thm:asymptotic-ssfbds},
	\ref{thm:strong-conv-ssfbds},
	\ref{thm:ergodic-ssfbds}, and
	\ref{thm:exp-mean-ssfbds}.
	\hfill \(\square\)

	\begin{remark}\rm{}
		Assumption~\ref{ass:composite} allows both \(f\) and \(g\) to be weakly convex, provided that \(f+g\) is strongly convex. In contrast, the frameworks in \cite{dao2019,guo2018,guo2017} require a condition of the form \(\gamma_f+\gamma_g>0\) in addition to \textup{(i)} and \textup{(ii)} of Assumption~\ref{ass:composite}. Thus, Theorem~\ref{thm:composite-convergence} ensures convergence of the trajectories of \eqref{eq:sipgds} to the unique solution of \eqref{eq:composite-problem} in this broader setting, including the case where one function is weakly convex and the other is strongly convex.
	\end{remark}
	
	\subsection{Application to constrained optimization problems}        
	We next consider the constrained optimization problem
	\begin{equation}\label{eq:constr-opt-sspds}\tag{CON-OP}
		\min_{x\in K}\; h(x),
	\end{equation}
	where \(K\subset\mathbb{H}\) is nonempty, closed, and convex, and
	\(h:\mathbb{H}\to\mathbb R\) is continuously Fréchet differentiable.

	The following assumptions will be used throughout the analysis of the constrained optimization problem and its associated dynamical system.

	\begin{assumption}\label{ass:constr-opt-sspds}
		The following conditions hold:
		\begin{enumerate}[label=\textup{(\roman*)}]
			\item \(K\subset\mathbb{H}\) is nonempty, closed, and convex.
			\item \(h:\mathbb{H}\to\mathbb R\) is continuously Fréchet differentiable and
			\(\nabla h\) is \(L\)-Lipschitz continuous on \(\mathbb{H}\).
			\item \(h\) is \(\mu\)-strongly pseudoconvex on \(K\).
		\end{enumerate}
	\end{assumption}
	
	Recall that a differentiable function $h$ is said to be $\mu$-strongly pseudoconvex if
	there exists $\mu>0$ such that
	\[
	\langle \nabla h(x),\, y - x \rangle \ge 0
	\;\Rightarrow\;
	\langle \nabla h(y),\, y - x \rangle \ge \mu \|y - x\|^2,
	\qquad \forall\, x,y \in K.
	\]
	We refer to \cite{karamaradian1990} for background on generalized convexity.
	Since \(h\) is $\mu$-strongly pseudoconvex and Fr\'echet differentiable, \(x^*\in K\) solves
	\eqref{eq:constr-opt-sspds} if and only if it satisfies the first-order
	optimality condition
	\[
	\langle \nabla h(x^*),x-x^*\rangle\ge 0,
	\quad \forall x\in K.
	\]
	Therefore, setting \(F:=\nabla h\), the constrained optimization problem
	\eqref{eq:constr-opt-sspds} is equivalent to the variational inequality
	problem \eqref{eq:vi}.

	\paragraph{}
	We now derive the stochastic dynamical system associated with the constrained optimization problem. For \(\lambda>0\), define the projected-gradient residual mapping
	\[
	T_\lambda(x)
	:=
	x-P_K\bigl(x-\lambda\nabla h(x)\bigr).
	\]
	Then the stochastic second-order projected dynamical system associated with \eqref{eq:constr-opt-sspds} is
	\begin{equation}\label{eq:sipgds}\tag{SIPGDS}
		\left\{
		\begin{aligned}
			dX(t)
			&=
			V(t)\,dt,
			\\
			dV(t)
			&=
			-\alpha(t)V(t)\,dt
			-\beta(t)
			\Big[
			X(t)-P_K\bigl(X(t)-\lambda\nabla h(X(t))\bigr)
			\Big]dt
			+\Phi(t,X(t))\,dW(t),
			\quad t\ge t_0,
			\\
			X(t_0)&=X_0,
			\quad
			V(t_0)=V_0.
		\end{aligned}
		\right.
	\end{equation}
	
	The stochastic inertial projected-gradient system \eqref{eq:sipgds} is a particular case of \eqref{eq:sspds}. Consequently, the convergence results established in \cref{sec:sspds} yield the following theorem.

	\begin{theorem}(Asymptotic behavior of the stochastic inertial projected-gradient system)
		\label{thm:constr-opt-sspds}
		Assume that Assumptions~\ref{ass:constr-opt-sspds}
		and~\ref{ass:H2} hold, and let
		\((X_0,V_0)\in L^2(\Omega;\mathbb{H}\times\mathbb{H})\) be
		\(\mathcal F_{t_0}\)-measurable.
		Suppose that \(\alpha\in C^1([t_0,+\infty))\) is nonincreasing,
		\(\beta:[t_0,+\infty)\to[0,+\infty)\) is measurable, and
		\[
		0<\underline{\alpha}
		\leq\alpha(t)
		\leq\overline{\alpha},
		\quad
		0\leq\beta(t)\leq\overline{\beta},
		\quad t\geq t_0.
		\]
		Assume further that there exists
		\(\eta\in(0,\underline{\alpha})\) such that
		\[
		0<\lambda<\frac{4\mu}{L^2}
		\quad\text{and}\quad
		\overline{\beta}
		<
		4\eta(\underline{\alpha}-\eta)
		\left(1-\frac{\lambda L^2}{4\mu}\right).
		\]
		Then the constrained optimization problem
		\eqref{eq:constr-opt-sspds} admits a unique minimizer \(x^*\in K\),
		characterized by
		\[
		\langle\nabla h(x^*),x-x^*\rangle\geq0,
		\quad \forall x\in K,
		\]
		and the stochastic inertial projected-gradient system
		\eqref{eq:sipgds} admits a unique global strong solution
		\((X,V)\in S^{\,2}_{\mathbb{H}\times\mathbb{H}}[t_0]\).
		The following assertions hold:
		
		\begin{enumerate}[label=\textup{(\roman*)}]
			
			\item If
			\[
			\Phi_\infty(t)
			:=
			\sup_{x\in\mathbb{H}}
			\|\Phi(t,x)\|_{\mathcal L_2(\mathbb{U}_Q,\mathbb{H})}
			\in L^2([t_0,+\infty)),
			\]
			then all the energy estimates and uniform moment bounds in
			Proposition~\ref{prop:energy-sspds}, as well as the almost-sure
			boundedness and asymptotic conclusions in
			Theorem~\ref{thm:asymptotic-sspds}, hold for
			\eqref{eq:sipgds}.
			
			\item If, in addition to the assumptions in \textup{(i)}, there exists
			\(\underline{\beta}>0\) such that
			\(\beta(t)\geq\underline{\beta}\) for all \(t\geq t_0\), then
			\[
			\lim_{t\to+\infty}\|V(t)\|=0
			\quad\text{and}\quad
			\lim_{t\to+\infty}
			\left\|
			X(t)-P_K\bigl(X(t)-\lambda\nabla h(X(t))\bigr)
			\right\|=0
			\]
			almost surely. Moreover,
			\(X(t)\to x^*\) strongly in \(\mathbb{H}\) almost surely as
			\(t\to+\infty\).
			
			\item Suppose that
			\(0<\underline{\beta}\leq\beta(t)\leq\overline{\beta}\)
			for all \(t\geq t_0\). If there exists \(\mathfrak C>0\) such that
			\[
			\|\Phi(t,x)\|_{\mathcal L_2(\mathbb{U}_Q,\mathbb{H})}
			\leq\mathfrak C,
			\quad t\geq t_0,\quad x\in\mathbb{H},
			\]
			then the ergodic residual estimate in
			Theorem~\ref{thm:ergodic-sspds}\textup{(i)}  and the pointwise estimates
			in expectation established in
			Theorem~\ref{thm:exp-mean-sspds}\textup{(i)} hold for
			\eqref{eq:sipgds}.
			
			\item Suppose that
			\(0<\underline{\beta}\leq\beta(t)\leq\overline{\beta}\)
			for all \(t\geq t_0\), and that
			\(\Phi_\infty\in L^2([t_0,+\infty))\). Then
			\[
			\mathbb E\!\left[
			\frac{1}{t-t_0}
			\int_{t_0}^{t}
			\left\|
			X(s)-P_K\bigl(X(s)-\lambda\nabla h(X(s))\bigr)
			\right\|^2\,ds
			\right]
			=
			\mathcal O\!\left(\frac{1}{t}\right)
			\quad\text{as } t\to+\infty.
			\]

			\item Under the assumptions of \textup{(iii)}, if, in addition,
			\(\Phi_\infty\) is nonincreasing and
			\(\lim_{t\to+\infty}\Phi_\infty(t)=0\), then the refined
			pointwise convergence rates in expectation in
			Theorem~\ref{thm:exp-mean-sspds}\textup{(ii)} hold for
			\eqref{eq:sipgds}.
			
		\end{enumerate}
	\end{theorem}

	\vspace{-0.6cm}
	\paragraph{}
	\noindent	
	\textbf{Proof}
	By Assumption~\ref{ass:constr-opt-sspds}, \(F=\nabla h\) is
	\(\mu\)-strongly pseudomonotone and \(L\)-Lipschitz continuous on \(K\).
	Hence, by \cite[Theorem~2.1]{kim2016}, \eqref{eq:vi} admits a unique
	solution \(x^*\in K\). By the equivalence between
	\eqref{eq:constr-opt-sspds} and \eqref{eq:vi},
	\[
	\mathcal S
	=
	\operatorname*{argmin}_{x\in K} h(x)
	=
	\{x^*\}.
	\]
	Taking \(F=\nabla h\) in \eqref{eq:sspds} gives the residual
	\(x-P_K(x-\lambda\nabla h(x))\), and hence \eqref{eq:sspds} reduces to
	\eqref{eq:sipgds}. Therefore, the well-posedness and the remaining
	conclusions follow directly from Proposition~\ref{prop:energy-sspds} and
	Theorems~\ref{thm:asymptotic-sspds}, \ref{thm:strong-conv-sspds},
	\ref{thm:ergodic-sspds}, and \ref{thm:exp-mean-sspds}.
	\hfill \(\square\)

	\section{Concluding Remarks}\label{sec:conclusion}
	In this paper, we studied stochastic inertial forward-backward and projected dynamical systems driven by Brownian noise for solving monotone inclusion and variational inequality problems, respectively. We established the existence and uniqueness of strong solutions and proved almost sure strong convergence of the trajectories, together with pointwise convergence in expectation and ergodic residual estimates.
	For monotone inclusion problems, our analysis was carried out under a generalized monotonicity framework that allows the individual operators to be weakly monotone while requiring only their sum to be strongly monotone. This extends the standard framework based on the condition \(\gamma_A+\gamma_F>0\) and covers a broader class of problems. We also derived stochastic inertial proximal-gradient and projected-gradient dynamics for composite and constrained optimization problems.
	Numerical simulations confirm the theoretical results and illustrate the convergence behavior of the proposed dynamics, including examples with \(\gamma_A+\gamma_F>0\) and \(\gamma_A+\gamma_F<0\). Future work will focus on the development and analysis of time-discretization schemes and the study of more general stochastic perturbations.

	\section*{Data Availability}
	
	The data supporting the findings of this study are available from the corresponding author upon reasonable request.

	\section*{Funding Declaration}
	
	The authors declare that no funds, grants, or other support were received during the preparation of this manuscript.
	
	\section{A \,\, Auxiliary results}
	\renewcommand{\thelemma}{A.\arabic{lemma}}
	\renewcommand{\thetheorem}{A.\arabic{theorem}}
	\renewcommand{\theproposition}{A.\arabic{proposition}}
	\renewcommand{\thedefinition}{A.\arabic{definition}}
	\renewcommand{\thecorollary}{A.\arabic{corollary}}
	\renewcommand{\theremark}{A.\arabic{remark}}
	\renewcommand{\theexample}{A.\arabic{example}}
	
	\setcounter{lemma}{0}
	\setcounter{theorem}{0}
	\setcounter{proposition}{0}
	\setcounter{definition}{0}
	\setcounter{corollary}{0}
	\setcounter{remark}{0}
	\setcounter{example}{0}

	\subsection*{A.1 Deterministic results}
	The following results will be used frequently in \cref{sec:ssfbds,sec:sspds} both for the almost sure convergence analysis and the expectation bounds.

	\begin{lemma}\rm{\cite{maulen-soto2024}} \label{lem:2.3.10}
		Let  \( f : [0, +\infty) \to \mathbb{R} \) be a real-valued function such that \(\liminf_{t\to\infty} f(t) \neq \limsup_{t\to\infty} f(t).\)
		Then, for any choice of parameters satisfying
		\[
		\liminf_{t\to\infty} f(t) < \alpha < \limsup_{t\to\infty} f(t)
		\quad \text{and} \quad \beta > 0,
		\]
		one can find a sequence \( (t_k)_{k\in\mathbb{N}} \subset [0,\infty) \) such that \(f(t_k) > \alpha
		\quad \text{and} \quad
		t_{k+1} > t_k + \beta,
		\quad \text{for all } k \in \mathbb{N}.\)
	\end{lemma}	
	
	\begin{lemma}\rm{(Comparison Lemma \cite{maulen-soto2024})\label{lem:comparison}}
		Let \(t_0\ge 0\) and \(T>t_0\).  Assume \(h\in L^1([t_0,T])\), \(\phi\) continuous nondecreasing, and the Cauchy problem
		\[
		\psi'(t)=-\phi(\psi(t))+h(t),\quad \psi(t_0)=\psi_0>0,
		\]
		has an absolutely continuous solution \(\psi: [t_0, T] \rightarrow [0, +\infty)\).
		If \(\omega\) is a lower semicontinuous, bounded below, and satisfies
		\[
		\omega(t)\le \omega(s)-\int_s^t\phi(\omega(\tau))\,d\tau+\int_s^t h(\tau)\,d\tau,
		\]
		for \(t_0 \leq s< t \leq T\) and \(\omega (t_0)=\psi_0\),
		then \(\omega(t)\le\psi(t)\) for all \(t\in[t_0,T]\).
	\end{lemma}

	\subsection*{A.2 Stochastic Results}
	
	This subsection collects basic notions and definitions from stochastic analysis that will be used to model dynamical systems subject to random perturbations.

	\begin{definition}\rm{(\(\mathbb{U}\)-valued Brownian motion \cite{bookgawarecki})}\label{def:Q-BM}
			Let \(	(\Omega,\mathcal F,\{\mathcal F_t\}_{t\ge t_0},\mathbb P)\)
		be a filtered probability space. An \(\{\mathcal F_t\}_{t\ge t_0}\)-adapted
		stochastic process \(W=\{W(t)\}_{t\ge t_0}\) with values in \(\mathbb U\)
		is called a \(\mathbb U\)-valued Brownian motion if:
		\begin{enumerate}[label=(\roman*)]
			\item \(W(t_0)=0\) almost surely;
			\item \(W\) has continuous trajectories almost surely;
			\item for all \(t\ge s\ge t_0\), the increment \(W(t)-W(s)\) is independent of \(\mathcal F_s\);
			\item for all \(t\ge s\ge t_0\), the increment \(W(t)-W(s)\) is Gaussian in \(\mathbb{U}\) with mean \(0\) and covariance operator \((t-s)Q\), where \(Q:\mathbb{U}\to \mathbb{U}\) is self-adjoint, nonnegative, and trace-class.
		\end{enumerate}
		In this case, \(W\) is called a \(Q\)-Brownian motion on \(\mathbb{U}\).
	\end{definition}
	
	\begin{remark} \rm{}
		When \(Q=I\) in finite dimension, this definition reduces to the standard Brownian motion. In the Hilbert space setting, the trace-class property of \(Q\) ensures that stochastic integrals with respect to \(W\) are well defined for integrands taking values in \(\mathcal L_2(\mathbb{U}_Q,\mathbb{H})\), where \(\mathbb{U}_Q=Q^{1/2}(\mathbb{U})\) is the reproducing kernel Hilbert space introduced in Section~\ref{sec:preliminaries}. In particular, the It\^o isometry reads
		\[
		\mathbb E\Bigl\|\int_{t_0}^{t}G(s)\,dW(s)\Bigr\|_{\mathbb{H}}^{2}
		=
		\mathbb E\int_{t_0}^{t}\|G(s)\|_{\mathcal L_2(\mathbb{U}_Q,\mathbb{H})}^{2}\,ds
		=
		\mathbb E\int_{t_0}^{t}\operatorname{Tr}\bigl[G(s)QG(s)^{*}\bigr]\,ds,
		\]
		and, for an \(\mathbb{U}\)-valued predictable process \(h\), the real-valued stochastic integral \(\int_{t_0}^{t}\langle h(s),dW(s)\rangle_{\mathbb{U}}\) is a square-integrable martingale whenever \(\mathbb E\int_{t_0}^{t}\|Q^{1/2}h(s)\|_{\mathbb{U}}^{2}\,ds<+\infty\). Since \(\mathcal{L}_2(\mathbb{U},\mathbb{H})\subset\mathcal L_2(\mathbb{U}_Q,\mathbb{H})\), Hilbert-Schmidt integrands are admissible.
	\end{remark}

	\begin{definition}\rm{(General stochastic differential equation in \(\mathbb{H}\))}
		We consider the stochastic differential equation
		\begin{equation}\label{eq:GenSDE} \tag{GenSDE}
			\left\{
			\begin{aligned}
				dX(t) &= b(t,X(t))\,dt+\sigma(t,X(t))\,dW(t), \quad t\ge t_0,\\
				X(t_0) &= X_0\in \mathbb{H},
			\end{aligned}
			\right.
		\end{equation}
		defined on a filtered probability space
		\((\Omega,\mathcal F,\{\mathcal F_t\}_{t\ge t_0},\mathbb P)\),
		where \(W\) denotes a \(\mathbb{U}\)-valued \(Q\)-Brownian motion,
		\[
		b:[t_0,+\infty)\times \mathbb{H}\to \mathbb{H},
		\quad
		\sigma:[t_0,+\infty)\times \mathbb{H}\to \mathcal L_2(\mathbb{U}_Q,\mathbb{H}).
		\]
		We equip \(\mathcal L_2(\mathbb{U}_Q,\mathbb{H})\) with the Hilbert-Schmidt inner product and the corresponding norm \(\|\cdot\|_{\mathcal L_2(\mathbb{U}_Q,\mathbb{H})}\).
	\end{definition}

	\begin{definition}\rm{(Strong solution \cite{bookgawarecki})}
		An \(\mathbb{H}\)-valued stochastic process \(X:\Omega\times [t_0,+\infty)\to \mathbb{H}\) is called a strong solution of \eqref{eq:GenSDE} if:
		\begin{enumerate}[label=(\roman*)]
			\item \(X \in C([t_0,+\infty),\mathbb{H}) \quad \text{almost surely}\) ;
			\item for every \(t\ge t_0\),
			\[
			\int_{t_0}^t
			\Big(
			\|b(s,X(s))\|_{\mathbb{H}}+\|\sigma(s,X(s))\|_{\mathcal L_2(\mathbb{U}_Q,\mathbb{H})}^2
			\Big)\,ds<+\infty
			\quad\text{almost surely};
			\]
			\item for every \(t\ge t_0\),
			\begin{equation}\label{eq:strong-solution-H}
				X(t)=X_0+\int_{t_0}^t b(s,X(s))\,ds+\int_{t_0}^t \sigma(s,X(s))\,dW(s)
				\quad\text{almost surely}.
			\end{equation}
		\end{enumerate}
	\end{definition}
	
	\begin{definition}\rm{ (It\^o process)}
		An \(\mathbb{H}\)-valued adapted process \(X\) is called an It\^o process if it admits the representation
		\[
		X(t)=X_0+\int_{t_0}^t f(s)\,ds+\int_{t_0}^t G(s)\,dW(s),\quad t\ge t_0,
		\]
		where \(f\) is an \(\mathbb{H}\)-valued progressively measurable process satisfying
		\[
		\int_{t_0}^T \|f(s)\|_{\mathbb{H}}\,ds<+\infty
		\quad\text{a.s. for every }T>t_0,
		\]
		and \(G\) is an \(\mathcal L_2(\mathbb{U}_Q,\mathbb{H})\)-valued progressively measurable process satisfying
		\[
		\int_{t_0}^T \|G(s)\|_{\mathcal L_2(\mathbb{U}_Q,\mathbb{H})}^2\,ds<+\infty
		\quad\text{a.s. for every }T>t_0.
		\]
	\end{definition}

	The following existence and uniqueness result will be used repeatedly.
	By a standard extension argument, if the above assumptions hold on every bounded interval \([t_0,T]\), then \eqref{eq:GenSDE} admits a unique strong solution on \([t_0,+\infty)\).
	
	\begin{theorem}\rm{(Theorem 3.3 \cite{bookgawarecki})}\label{thm:exist-unique-H}
		Consider the general stochastic differential equation \eqref{eq:GenSDE}, and let \(T\ge t_0\). Assume that
		\[
		b:[t_0,T]\times \mathbb{H}\to \mathbb{H},
		\quad
		\sigma:[t_0,T]\times \mathbb{H}\to \mathcal L_2(\mathbb{U}_Q,\mathbb{H})
		\]
		are jointly measurable, that is, \(b\) and \(\sigma\) are
		\(\mathcal B([t_0,T])\otimes \mathcal B(\mathbb{H})\)-measurable, and also measurable with respect to
		\(\mathcal B([t_0,t])\otimes \mathcal B(\mathbb{H})\) on \([t_0,t]\times \mathbb{H}\) for every \(t_0\le t\le T\).
		
		\begin{enumerate}[label=\textup{(\roman*)}]
			
			\item Assume that the following conditions hold:
			
			\begin{enumerate}[label=\textup{(\arabic*)}]
				
				\item [(a)]There exists a constant \(\ell_1>0\) such that, for every
				\(X\in C([t_0,T],\mathbb{H})\), it holds almost surely that
				\[
				\|b(t,X(\omega,t))\|
				+
				\|\sigma(t,X(\omega,t))\|_{\mathcal L_2(\mathbb{U}_Q,\mathbb{H})}
				\le
				\ell_1\left(1+\sup_{t_0\le s\le T}\|X(\omega,s)\|\right),
				\]
				for every \(t_0\le t\le T\) and \(\omega\in\Omega\).
				
				\item [(b)]For every \(X,Y\in C([t_0,T],\mathbb{H})\), every \(t_0\le t\le T\), and every \(\omega\in\Omega\), there exists a constant \(\ell_2>0\) such that
				\[
				\|b(t,X(\omega,t))-b(t,Y(\omega,t))\|
				+
				\|\sigma(t,X(\omega,t))-\sigma(t,Y(\omega,t))\|_{\mathcal L_2(\mathbb{U}_Q,\mathbb{H})}
				\le
				\ell_2 \sup_{t_0\le s\le T}\|X(\omega,s)-Y(\omega,s)\|.
				\]
				
			\end{enumerate}
			
			Then \eqref{eq:GenSDE} admits a unique stron877g solution on \([t_0,T]\).
			
			\item \rm{(Theorem A.7 \cite{maulen-soto2024}, Theorem 5.2.1 \cite{bookoksendal})} Assume in addition that there exists a constant \(\ell_3>0\) such that
			\[
			\|b(t,x)-b(t,y)\|
			+
			\|\sigma(t,x)-\sigma(t,y)\|_{\mathcal L_2(\mathbb{U}_Q,\mathbb{H})}
			\le
			\ell_3\|x-y\|,
			\]
			for every \(x,y\in \mathbb{H}\) and every \(t_0\le t\le T\).
			Then the unique solution of \eqref{eq:GenSDE} on \([t_0,T]\) belongs to
			\(S_{\mathbb{H}}^{q}[t_0,T]\) for every \(q\ge 2\).
			
		\end{enumerate}
	\end{theorem}

	We next recall the It\^o formula in Hilbert spaces.
	\begin{proposition}\rm{(It\^o formula, Theorem 2.9 \cite{bookgawarecki})}\label{prop:ito-H}
		Let \(T>t_0\), and let \(X\) be a solution of \eqref{eq:GenSDE}, that is,
		\[
		X(t)=X_0+\int_{t_0}^t b(s,X(s))\,ds+\int_{t_0}^t \sigma(s,X(s))\,dW(s),
		\quad t\in [t_0,T].
		\]
		Let \(\Psi:[t_0,T]\times \mathbb{H}\to \mathbb R\) be such that \(\Psi(\cdot,x)\in C^1([t_0,T]) \ \text{for every } x\in \mathbb{H}, \,\,
		\Psi(t,\cdot)\in C^2(\mathbb{H}) \ \text{for every } t\in [t_0,T].\)
		Then \(\Psi(t,X(t))\) is a real-valued It\^o process and, for all \(t\in [t_0,T]\),
		\begin{align}
			\Psi(t,X(t))
			&= \Psi(t_0,X_0)
			+ \int_{t_0}^t \partial_s\Psi(s,X(s))\,ds
			+ \int_{t_0}^t \langle \nabla_x\Psi(s,X(s)), b(s,X(s))\rangle_{\mathbb{H}}\,ds \notag\\
			&\quad
			+ \int_{t_0}^t \langle \nabla_x\Psi(s,X(s)), \sigma(s,X(s))\,dW(s)\rangle_{\mathbb{H}} \notag\\
			&\quad
			+ \frac12 \int_{t_0}^t
			\operatorname{Tr}\!\Big[
			Q^{1/2}\sigma(s,X(s))^* \nabla_x^2\Psi(s,X(s)) \sigma(s,X(s))Q^{1/2}
			\Big] ds.
			\label{eq:ito-H}
		\end{align}
	\end{proposition}
	
	\begin{remark} \rm{}
		Since \(\sigma(s,X(s))\in\mathcal L_2(\mathbb{U}_Q,\mathbb{H})\), the operator \(\sigma(s,X(s))Q^{1/2}\) is Hilbert-Schmidt from \(\mathbb{U}\) to \(\mathbb{H}\), and the cyclic property of the trace gives the equivalent expressions
		\[
		\operatorname{Tr}\!\Big[Q^{1/2}\sigma^{*}\nabla_x^2\Psi\,\sigma Q^{1/2}\Big]
		=
		\operatorname{Tr}\!\Big[\sigma Q\sigma^{*}\,\nabla_x^2\Psi\Big]
		=
		\sum_{i\in I}\bigl\langle \nabla_x^2\Psi\,\sigma Q^{1/2}e_i,\,\sigma Q^{1/2}e_i\bigr\rangle_{\mathbb{H}},
		\]
		where \((e_i)_{i\in I}\) is an orthonormal basis of \(\mathbb{U}\). When \(Q=I_{\mathbb{U}}\) these reduce to the familiar expression \(\operatorname{Tr}[\sigma^{*}\nabla_x^2\Psi\,\sigma]\).
	\end{remark}

	We also record the stochastic convergence lemma that will be used in the asymptotic analysis.
	
	\begin{theorem}\rm{(Mao \cite{bookMao}, Theorem 1.3.9)}\label{thm:semimartingale-conv-H}
		Let \(\{A_t\}_{t\ge t_0}\) and \(\{U_t\}_{t\ge t_0}\) be two continuous adapted increasing processes with \(	A_{t_0}=U_{t_0}=0
		\quad\text{almost surely}.\)
		Let \(\{M_t\}_{t\ge t_0}\) be a real-valued continuous local martingale with \(M_{t_0}=0
		\quad\text{almost surely},\)
		and let \(\xi\) be a nonnegative \(\mathcal F_{t_0}\)-measurable random variable. Define
		\[
		X_t=\xi + A_t - U_t + M_t,
		\quad t\ge t_0.
		\]
		If \(X_t\ge 0\) for all \(t\ge t_0\) almost surely and
		\(\lim_{t\to+\infty}A_t<+\infty
		\quad\text{almost surely},\)
		then both limits
		\[
		\lim_{t\to+\infty}X_t<+\infty,
		\quad
		\lim_{t\to+\infty}U_t<+\infty
		\]
		exist almost surely.
	\end{theorem}

	\phantomsection
	\addcontentsline{toc}{section}{\refname}

	\bibliographystyle{abbrv}
	\bibliography{references}
\end{document}